\documentclass[11pt]{article}
\usepackage[top=1in, bottom=1in, left=1in, right=1in]{geometry}

\usepackage[linktocpage,colorlinks,linkcolor=blue,anchorcolor=blue,citecolor=blue,urlcolor=blue,pagebackref]{hyperref}
\usepackage{euscript,mdframed}
\usepackage{microtype,todonotes,relsize}
\usepackage{amsmath,amsthm}
\usepackage[ruled,vlined]{algorithm2e}
\SetArgSty{textup}
\usepackage{bbding}
\usepackage{pifont}
\usepackage{diagbox}

\usepackage{accents}

\usepackage{comment,url,graphicx}
\usepackage{amssymb,amsfonts,dsfont,mathrsfs,mathtools,nicefrac,bm}
\usepackage{float,color,xcolor}
\usepackage{bbm,enumitem}
\usepackage{tablefootnote}
\usepackage{makecell,multirow,booktabs}
\usepackage{tabularx,array,etoolbox,needspace,placeins}
\usepackage{tikz}
\usetikzlibrary{patterns,calc,arrows.meta}
\definecolor{band1}{HTML}{B7D3F6}\definecolor{band2}{HTML}{86B6EF}\definecolor{band3}{HTML}{5598E7}\definecolor{band4}{HTML}{2A78D6}\definecolor{band5}{HTML}{1C5CAB}\definecolor{band6}{HTML}{104281}\definecolor{band7}{HTML}{0D366B}
\definecolor{inkdark}{HTML}{0B0B0B}\definecolor{inkmuted}{HTML}{52514E}\definecolor{inkaxis}{HTML}{898781}
\tikzset{curve/.style={draw=band4}}
\graphicspath{{figures/}}

\allowdisplaybreaks
\usepackage[authoryear,round]{natbib}
\renewcommand*{\backref}[1]{\ifx#1\relax \else Page #1 \fi}
\renewcommand*{\backrefalt}[4]{%
  \ifcase #1 \footnotesize{(Not cited.)}%
  \or        \footnotesize{(Cited on page~#2.)}%
  \else      \footnotesize{(Cited on pages~#2.)}%
  \fi
}

\newcommand*{\colorboxed}{}
\def\colorboxed#1#{%
  \colorboxedAux{#1}%
}
\newcommand*{\colorboxedAux}[3]{%
  \begingroup
    \colorlet{cb@saved}{.}%
    \color#1{#2}%
    \boxed{%
      \color{cb@saved}%
      #3%
    }%
  \endgroup
}
\numberwithin{equation}{section}
\usepackage{marginnote}

\newcommand{\todol}[2][]{{%
 \let\marginpar\marginnote
 \reversemarginpar
 \renewcommand{\baselinestretch}{0.8}%
 \todo[color=yellow]{#2}}}

\renewenvironment{proof}{\noindent\textbf{Proof.}\hspace*{.3em}}{\qed\\}
\newtheorem{theorem}{Theorem}[section]
\newtheorem{lemma}{Lemma}[section]
\newtheorem{corollary}{Corollary}[section]
\newtheorem{proposition}{Proposition}[section]
\newtheorem{assumption}{Assumption}[section]
{\theoremstyle{definition}
}
{\theoremstyle{definition}
}

{\theoremstyle{definition}
}

\newcommand{\R}{\mathbb R}
\newcommand{\C}{\mathcal X}
\newcommand{\OO}{{\mathcal X}^\circ}
\newcommand{\KK}{\mathcal K}
\newcommand{\eps}{\varepsilon}
\newcommand{\one}{\mathbf 1}
\newcommand{\norm}[1]{\lVert#1\rVert}

\newcommand{\Diag}{\operatorname{Diag}}
\newcommand{\dist}{\operatorname{dist}}
\newcommand{\Lip}{\operatorname{Lip}}
\newcommand{\Ball}{\mathbb B}
\newcommand{\sigrow}{\sigma_{\rm row}}
\newcommand{\E}{\mathcal E}

\AtBeginEnvironment{theorem}{\Needspace{5\baselineskip}}
\BeforeBeginEnvironment{assumption}{\Needspace{6\baselineskip}}
\AtBeginEnvironment{lemma}{\Needspace{5\baselineskip}}
\AtBeginEnvironment{proposition}{\Needspace{5\baselineskip}}

\title{LUR Framework:\\ Solving Nonconvex Inequality-Constrained Problems\\ with Unconstrained Algorithms at Their Optimal Rates}

\author{Xiaotian Jiang\footnote{X.~Jiang, C.~He and S.~Zhang are with Department of Industrial and Systems Engineering, University of Minnesota, Minneapolis, MN, USA. E-mails: \texttt{jian0851@umn.edu}, \texttt{hec@umn.edu}, \texttt{zhangs@umn.edu}. Corresponding author: X.~Jiang, \texttt{jian0851@umn.edu}.} \and Chang He\footnotemark[1] \and Jiaxiang Li\footnote{J.~Li is with Grado Department of Industrial and Systems Engineering, Virginia Tech, Blacksburg, VA, USA. E-mail: \texttt{jasonljx@vt.edu}.} \and Mingyi Hong\footnote{M.~Hong is with Department of Electrical and Computer Engineering, University of Minnesota, Minneapolis, MN, USA. E-mail: \texttt{mhong@umn.edu}.} \and Shuzhong Zhang\footnotemark[1]}

\date{\today}

\begin{document}
\maketitle
\begin{abstract}
We consider smooth problems whose objective and inequality constraints may both be nonconvex, and we seek an $\eps$-approximate Karush--Kuhn--Tucker (KKT) point. When the arithmetic operations spent on subproblems are counted, the known rates of first-order methods for such problems are worse than without constraints. We design a framework, termed LUR (locally unconstrained representation), that applies a broad class of unconstrained methods to these problems while keeping their rates intact and ensuring every iterate strictly feasible. In particular, LUR-GD and LUR-RAGD, which run gradient descent and restarted accelerated gradient descent in LUR, find a strictly feasible $\eps$-KKT point with $O(\eps^{-2})$ and $O(\eps^{-7/4})$ arithmetic operations, the latter under Lipschitz continuous Hessians. Both rates are the same as those of the two methods without constraints. Numerical experiments on semi-supervised classification with class proportion constraints confirm the efficiency of LUR.

\medskip
\noindent\textbf{Keywords:} Nonconvex optimization $\cdot$ Inequality constraints $\cdot$ Logarithmic barrier $\cdot$ First-order methods $\cdot$ Accelerated gradient descent $\cdot$ Computational complexity

\medskip
\noindent\textbf{Mathematics Subject Classification (2020):} 65K05 $\cdot$ 90C26 $\cdot$ 90C30 $\cdot$ 90C51 $\cdot$ 90C60
\end{abstract}

\section{Introduction}\label{sec:introduction}
Constrained optimization minimizes an objective function over a feasible set. It has many applications in operations research, engineering design and signal processing~\citep{NW,Bertsekas2016,BSS2006,PW2017,LuoSDR}. In this paper, we consider problems with smooth inequality constraints
\begin{equation}\label{eq:problem}
 \min_{x\in\R^n} f(x)\quad\text{s.t.}\quad
 g_i(x)\ge0,\quad i=1,\ldots,m,
\end{equation}
where $x\in\R^n$ is the variable, and $f$ and $g_1,\ldots,g_m$ are continuously differentiable with Lipschitz continuous gradients. The objective $f$ and the constraints may be nonconvex. We write $g:=(g_1,\ldots,g_m)$ and denote its Jacobian matrix at $x$ by $J(x)$.

Finding a global minimizer of~\eqref{eq:problem} is intractable in general, so the usual goal is an approximate Karush--Kuhn--Tucker (KKT) point. A feasible point $x$ is a KKT point if there is a multiplier $\mu\ge0$ with $\nabla f(x)=J(x)^\top\mu$ and $g(x)\odot\mu=0$, where $\odot$ is the componentwise product. We measure the distance from these conditions by the \emph{KKT residual}
\begin{equation}\label{eq:Mintro}
 M(x)=\min_{\mu\ge0}\bigl(\norm{\nabla f(x)-J(x)^\top\mu}^2+\norm{g(x)\odot\mu}^2{+\norm{\min\{g(x),0\}}^2}\bigr)^{1/2}.
\end{equation}
We call a point $x$ with $M(x)\le\eps$ an \emph{$\eps$-KKT point}. Without constraints, $M(x)=\norm{\nabla f(x)}$; with constraints, at feasible points and up to a constant factor, $M$ measures the first-order decrease of $f$ along directions that keep the linearized constraints satisfied, just as the gradient norm does without constraints (see Section~\ref{sec:KKTdef}).

Without constraints, the rates of first-order methods are well understood. Gradient descent finds an $\eps$-stationary point within $O(\eps^{-2})$ gradient evaluations~\citep{Nesterov2018}. When the Hessian is also Lipschitz continuous, accelerated methods need $O(\eps^{-7/4}\log(1/\eps))$ gradient evaluations~\citep{CDHSacc}, and with restarts $O(\eps^{-7/4})$~\citep{LiLin,marumo2024parameter,marumo2025universal}. These rates are optimal in the number of gradient evaluations~\citep{CDHS1,ZhouLB,ZhangLB}.

Since problems without constraints are a special case of~\eqref{eq:problem}, the rates $\eps^{-2}$ and $\eps^{-7/4}$ are also lower bounds for~\eqref{eq:problem}, so constraints cannot make these rates better. Whether nonlinear inequality constraints do make these rates worse is a question of wide interest~\citep{CGT,CGTicm}. The answer depends on what is counted. \citet{CGT,CGTcorr} showed that, counting evaluations of $f$, $g$ and their first derivatives, nonlinear and nonconvex constraints do not change the rate $\eps^{-2}$. However, this count does not include the arithmetic operations spent on the subproblems solved in each iteration. For example, the projection onto a set defined by nonlinear inequalities, even a convex one, generally has no closed form and must be computed by an iterative method to an accuracy that depends on $\eps$. To take the difficulty of the subproblems into account, we count the total number of arithmetic operations of a method, including those for evaluating $f$, $g$ and their first derivatives and those spent on subproblems, and call this number its \emph{computational complexity} (see Appendix~\ref{app:linalg:model} for the counting rules). Our question is the following.
\begin{center}
\fbox{\parbox{0.9\linewidth}{\textbf{Question.} For a nonconvex objective, do nonconvex inequality constraints necessarily make the computational complexity worse in rate than without constraints?}}
\end{center}

Existing results leave a gap between the known upper bounds with constraints and the optimal rates without constraints. The methods of~\citet{CGT,CGTcorr} and~\citet{BDL} solve a constrained subproblem at each iteration, and once the cost of these subproblems is counted, their computational complexity is not known to reach $\eps^{-2}$. Penalty and Lagrangian methods avoid constrained subproblems, but for nonconvex constraints their rates are worse than those without constraints~\citep{LMX,Lu2022}, and interior-point methods with complexity bounds require structure in the constraints, such as linear constraints or a convex feasible set with a self-concordant barrier~\citep{HLY,DS}. To our knowledge, under Lipschitz continuous Hessians, no first-order method reaches $\eps^{-7/4}$ for~\eqref{eq:problem}.

We address this question by designing a framework, called \emph{LUR} (short for locally unconstrained representation), that carries methods for unconstrained problems over to~\eqref{eq:problem}.
\begin{center}
\fbox{\parbox{0.9\linewidth}{\textbf{Our answer.} Not necessarily. The LUR framework runs unconstrained first-order methods on~\eqref{eq:problem} with strictly feasible iterates, and it achieves their optimal computational rates: $O(\eps^{-2})$ under Lipschitz continuous gradients and $O(\eps^{-7/4})$ under Lipschitz continuous Hessians.}}
\end{center}
More generally, we show that every unconstrained method that satisfies the requirement of Theorem~\ref{thm:reduction}, namely that within a bounded number of gradient evaluations it either decreases the objective by a fixed amount or finds a point close to its starting point with a small gradient, carries over to~\eqref{eq:problem} with the same rate. For example, standard gradient descent and restarted accelerated gradient descent meet this requirement, so they can be used directly in LUR. We call the resulting methods LUR-GD and LUR-RAGD, and they reach the rates $O(\eps^{-2})$ and $O(\eps^{-7/4})$ (Theorems~\ref{cor:CGD} and~\ref{acc:thm:global}).

The key idea of the LUR framework is to minimize the \emph{centered log barrier}
\[
 P_\lambda(x)=f(x)+\lambda\sum_{i=1}^m
 \left(\frac{g_i(x)}{g_i(x^0)}-1-\log\frac{g_i(x)}{g_i(x^0)}\right),
\]
where $x^0$ is a strictly feasible starting point and $\lambda$ is fixed in proportion to $\eps$. Every point at which $P_\lambda$ is finite is strictly feasible, so minimizing $P_\lambda$ keeps every iterate strictly feasible and needs no projection. Moreover, a point at which the gradient of $P_\lambda$ is small is an $\eps$-KKT point of~\eqref{eq:problem} (Proposition~\ref{prop:xKKT}). The difficulty is that the gradient of $P_\lambda$ is not Lipschitz continuous near the boundary, because the logarithm of a constraint blows up as the constraint value goes to zero. Hence the analysis of unconstrained methods, which relies on a Lipschitz constant of the gradient, does not apply to $P_\lambda$ in the original variables.

\begin{figure}[!htbp]
\centering
\begin{tikzpicture}[x=1cm,y=1cm,font=\small,baseline=(la.base),
  axis/.style={draw=inkaxis,line width=0.6pt},
  ann/.style={font=\small,text=inkmuted}]
\def\W{4.6}\def\r{0.55}\def\h{0.62}\def\t{0.05}
\begin{scope}[yshift=1.8cm]
 \draw[axis,dashed] (-0.55,0) -- (0,0);
 \draw[axis,-{Stealth[length=1.6mm]}] (0,0) -- (\W+0.5,0) node[anchor=west,text=inkdark] {$x$};
 \foreach \k/\c in {0/band1,1/band2,2/band3,3/band4,4/band5,5/band6,6/band7}{
   \fill[\c,draw=white,line width=0.3pt] ({\W*\r^(\k+1)},-\t) rectangle ({\W*\r^\k},\t);
 }
 \draw[line width=0.9pt,inkdark] (0,-0.1) -- (0,0.1);
 \node[anchor=south,font=\small] at (0,0.16) {$0$};
 \node[anchor=south,font=\small] at (\W,0.16) {$\bar x$};
 \node[ann,anchor=south] at ({\W*0.45},0.16) {shorter toward $x=0$};
\end{scope}
\draw[-{Stealth[length=2.2mm]},line width=0.8pt,inkdark] (\W*0.62,1.4) -- (\W*0.62,0.45)
  node[midway,anchor=west,font=\small] {$u=-\log\dfrac{x}{\bar x}$};
\begin{scope}
 \draw[axis,-{Stealth[length=1.6mm]}] (\W+0.3,0) -- (-0.5,0) node[anchor=east,text=inkdark] {$u$};
 \foreach \k/\c in {0/band1,1/band2,2/band3,3/band4,4/band5,5/band6,6/band7}{
   \fill[\c,draw=white,line width=0.3pt] ({\W-(\k+1)*\h},-\t) rectangle ({\W-\k*\h},\t);
 }
 \node[anchor=north,font=\small] at (\W,-0.12) {$0$};
 \node[anchor=north,font=\small] at (\W-\h,-0.12) {$1$};
 \node[anchor=north,font=\small] at (\W-2*\h,-0.12) {$2$};
 \node[ann,anchor=north] at (0.05,-0.12) {$\cdots\to\infty$};
 \node[ann,anchor=north] at ({\W*0.5},-0.52) {equal length};
\end{scope}
\node[font=\small] (la) at ({\W/2},-1.35) {(a)};
\end{tikzpicture}%
\hfill
\begin{tikzpicture}[x=1cm,y=1cm,font=\small,baseline=(lb.base),
  axis/.style={draw=inkaxis,line width=0.6pt},
  ann/.style={font=\small,text=inkmuted}]
\def\r{0.55}
\node[font=\small] (lb) at (3.1,-1.35) {(b)};
\begin{scope}
 \def\sx{2.1}\def\sy{0.5}
 \draw[axis,-{Stealth[length=1.6mm]}] (0,0) -- (\sx+0.4,0);
 \draw[dashed,inkmuted,line width=0.6pt] (0,0) -- (0,2.25);
 \foreach \k/\c in {0/band1,1/band2,2/band3,3/band4,4/band5,5/band6,6/band7}{
   \fill[\c,draw=white,line width=0.3pt] ({\sx*\r^(\k+1)},-0.22) rectangle ({\sx*\r^\k},-0.12);
 }
 \node[anchor=north,font=\small] at (0,-0.3) {$0$};
 \node[anchor=north,font=\small] at (\sx,-0.3) {$\bar x$};
 \node[anchor=north,font=\small] at (\sx/2,-0.62) {$x$};
 \node[anchor=south west,font=\small] at (-0.1,2.3) {$-\log\frac{x}{\bar x}$};
 \draw[curve,line width=1.5pt,smooth,samples=160,domain=0.0125:1]
   plot ({\sx*\x},{-\sy*ln(\x)});
\end{scope}
\begin{scope}[xshift=3.3cm]
 \def\su{0.55}\def\sy{0.5}\def\R{2.9}
 \draw[axis,-{Stealth[length=1.6mm]}] (\R,0) -- (0,0);
 \foreach \k/\c in {0/band1,1/band2,2/band3,3/band4,4/band5,5/band6,6/band7}{
   \fill[\c,draw=white,line width=0.3pt] ({\R-\su*(\k+1)*ln(1/\r)},-0.22) rectangle ({\R-\su*\k*ln(1/\r)},-0.12);
 }
 \node[anchor=north,font=\small] at (\R,-0.3) {$0$};
 \node[anchor=north,font=\small] at (\R/2,-0.62) {$u$};
 \draw[curve,line width=1.5pt] (\R,0) -- ({\R-2.45},{2.45*\sy/\su});
\end{scope}
\end{tikzpicture}
\caption{Local coordinates in the one-dimensional example $n=m=1$ and $g(x)=x$, at the current point $\bar x>0$. (a)~Intervals of equal length in $u$, shown in the same colors in both rows, become shorter in $x$ toward the boundary $x=0$, which corresponds to $u=\infty$. (b)~The logarithm $-\log(x/\bar x)$ in the centered log barrier blows up at $x=0$ and is linear in $u$.}
\label{fig:coords}
\end{figure}
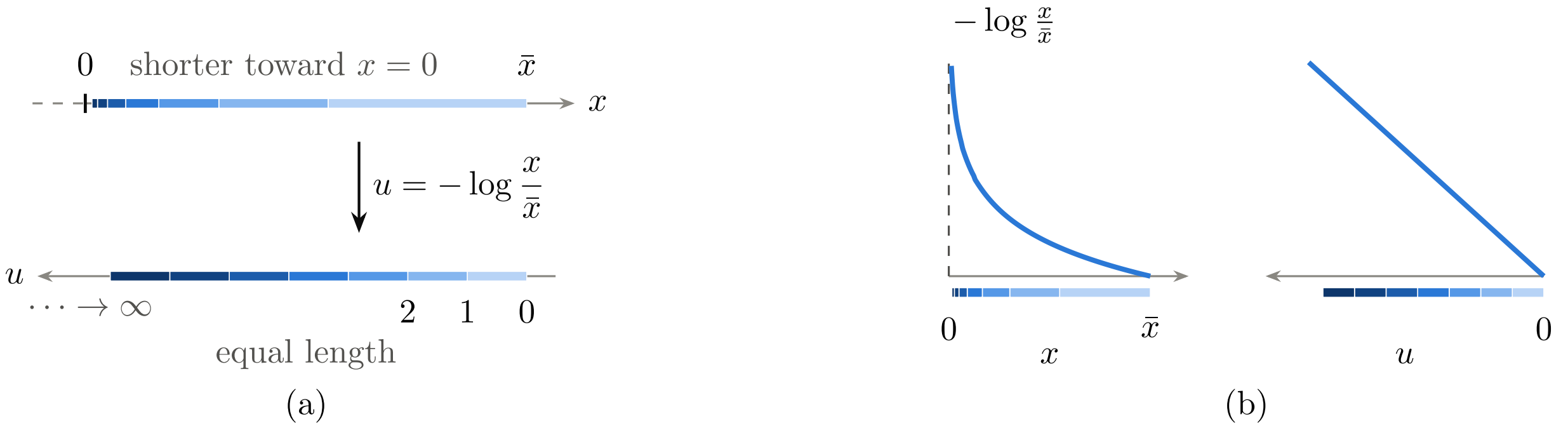

We remove this difficulty by a change of coordinates that extends the affine scaling of~\citet{Dikin1967} to nonlinear constraints. Affine scaling rescales the variables by their distance to the boundary and repeats this rescaling at every iterate. In the same way, at the current point $\bar x$, each constraint close to the boundary gives the coordinate $u_i=-\log\bigl(g_i(x)/g_i(\bar x)\bigr)$. We call these coordinates the \emph{local logarithmic coordinates} at $\bar x$. This change of coordinates turns the logarithm in the centered log barrier, which blows up at the boundary, into a linear function of $u$ (Figure~\ref{fig:coords}). In these coordinates, $P_\lambda$ has Lipschitz continuous derivatives with uniform constants that do not depend on the distance to the boundary. An unconstrained method therefore runs in the coordinates, and the coordinates are rebuilt at the point it returns.

We tested LUR-GD and LUR-RAGD on semi-supervised classification with class proportion constraints, which are nonconvex. At the highest tested accuracy, LUR-RAGD was 2.4 to 4.4 times faster than the fastest of the three existing first-order methods we compare with, in median CPU time (Section~\ref{sec:experiments}).

\subsection{Related work}\label{sec:related}
This subsection reviews methods with complexity bounds for problems with inequality constraints, in three groups according to how they handle the constraints.

\noindent\textbf{Methods based on constrained subproblems.} At each iteration, these methods replace the constraints by a local approximation around the current point and solve the resulting constrained subproblem. The method of~\citet{CGT,CGTcorr} first reduces the constraint violation and then follows a target on the objective value. At each iteration, it solves a convex nonsmooth subproblem with a trust-region constraint, and it needs no constraint qualification. The level constrained method of~\citet{BDL} starts from a strictly feasible point and replaces each constraint by a quadratic upper model with a level that increases to zero, so that the iterates stay feasible. Each subproblem is a convex problem with quadratic constraints, which they also solve by an interior-point method. The convex majorization methods of~\citet{WZZ} also keep the iterates feasible by solving a convex subproblem built from upper models of the constraints. The cost of solving the subproblems is not included in the complexity bounds of~\citet{CGT,CGTcorr} and~\citet{WZZ}.

\noindent\textbf{Penalty and Lagrangian methods.} Penalty and augmented Lagrangian methods~\citep{KMM,LMX,GY,LiALM} solve a sequence of unconstrained or simply constrained subproblems, so unconstrained methods can be used in the inner loop. The method of~\citet{Lu2022} works on the Lagrangian in a single loop: it updates the variables by gradient descent and the multipliers by perturbed gradient ascent. The iterates of these methods need not be feasible, and for nonconvex constraints their complexity bounds assume a regularity condition, which bounds the constraint violation by the norm of the gradient of the squared violation~\citep{LMX,Lu2022}.

\noindent\textbf{Interior-point methods.} Interior-point methods keep the iterates strictly feasible and handle the constraints through the geometry near the boundary. For linear constraints, \citet{HLY} develop a first-order interior trust-region method. \citet{DS} develop a first-order barrier method for a convex feasible set with a self-concordant barrier, which measures the steps in the local norm given by the Hessian of the barrier. For nonconvex constraints, \citet{HY} minimize the logarithmic barrier function by a trust-region method that uses the Hessians of the objective and the constraints, and find an approximate Fritz John point. These methods either require structure in the constraints or use second derivatives. Our local logarithmic coordinates need neither, and give strictly feasible methods for general nonlinear nonconvex inequality constraints.

Table~\ref{tab:gap} lists these methods together with ours.

\begin{table}[!htbp]
\centering\footnotesize\setlength{\tabcolsep}{4pt}
\begin{tabular*}{\textwidth}{@{\extracolsep{\fill}}>{\raggedright\arraybackslash\leavevmode}p{3.1cm}l>{\raggedright\arraybackslash}p{3.3cm}llllc@{}}
\toprule
Method & \makecell[lb]{Inequality\\constraints} & Assumptions & Order & Feasible & \makecell[lb]{KKT\\measure} & \makecell[cb]{Computational\\complexity}\\
\midrule
\citet{CGT,CGTcorr} & nonconvex & $C^{1,1}$ & first & no & no & $\eps^{-2}$\,$^\ddagger$\\
\citet{BDL} & nonconvex & $C^{1,1}$, MFCQ & first & yes & no & $\eps^{-2}\log(1/\eps)$\\
\citet{WZZ} & nonconvex & $C^{1,1}$, Slater, bounded multipliers & first & yes & no & $\eps^{-2}$\,$^\ddagger$\\
\citet{Lu2022} & nonconvex & $C^{1,1}$, regularity$^*$ & first & no & yes & $\eps^{-3}$\\
\citet{HLY} & linear & local $C^{1,1}$\,$^\dagger$ & first & yes & no & $\eps^{-2}$\\
\citet{DS} & convex & local $C^{1,1}$\,$^\dagger$, self-concordant barrier & first & yes & no & $\eps^{-2}$\\
\citet{HY} & nonconvex & $C^{2,1}$ & second & yes & no & $\eps^{-7/4}$\,$^\ddagger$\\
\midrule
\textbf{LUR-GD (ours)} & nonconvex & $C^{1,1}$, LICQ & first & yes & yes & $\eps^{-2}$\\
\textbf{LUR-RAGD (ours)} & nonconvex & $C^{2,1}$, LICQ & first & yes & yes & $\eps^{-7/4}$\\
\bottomrule
\end{tabular*}
\caption{Orders in $\eps$ of the computational complexity, each for the stationarity measure of its paper. Order: highest order of derivatives used. Feasible: whether the iterates are feasible. KKT measure: whether this measure is equivalent to the KKT residual $M$ in~\eqref{eq:Mintro}. $^\dagger$In the local norm of the barrier. $^*$$\nu\norm{\min\{g(x),0\}}\le\norm{J(x)^\top\min\{g(x),0\}}$ for all $x$ and some $\nu>0$. $^\ddagger$The cost of solving the subproblems is not counted. LUR-GD, LUR-RAGD: gradient descent and restarted accelerated gradient descent in LUR.}
\label{tab:gap}
\end{table}

\subsection{Organization}
Section~\ref{sec:measure} states the assumptions and the KKT residual. Sections~\ref{sec:ideal} and~\ref{sec:finite} build LUR: Section~\ref{sec:ideal} introduces the centered log barrier that we minimize, the local logarithmic coordinates, and LUR in the ideal case where the map from the coordinates back to the original variables is computed exactly. Section~\ref{sec:finite} treats the practical case, where this map is computed approximately, and proves the general bound, Theorem~\ref{thm:reduction}. Sections~\ref{sec:firstorder} and~\ref{sec:acceleration} apply LUR to gradient descent and to restarted accelerated gradient descent. Section~\ref{sec:experiments} reports the experiments, and Section~\ref{sec:conclusion} concludes. The appendices contain the proofs and the details of the experiments.

\section{Problem setting and the KKT residual}\label{sec:measure}
This section introduces the basic setting of the paper. Section~\ref{sec:setting} states the assumptions. Section~\ref{sec:KKTdef} introduces the KKT residual and shows that it is a reasonable measure of accuracy.

\subsection{Setting and assumptions}\label{sec:setting}
Throughout, $\norm{\cdot}$ denotes the Euclidean norm and the induced operator norms, $\Ball_r$ is the ball of radius $r$ about zero, and $\odot$ and division of vectors are componentwise. Let $\C:=\{x\in\R^n:g(x)\ge0\}$, $\OO:=\{x\in\R^n:g(x)>0\}$ and $J(x):=Dg(x)\in\R^{m\times n}$. The points of $\OO$ are the strictly feasible points. For an index set $I\subseteq\{1,\ldots,m\}$, $g_I$ is the vector of the $g_i$ with $i\in I$, and $J_I$ is the matrix of the corresponding rows of $J$. For $x\in\C$, $A(x):=\{i:g_i(x)=0\}$ is the set of active constraints. Throughout the paper, we make the following two assumptions.
\begin{assumption}\label{ass:start}
The starting point $x^0$ is strictly feasible, that is, $x^0\in\OO$.
\end{assumption}
A strictly feasible starting point is required by many feasible methods, such as the methods of \citet{ONeillWright}, \citet{HY}, \citet{DS} and \citet{AST}. If no such point is known, one can try to find one by a Phase~I procedure~\citep[Section~11.4]{BV2004}: starting from any $\hat x$ and $\hat s:=\min_ig_i(\hat x)-1$, which satisfy $g(\hat x)>\hat s\one$, one maximizes $s$ subject to $g(x)\ge s\one$ and stops if a point with $s>0$ is found.

\begin{assumption}\label{ass:base}
The sublevel set $\KK_0:=\{x\in\C:f(x)\le f(x^0)\}$ satisfies the following three conditions.
\begin{enumerate}[label=(\roman*)]
\item \textbf{Smoothness:} the functions $f,g_1,\ldots,g_m$ are continuously differentiable on an open neighborhood of $\KK_0$, and their gradients are Lipschitz continuous there.
\item \textbf{Compactness:} the set $\KK_0$ is compact.
\item \textbf{LICQ:} for every $x\in\KK_0$, the rows of $J_{A(x)}(x)$ are linearly independent.
\end{enumerate}
\end{assumption}
Conditions~(i) and~(ii) are standard. Condition~(iii) is the linear independence constraint qualification (LICQ) at the points of $\KK_0$, which is commonly used in the constrained optimization literature~\citep{BCRZ,CRZ,WZZ}. LICQ is a mild condition, and it holds generically in the following sense: for sufficiently smooth $g$ and for almost every perturbation $u\in\R^m$, the perturbed constraints $g(x)\ge u$ satisfy LICQ at every feasible point~\citep{SpingarnRockafellar}. Assumption~\ref{ass:base} directly implies the following uniform constants.
\begin{proposition}\label{prop:constants}
Let Assumption~\ref{ass:base} hold. Then the following three statements hold.
\begin{enumerate}[label=(\roman*)]
\item \textbf{Finite value gap:} the value $f_{\inf}:=\min_{x\in\KK_0}f(x)$ is attained, and $\Delta_0:=f(x^0)-f_{\inf}$ is finite.
\item \textbf{Lipschitz continuity and smoothness:} there is $r_{\mathcal N}>0$ such that $\mathcal N:=\{x:\dist(x,\KK_0)\le2r_{\mathcal N}\}$ lies in the neighborhood of condition~(i), and there are constants $L_f,\overline{L}_f,L_g,\overline{L}_g\ge1$ such that, for all $x,y\in\mathcal N$ and $i\in\{1,\ldots,m\}$,
\[
 \begin{aligned}
 &\norm{\nabla f(x)}\le L_f, &\qquad &\norm{\nabla f(x)-\nabla f(y)}\le\overline{L}_f\norm{x-y},\\
 &\norm{\nabla g_i(x)}\le L_g, & &\norm{\nabla g_i(x)-\nabla g_i(y)}\le\overline{L}_g\norm{x-y}.
 \end{aligned}
\]
\item \textbf{Uniform LICQ constant:} the following holds:
\begin{equation}\label{eq:omega}
 \omega:=\min_{\varnothing\ne I\subseteq\{1,\ldots,m\}}
        \min_{\bar x\in\KK_0}
       \bigl(\max_{i\in I}g_i(\bar x)+\sigrow(J_I(\bar x))\bigr)>0,
\end{equation}
where $\sigrow(B):=\sqrt{\lambda_{\min}(BB^\top)}$ and $\lambda_{\min}$ denotes the smallest eigenvalue. Moreover, let $\tau:=\min\{1,\omega/2\}$. If $\bar x\in\KK_0$ and the index set $I:=\{i:g_i(\bar x)\le\tau\}$ is nonempty, then $\sigrow(J_I(\bar x))\ge\omega/2$.
\end{enumerate}
\end{proposition}
Proposition~\ref{prop:constants}(i) and~(ii) follow from the compactness of $\KK_0$, the continuity of $f$, $g$ and their gradients, and the Lipschitz continuity of the gradients in Assumption~\ref{ass:base}(i). Proposition~\ref{prop:constants}(iii) follows from LICQ and compactness: if $\omega$ were zero, some constraints active at a point of $\KK_0$ would have linearly dependent gradients. For the second part of~(iii), let $\bar x\in\KK_0$ and $I=\{i:g_i(\bar x)\le\tau\}\ne\varnothing$. The definition of $\omega$ gives $\max_{i\in I}g_i(\bar x)+\sigrow(J_I(\bar x))\ge\omega$, and $\max_{i\in I}g_i(\bar x)\le\tau\le\omega/2$, so $\sigrow(J_I(\bar x))\ge\omega/2$.

Proposition~\ref{prop:constants}(iii) says that near the boundary, not only the active constraints but also the constraints with small values have a nondegenerate Jacobian: at every $\bar x\in\KK_0$, the Jacobian $J_I(\bar x)$ of the constraints with $g_i(\bar x)\le\tau$ satisfies $\sigrow(J_I(\bar x))\ge\omega/2$.

\subsection{The KKT residual}\label{sec:KKTdef}
In this subsection, we show that, at feasible points, the KKT residual plays the same role for constrained problems as the gradient norm for unconstrained problems. It measures the first-order decrease of $f$, as the gradient norm does without constraints.
A point $x$ is a KKT point of~\eqref{eq:problem} if there is a multiplier $\mu$ with
\begin{equation}\label{eq:KKT}
 \nabla f(x)-J(x)^\top\mu=0,\qquad
 \mu\ge0,\quad g(x)\ge0,\quad g(x)\odot\mu=0.
\end{equation}
For a point $x\in\R^n$, we define the \emph{KKT residual} as
\begin{equation}\label{eq:closedM}
 \begin{split}
 M(x)&:=\min_{\mu\ge0}\E(x,\mu),\\
 \E(x,\mu)^2&:=\norm{\nabla f(x)-J(x)^\top\mu}^2
                         +\norm{g(x)\odot\mu}^2{+\norm{\min\{g(x),0\}}^2}.
 \end{split}
\end{equation}
The first term of $\E$ is the stationarity error, the second is the complementarity error, and the third is the constraint violation, which is zero at feasible points. We define an \emph{$\eps$-KKT point} as a point $x$ with $M(x)\le\eps$. For every $x\in\R^n$, the minimum in~\eqref{eq:closedM} is attained: the third term of $\E$ does not depend on $\mu$, so minimizing $\E(x,\cdot)$ over $\mu\ge0$ is a nonnegative least-squares problem, which always has a solution~\citep[Chapter~23]{LawsonHanson}.

All points generated by LUR are strictly feasible (Lemma~\ref{lem:finite}), so we use $M$ only at feasible points, where its third term is zero and
\begin{equation}\label{eq:Mfeasible}
 M(x)=\min_{\mu\ge0}\bigl(\norm{\nabla f(x)-J(x)^\top\mu}^2+\norm{g(x)\odot\mu}^2\bigr)^{1/2},\qquad x\in\C.
\end{equation}
At feasible points, the KKT residual~\eqref{eq:Mfeasible} plays the role that the gradient norm plays without constraints, that is, it measures how much the linear model of $f$ can decrease over a step of unit length. Without constraints, this largest decrease is the gradient norm,
\[
 \norm{\nabla f(x)}=-\min_{\norm{d}\le1}\nabla f(x)^\top d .
\]
With constraints, the step must also keep the linearized constraints satisfied, and the largest decrease becomes
\begin{equation}\label{eq:chi}
 \chi(x):=-\min\bigl\{\nabla f(x)^\top d:\ g(x)+J(x)d\ge0,\ \norm{d}\le1\bigr\},\qquad x\in\C.
\end{equation}
Without constraints, $\chi(x)=M(x)=\norm{\nabla f(x)}$. The next proposition shows that, at feasible points, $\chi$ and $M$ differ by at most the factor $\sqrt{m+1}$.
\begin{proposition}[KKT residual and first-order decrease]\label{prop:chi}
For every $x\in\C$,
\begin{equation}\label{eq:chiequiv}
 M(x)\le\chi(x)\le\sqrt{m+1}\,M(x).
\end{equation}
\end{proposition}
\begin{proof}See Appendix~\ref{proof:prop:chi}.\end{proof}
Hence the KKT residual is a meaningful counterpart of the gradient norm for constrained problems.

\section{The centered log barrier in local logarithmic coordinates}\label{sec:reformulation}\label{sec:ideal}\label{sec:potential}
In this section, we first propose the centered log barrier, whose minimization keeps every iterate strictly feasible and whose approximate stationary points are approximate KKT points of~\eqref{eq:problem}. The centered log barrier is not easy to minimize directly, because its gradient is not globally Lipschitz continuous. We therefore minimize it in local logarithmic coordinates, which are rebuilt as the iterates move. Section~\ref{sec:atlas} introduces these coordinates and shows that the centered log barrier is smooth in them. Section~\ref{sec:idealscheme} describes the general scheme in the ideal case, where the original variables can be recovered from the coordinates exactly. At a base point, a local method, such as gradient descent or accelerated gradient descent, runs in the coordinates built at this point. It either decreases the centered log barrier by a fixed amount, or finds a point with a small gradient in these coordinates. In the first case, its output is mapped back to the original variables, and this point becomes the next base point, at which new coordinates are built. In the second case, LUR stops, and we show that this point is an $\eps$-KKT point of~\eqref{eq:problem}. Section~\ref{sec:finite} considers the practical case, in which the original variables can only be recovered from the coordinates approximately.

We begin with the centered log barrier. Our methods minimize
\begin{equation}\label{eq:centered}
 P_\lambda(x):=f(x)+\lambda\sum_{i=1}^m\phi\bigl(g_i(x)/g_i^0\bigr),\qquad x\in\OO,
\end{equation}
where $g_i^0:=g_i(x^0)>0$, $\phi(t):=t-1-\log t$, and the parameter $\lambda>0$ is fixed in proportion to $\eps$. Here $\phi$ is the logarithmic barrier $-\log t$ minus its tangent line $1-t$ at $t=1$. We subtract this tangent line because the classical reformulation $f(x)-\lambda\sum_{i=1}^m\log(g_i(x)/g_i^0)$ can be unbounded below when $\C$ is unbounded: along a direction in which $g_i(x)\to\infty$, the term $-\lambda\log(g_i(x)/g_i^0)$ tends to $-\infty$. With the tangent line subtracted, $\phi\ge0$ and $\phi(1)=0$, so the barrier term in~\eqref{eq:centered} is nonnegative and vanishes at $x^0$. Because each term $\phi(g_i(x)/g_i^0)$ attains its minimum value $0$ at $x=x^0$, we call $P_\lambda$ the \emph{centered log barrier}. Consequently, $P_\lambda\ge f$ on $\OO$ and $P_\lambda(x^0)=f(x^0)$, and therefore every $\bar x$ with $P_\lambda(\bar x)\le P_\lambda(x^0)$ satisfies
\begin{equation}\label{eq:levelpreserve}
 f(\bar x)\le P_\lambda(\bar x)\le P_\lambda(x^0)=f(x^0).
\end{equation}
In other words, the sublevel set $\{x\in\OO:P_\lambda(x)\le P_\lambda(x^0)\}$ lies in $\KK_0$. This set is also closed, because $P_\lambda(x)\to\infty$ as $\min_ig_i(x)\to0$, so it is compact.

As a result, every point produced by a method that decreases $P_\lambda$ lies in $\KK_0$, where the constants of Proposition~\ref{prop:constants} hold. In addition, $P_\lambda$ attains its minimum $P_{\lambda,\inf}:=\min_{x\in\OO}P_\lambda(x)$ on this compact set, and its value gap is bounded by that of $f$:
\begin{equation}\label{eq:Pgap}
 P_\lambda(x^0)-P_{\lambda,\inf}\le f(x^0)-f_{\inf}=\Delta_0,
\end{equation}
because $P_{\lambda,\inf}\ge f_{\inf}$ by~\eqref{eq:levelpreserve}. The next proposition connects the centered log barrier with~\eqref{eq:problem}: approximate stationary points of $P_\lambda$ are approximate KKT points of~\eqref{eq:problem}. Thus $x$ is an $\eps$-KKT point once $\norm{\nabla P_\lambda(x)}$ and $\lambda$ are both of order $\eps$.
\begin{proposition}[Small gradient of the centered log barrier]\label{prop:xKKT}
Suppose Assumption~\ref{ass:base} holds, $\lambda>0$, and $x\in\KK_0\cap\OO$. Then $\mu:=\lambda\one/g(x)$ is positive, and
\begin{equation}\label{eq:xKKT}
 M(x)\le\E(x,\mu)\le\norm{\nabla P_\lambda(x)}+\lambda\sqrt m\,(1+wL_g),\qquad w:=\norm{(1/g_i^0)_{i=1}^m}.
\end{equation}
\end{proposition}
\begin{proof}See Appendix~\ref{proof:prop:xKKT}.\end{proof}

\subsection{Local logarithmic coordinates}\label{sec:atlas}\label{sec:idealsmoothness}
In this subsection, we build the local coordinates and show that $P_\lambda$ is smooth in them, with constants that do not depend on the distance to the boundary.

\paragraph{Design of the local coordinates.}
We build the coordinates at a point $\bar x\in\KK_0\cap\OO$, called the \emph{base point}. The Lipschitz constant of the gradient of the barrier term $\lambda\phi(g_i(x)/g_i^0)$ in~\eqref{eq:centered} blows up only as $g_i(x)\to0$, so we build the coordinates from the constraints with small values at $\bar x$. With the threshold $\tau=\min\{1,\omega/2\}$ of Proposition~\ref{prop:constants}, where $\omega$ is defined in~\eqref{eq:omega}, we call the constraints in
\begin{equation}\label{eq:nearactive}
 I=I(\bar x):=\{i:0<g_i(\bar x)\le\tau\}
\end{equation}
\emph{near-active} at $\bar x$. The set $I$ depends on $\bar x$; we keep $\bar x$ fixed and write $I$ for $I(\bar x)$ whenever the base point is clear. The other constraints satisfy $g_j(\bar x)>\tau$, and they stay larger than $\tau/2$ near $\bar x$ (Lemma~\ref{lem:atlasbounds} in Appendix~\ref{proof:lem:atlas}). Their barrier terms $\lambda\phi(g_j(x)/g_j^0)$ are therefore Lipschitz smooth near $\bar x$, with a constant that does not depend on $\bar x$.

{We build the local coordinates from two parts: one coordinate $u_i=-\log\bigl(g_i(x)/g_i(\bar x)\bigr)$ for each near-active constraint $i\in I$, and coordinates for the directions in which the near-active constraints do not change to first order. For the second part, let $Z_{\bar x}\in\R^{n\times(n-|I|)}$ be a matrix whose columns form an orthonormal basis of the null space $\ker J_I(\bar x)=\{d\in\R^n:\nabla g_i(\bar x)^\top d=0\ \text{for all}\ i\in I\}$, with $Z_{\bar x}:=\mathrm{Id}$, the $n\times n$ identity matrix, if $I=\varnothing$. This null space has dimension $n-|I|$, because $J_I(\bar x)$ has full row rank by Proposition~\ref{prop:constants}(iii). Such a matrix $Z_{\bar x}$ is not unique, but the analysis in this paper does not depend on its choice. In computations, we take $Z_{\bar x}$ to be the last $n-|I|$ columns of the orthogonal factor in the QR factorization~\eqref{eq:linalg:qr} of $J_I(\bar x)^\top$.} The \emph{local logarithmic coordinates} at $\bar x$, or \emph{local coordinates} for short, are given by the coordinate map
\begin{equation}\label{eq:coords}
 \Phi_{\bar x}\colon\OO\to\R^{n-|I|}\times\R^{|I|},\qquad
 \Phi_{\bar x}(x):=\Bigl(Z_{\bar x}^\top(x-\bar x),\ \Bigl(-\log\frac{g_i(x)}{g_i(\bar x)}\Bigr)_{i\in I}\Bigr),
\end{equation}
and we write $z=(v,u):=\Phi_{\bar x}(x)$, so that $v=Z_{\bar x}^\top(x-\bar x)$ and $u_i=-\log\bigl(g_i(x)/g_i(\bar x)\bigr)$ for $i\in I$.

The coordinate $u_i$ satisfies $g_i(x)=g_i(\bar x)e^{-u_i}$. Then the term $-\log g_i(x)$, which appears in the barrier term $\lambda\phi(g_i(x)/g_i^0)$, is linear in $u_i$:
\[
 -\log g_i(x)=-\log g_i(\bar x)+u_i,
\]
so its gradient with respect to $u$ is constant, however small $g_i(x)$ is. The coordinate $v$ measures $x-\bar x$ along $\ker J_I(\bar x)$, that is, along the directions in which the near-active constraints do not change to first order. The base point has coordinates $\Phi_{\bar x}(\bar x)=0$, and if $I=\varnothing$, then $v=x-\bar x$.

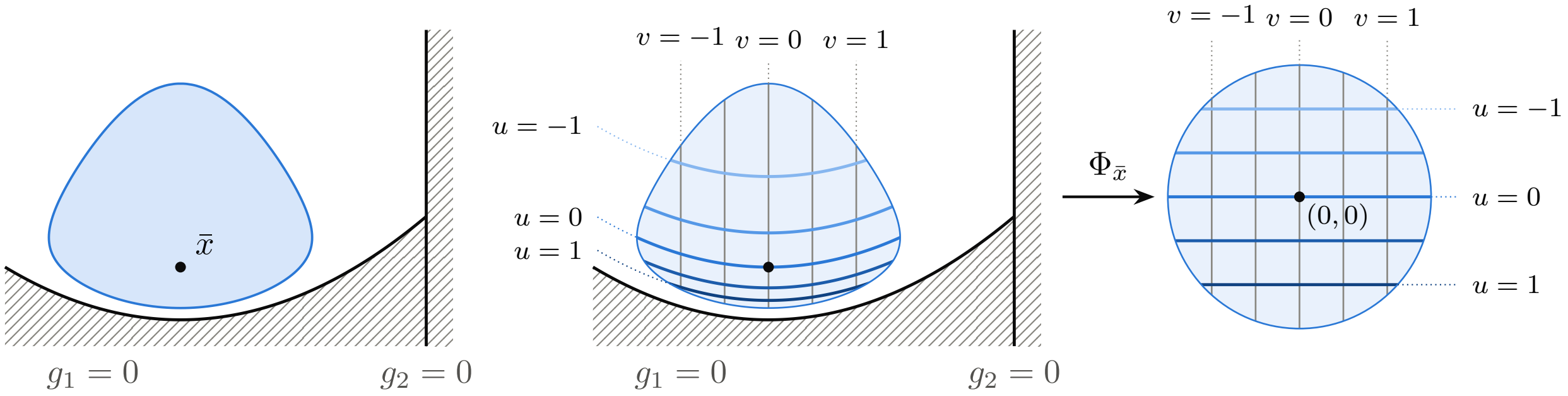
\begin{figure}[!htbp]
\centering
\begin{tikzpicture}[x=0.92cm,y=0.92cm,font=\small,ann/.style={font=\small,text=inkmuted},lab/.style={font=\scriptsize},
  lead/.style={densely dotted,line width=0.4pt}]
\def\q{0.15}\def\ga{0.6}\def\R{1.5}\def\Ll{2.0}\def\L{2.8}\def\B{2.8}
\def\figtwobd{%
  \fill[pattern=north east lines,pattern color=inkaxis]
    plot[smooth,samples=60,domain=-\Ll:\L] (\x,{\q*\x*\x}) -- (\L,-0.3) -- (-\Ll,-0.3) -- cycle;
  \draw[line width=0.9pt,inkdark] plot[smooth,samples=60,domain=-\Ll:\L] (\x,{\q*\x*\x});
  \fill[pattern=north east lines,pattern color=inkaxis] (\B,-0.3) rectangle (\B+0.3,3.3);
  \draw[line width=0.9pt,inkdark] (\B,-0.3) -- (\B,3.3);
  \node[ann,anchor=north] at (-1.0,-0.32) {$g_1=0$};
  \node[ann,anchor=north] at (\B,-0.32) {$g_2=0$};
}
\def\figtwoegg{plot[smooth cycle,samples=90,domain=0:356] ({\R*cos(\x)},{\q*(\R*cos(\x))^2+\ga*exp(-\R*sin(\x))})}
\figtwobd
\fill[band1,opacity=0.55] \figtwoegg;
\draw[band4,line width=0.7pt] \figtwoegg;
\fill[inkdark] (0,\ga) circle (1.6pt);
\node[anchor=south west,font=\small] at (0.02,\ga) {$\bar x$};
\node[font=\small] at (0.4,-1.3) {(a) a neighborhood of $\bar x$};
\begin{scope}[shift={(6.7,0)}]
\figtwobd
\fill[band1,opacity=0.3] \figtwoegg;
\begin{scope}
\clip \figtwoegg;
\foreach \s in {-1,-0.5,0,0.5,1}{
  \draw[inkaxis,line width=0.5pt] plot[smooth,samples=30,domain=-1.6:1.6] ({\s},{\q*\s*\s+\ga*exp(-\x)});
}
\foreach \k/\c in {-1/band2,-0.5/band3,0/band4,0.5/band5,1/band6}{
  \draw[\c,line width=0.9pt] plot[smooth,samples=40,domain=-1.6:1.6] (\x,{\q*\x*\x+\ga*exp(-\k)});
}
\end{scope}
\draw[band4,line width=0.5pt] \figtwoegg;
\foreach \k/\c in {-1/band2,0/band4,1/band6}{
  \pgfmathsetmacro{\vv}{-sqrt(\R*\R-\k*\k)}
  \draw[\c,lead] plot[smooth,samples=20,domain=-1.95:\vv] (\x,{\q*\x*\x+\ga*exp(-\k)});
  \node[lab,anchor=east] at (-1.97,{\q*1.95*1.95+\ga*exp(-\k)}) {$u=\k$};
}
\foreach \s in {-1,0,1}{
  \pgfmathsetmacro{\uu}{-sqrt(\R*\R-\s*\s)}
  \draw[inkaxis,lead] (\s,{\q*\s*\s+\ga*exp(-\uu)}) -- (\s,2.95);
  \node[lab,anchor=south] at (\s,2.95) {$v=\s$};
}
\fill[inkdark] (0,\ga) circle (1.6pt);
\node[font=\small] at (0.4,-1.3) {(b) level sets of $u$ and $v$};
\end{scope}
\draw[-{Stealth[length=2.2mm]},line width=0.8pt,inkdark] (10.05,1.4) -- (11.1,1.4)
  node[midway,above=1pt,font=\small] {$\Phi_{\bar x}$};
\begin{scope}[shift={(12.75,1.4)}]
\fill[band1,opacity=0.3] (0,0) circle (\R);
\begin{scope}
\clip (0,0) circle (\R);
\foreach \s in {-1,-0.5,0,0.5,1}{ \draw[inkaxis,line width=0.5pt] (\s,-\R) -- (\s,\R); }
\foreach \k/\c in {-1/band2,-0.5/band3,0/band4,0.5/band5,1/band6}{
  \draw[\c,line width=0.9pt] (-\R,{-\k}) -- (\R,{-\k});
}
\end{scope}
\draw[band4,line width=0.5pt] (0,0) circle (\R);
\foreach \k/\c in {-1/band2,0/band4,1/band6}{
  \pgfmathsetmacro{\vv}{sqrt(\R*\R-\k*\k)}
  \draw[\c,lead] (\vv,{-\k}) -- (1.8,{-\k});
  \node[lab,anchor=west] at (1.82,{-\k}) {$u=\k$};
}
\foreach \s in {-1,0,1}{
  \pgfmathsetmacro{\uu}{sqrt(\R*\R-\s*\s)}
  \draw[inkaxis,lead] (\s,\uu) -- (\s,1.8);
  \node[lab,anchor=south] at (\s,1.8) {$v=\s$};
}
\fill[inkdark] (0,0) circle (1.6pt);
\node[anchor=north west,font=\scriptsize,inner sep=1pt] at (0.03,-0.03) {$(0,0)$};
\node[font=\small] at (0.1,-2.7) {(c) the coordinates $z=(v,u)$};
\end{scope}
\end{tikzpicture}
\caption{Local coordinates at a base point $\bar x$, for $n=m=2$, with one near-active constraint $g_1$ and one constraint $g_2$ that is not near-active. (a)~A neighborhood of $\bar x$ in the original variables $x$. (b)~The same neighborhood with the level sets of $u$ (blue) and of $v$ (gray). (c)~The map $\Phi_{\bar x}$ takes this neighborhood to a ball, the level sets to straight lines, and $\bar x$ to $(0,0)$.}
\label{fig:local}
\end{figure}

Figure~\ref{fig:local} shows these coordinates for $n=2$ and $m=2$, with one near-active constraint $g_1$, so that $I=\{1\}$, and one other constraint $g_2$. Figure~\ref{fig:local}(a) shows a neighborhood of $\bar x$ in the original variables. In Figure~\ref{fig:local}(b), each blue curve is a level set of $g_1$. On it, $u$ is fixed, and changing $v$ moves $x$ along the curve. On each gray line, $v$ is fixed, and changing $u$ moves $x$ along the line. The blue curves are drawn at $u=-1,-0.5,0,0.5,1$. In $x$, the gaps between consecutive blue curves become shorter as the curves approach the boundary $g_1=0$. In Figure~\ref{fig:local}(c), the map $\Phi_{\bar x}$ takes the neighborhood to a ball centered at $(0,0)$, and the blue curves become horizontal lines with equal gaps. The constraint $g_2$ is not near-active at $\bar x$, so we build no coordinate from it. Its boundary stays away from $\bar x$, and its barrier term remains Lipschitz smooth in the new coordinates.

We next check that $\Phi_{\bar x}$ indeed defines local coordinates near $\bar x$, that is, it maps a neighborhood of $\bar x$ one-to-one onto a neighborhood of $0$, with a continuously differentiable inverse. The Jacobian of $\Phi_{\bar x}$ at $\bar x$ is
\begin{equation}\label{eq:Dphi}
 D\Phi_{\bar x}(\bar x)= \begin{pmatrix}Z_{\bar x}^\top\\-\mathrm{Diag}\bigl(g_I(\bar x)\bigr)^{-1}J_I(\bar x)\end{pmatrix}.
\end{equation}
It is invertible. Indeed, Proposition~\ref{prop:constants}(iii) gives $\sigrow(J_I(\bar x))\ge\omega/2>0$, so $J_I(\bar x)$ has full row rank, and the rows of $Z_{\bar x}^\top$ complete its rows to a basis of $\R^n$. By the inverse function theorem, $\Phi_{\bar x}$ is therefore one-to-one near $\bar x$, with a continuously differentiable inverse.

We need this inverse to map points in the coordinates $z$ back to the original variables $x$. Given $z$, it gives the point $x$ whose coordinates are $z$, that is, the solution of the equation $\Phi_{\bar x}(x)=z$. We denote this solution by $X_{\bar x}(z)$ and call $X_{\bar x}$ the \emph{inverse coordinate map}. In general, this equation has no closed-form solution and has to be solved numerically. The inverse function theorem does not say how large the neighborhood is. The next lemma shows that, for every $z$ in a ball whose radius does not depend on $\bar x$, this equation has exactly one solution near $\bar x$. Set
\begin{equation}\label{eq:atlasparams}
 r_x:=\min\left\{r_{\mathcal N},\frac\tau{2\sqrt m\,\overline{L}_g},\frac\tau{2L_g}\right\},\qquad
 R:=\min\{1,\tau r_x/(4e)\},
\end{equation}
where $r_{\mathcal N}>0$ is the radius in Proposition~\ref{prop:constants}(ii). In Lemma~\ref{lem:atlas}, $r_x$ is the radius of a ball around $\bar x$ in the original variables, and $R$ is the radius of a ball around $0$ in the coordinates $z$.
\begin{lemma}[A uniform neighborhood for the local coordinates]\label{lem:atlas}
Let Assumption~\ref{ass:base} hold and $\bar x\in\KK_0\cap\OO$. Then, for every $z$ with $\norm z\le R$, the equation $\Phi_{\bar x}(x)=z$ has exactly one solution in the closed ball $\overline\Ball_{r_x}(\bar x)$, and this solution is strictly feasible.
\end{lemma}
\begin{proof}See Appendix~\ref{proof:lem:atlas}.\end{proof}

By Lemma~\ref{lem:atlas}, the inverse coordinate map $X_{\bar x}\colon\overline\Ball_R\to\R^n$ is well defined, and $X_{\bar x}(z)$ is strictly feasible. In this section, we assume that $X_{\bar x}(z)$ can be computed exactly. For nonlinear $g$, this requires solving a nonlinear equation, and Section~\ref{sec:finite} replaces it by a fixed number of linear solves.

\paragraph{Lipschitz smoothness of $P_\lambda$ in the local coordinates.}
We now show that $P_\lambda$ is Lipschitz smooth in the local coordinates, with constants that do not depend on $\bar x$. In these coordinates, $P_\lambda$ becomes
\[
 F_{\bar x,\lambda}(z):=P_\lambda(X_{\bar x}(z)),\qquad \norm z\le R.
\]
In $P_\lambda$, only the logarithms $-\lambda\log g_i(x)$ blow up near the boundary. By~\eqref{eq:coords}, the logarithms of the near-active constraints are linear in $u$ (Figure~\ref{fig:coords}(b)), and the other constraints stay larger than $\tau/2$ by Lemma~\ref{lem:atlasbounds}. Hence no derivative of $F_{\bar x,\lambda}$ contains $1/g_i$ with a small $g_i$.
\begin{lemma}[Lipschitz smoothness in the local coordinates]\label{lem:exactsmooth}
Let Assumption~\ref{ass:base} hold, $\bar x\in\KK_0\cap\OO$ and $0\le\lambda\le1$. Then $F_{\bar x,\lambda}$ and $\nabla F_{\bar x,\lambda}$ are $L_F$-Lipschitz and $\overline L_F$-Lipschitz on $\Ball_R$, with constants $L_F,\overline L_F,\overline{\overline L}_F$ given in Appendix~\ref{proof:lem:exactsmooth}, which do not depend on $\bar x$ or on how close $\bar x$ is to the boundary. If in addition $f$ and $g$ are twice continuously differentiable on $\mathcal N$ with Lipschitz continuous Hessians, then $\overline{\overline L}_F$ is a Lipschitz constant of $\nabla^2F_{\bar x,\lambda}$ on $\Ball_{R}$.
\end{lemma}
\begin{proof}See Appendix~\ref{proof:lem:exactsmooth}.\end{proof}

\subsection{LUR in exact coordinates}\label{sec:idealscheme}\label{sec:exactKKT}\label{sec:KKTresidual}
In this subsection, we describe the structure of LUR and its stopping test, and we show that, with a suitable choice of $\lambda$, the point returned by the framework is an $\eps$-KKT point of~\eqref{eq:problem}.

\begin{figure}[!htbp]
\centering
\begin{tikzpicture}[x=1.0cm,y=1.0cm,font=\small,
  ann/.style={font=\small,text=inkmuted}]
\begin{scope}[xscale=2.0,yscale=1.5]
\def\rho{0.62}
\fill[pattern=north east lines,pattern color=inkaxis] (-0.6,-0.2) rectangle (1.8,0);
\draw[line width=0.9pt,inkdark] (-0.6,0) -- (1.8,0);
\foreach \ax/\ay/\c in {0/2.0/band2,0.5/1.143/band3,1.0/0.653/band5}{
  \fill[\c,opacity=0.35] plot[smooth cycle,samples=72,domain=0:355] ({\ax+\rho*cos(\x)},{\ay*exp(-0.45*sin(\x))});
  \draw[\c,line width=0.6pt] plot[smooth cycle,samples=72,domain=0:355] ({\ax+\rho*cos(\x)},{\ay*exp(-0.45*sin(\x))});
}
\foreach \xa/\ya/\xb/\yb in {0/2.0/0.25/1.512,0.25/1.512/0.5/1.143,0.5/1.143/0.75/0.864,0.75/0.864/1.0/0.653}{
  \draw[-{Stealth[length=1.8mm]},inkdark,line width=0.7pt] (\xa,\ya) -- (\xb,\yb);
}
\coordinate (P0) at (0,2.0);
\coordinate (P1) at (0.25,1.512);
\coordinate (A2) at (0.5,1.143);
\coordinate (A3) at (0.75,0.864);
\coordinate (P4) at (1.0,0.653);
\node[anchor=east,font=\small] at (-0.03,2.02) {$x^0$};
\node[anchor=west,font=\small] at (0.28,1.53) {$x^1$};
\node[anchor=east,font=\small] at (0.47,1.15) {$x^2$};
\node[anchor=north east,font=\small] at (0.74,0.85) {$x^3$};
\node[anchor=west,font=\small] at (1.03,0.65) {$x^4$};
\node[ann,anchor=east] at (-0.62,0) {$g(x)=0$};
\node[font=\small] at (0.6,-0.6) {(a) original variables $x$};
\end{scope}
\foreach \p in {P0,P1,A2,A3,P4}{\fill[inkdark] (\p) circle (1.3pt);}
\begin{scope}[xshift=6.61cm,yshift=1.913cm]
 \fill[band3,opacity=0.35] (0,0) circle (0.75);
 \draw[band5,line width=0.7pt] (0,0) circle (0.75);
 \coordinate (O) at (0,0);
 \coordinate (Z) at (0.5,-0.45);
 \fill[inkdark] (O) circle (1.3pt);
 \node[anchor=north,font=\small] at (-0.02,-0.08) {$0$};
 \draw[-{Stealth[length=1.8mm]},inkdark,line width=0.7pt] (O) -- (Z);
 \fill[inkdark] (Z) circle (1.3pt);
 \node[anchor=west,font=\small] at (0.52,-0.47) {$z$};
 \node[anchor=south,font=\small] at (0,0.8) {$\overline\Ball_R$};
 \node[font=\small] at (0,-2.82) {(b) local coordinates $z$};
\end{scope}
\draw[-{Stealth[length=2mm]},band6,line width=0.7pt,shorten <=4pt,shorten >=4pt]
  (A2) to[bend left=22] node[midway,above,font=\small] {$\Phi_{x^2}$} (O);
\draw[-{Stealth[length=2mm]},band6,line width=0.7pt,shorten <=4pt,shorten >=4pt]
  (Z) to[bend left=18] node[midway,below,font=\small] {$X_{x^2}$} (A3);
\end{tikzpicture}
\caption{LUR in exact coordinates. (a)~Base points $x^0,\ldots,x^4$ in the original variables. The shaded sets $X_{x^k}(\overline\Ball_R)$ become thinner in the normal direction as $x^k$ approaches the boundary. The framework builds such a set at every base point; for clarity, only those for $k=0,2,4$ are drawn. (b)~At every base point, the local method works in the same ball $\overline\Ball_R$. The curved arrows show the coordinates at the base point $x^2$: $\Phi_{x^2}$ maps $x^2$ to $0$, and $X_{x^2}$ maps the point $z$ returned by the local method to the next base point $x^3$. Each move to a new base point decreases $P_\lambda$ by at least $\Delta_\lambda$.}
\label{fig:scheme}
\end{figure}
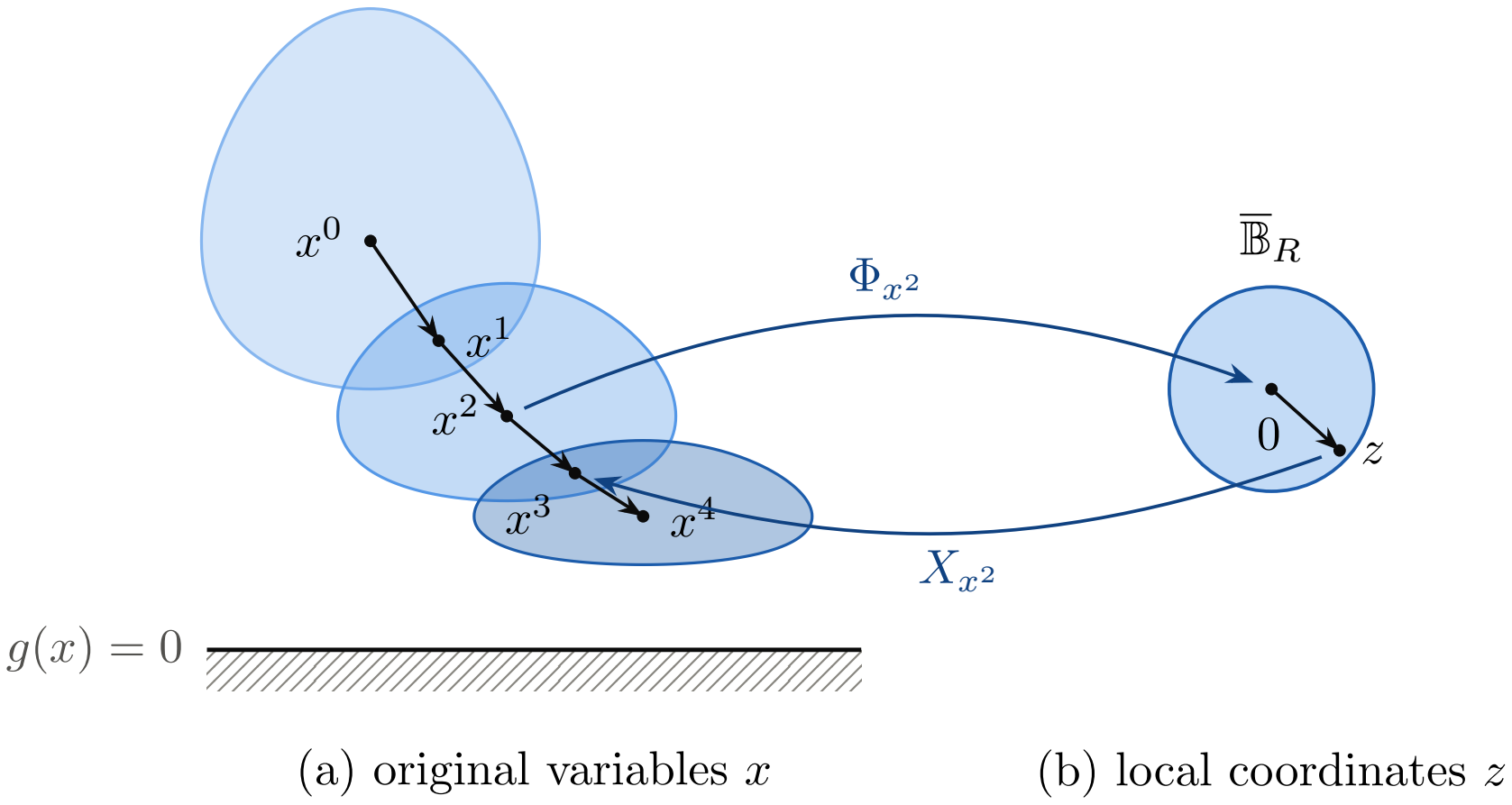

\paragraph{Structure of the framework.}
Starting from the given point $x^0$, the framework generates a sequence of base points $x^0,x^1,x^2,\ldots$ and builds new local coordinates at each of them. At the base point $x^k$, it performs the following steps.
\begin{enumerate}[label=\arabic*.]
\item Build the local coordinates at $x^k$. Then run a local method, which is an unconstrained method such as gradient descent, on $F_{x^k,\lambda}$, starting from the origin $z=0$ of the local coordinates and keeping its points $z$ in $\overline\Ball_R$. The local method returns a point $z$ in one or both of the following two cases:
\begin{enumerate}[label=(\roman*)]
\item $z$ satisfies $F_{x^k,\lambda}(z)\le F_{x^k,\lambda}(0)-\Delta_\lambda$, where the constant $\Delta_\lambda>0$ may depend on the local method and on $\lambda$ but not on $x^k$;
\item $z$ satisfies $\norm{\nabla F_{x^k,\lambda}(z)}\le\lambda$.
\end{enumerate}
\item In case~(i), set $x^{k+1}=X_{x^k}(z)$, and repeat these steps at $x^{k+1}$.
\item In case~(ii), stop and return $X_{x^k}(z)$. The condition in~(ii) is the stopping test of the framework, and $X_{x^k}(z)$ is an $\eps$-KKT point by Proposition~\ref{prop:exactKKT} below.
\end{enumerate}
If both cases hold, either step~2 or step~3 can be taken. The local function $F_{x^k,\lambda}$ is defined only on $\overline\Ball_R$, because the inverse coordinate map $X_{x^k}$ is defined only on this ball (Lemma~\ref{lem:atlas}), and it is Lipschitz smooth there, with constants that do not depend on $x^k$ (Lemma~\ref{lem:exactsmooth}). A local method that keeps its points in $\overline\Ball_R$ can therefore be analyzed in the coordinates $z$, once for all base points, and it achieves the same decrease $\Delta_\lambda>0$ at every base point, however close the base point is to the boundary (Figure~\ref{fig:scheme}). It can keep its points in $\overline\Ball_R$, because at each base point it only needs a decrease of $\Delta_\lambda$ or a small gradient, and it can obtain either one within a ball around $z=0$. If the local method is one gradient step from $z=0$, then $\Delta_\lambda$ can be taken to be of order $\lambda^2$. If the local method is one epoch of the restarted accelerated gradient descent of~\citet{LiLin}, then $\Delta_\lambda$ can be taken to be of order $\lambda^{3/2}$ when $f$ and $g$ have Lipschitz continuous Hessians. Sections~\ref{sec:firstorder} and~\ref{sec:acceleration} give more details, including the step size of gradient descent and the restart rule of restarted accelerated gradient descent that keep their points in $\overline\Ball_R$.

However, the local function is defined only near its base point and changes from one base point to the next, so it is unclear whether the decreases of different local functions add up. To see that they do, we turn each decrease into a decrease of the global function $P_\lambda$. Since $F_{x^k,\lambda}(z)=P_\lambda(X_{x^k}(z))$, $x^{k+1}=X_{x^k}(z)$ and $X_{x^k}(0)=x^k$, case~(i) gives
\begin{equation}\label{eq:exacttransfer}
 P_\lambda(x^{k+1})=F_{x^k,\lambda}(z)
 \le F_{x^k,\lambda}(0)-\Delta_\lambda
 =P_\lambda(x^k)-\Delta_\lambda.
\end{equation}
Summing~\eqref{eq:exacttransfer} over the base points and using $P_\lambda(x^0)-P_\lambda(x^k)\le\Delta_0$ from~\eqref{eq:Pgap}, we find at most $\Delta_0/\Delta_\lambda$ base points before the framework returns a point, so the local method is run at most $\Delta_0/\Delta_\lambda+1$ times. All of them lie in $\KK_0$ by~\eqref{eq:levelpreserve}, so Lemma~\ref{lem:exactsmooth} holds at each of them. It remains to show that the point returned by the framework is an $\eps$-KKT point.

\paragraph{Stopping test.}
The local method sees only the gradient of $F_{\bar x,\lambda}$, not the gradient of $P_\lambda$ used in Proposition~\ref{prop:xKKT}. The next proposition shows that a small gradient of $F_{\bar x,\lambda}$ still gives an approximate KKT point.
\begin{proposition}[Stopping test in exact coordinates]\label{prop:exactKKT}
Let $\norm z\le R$, $x=X_{\bar x}(z)$ and $\norm{\nabla F_{\bar x,\lambda}(z)}\le\lambda$. Then
\begin{equation}\label{eq:exactKKTbound}
 M(x)\le\norm{\nabla F_{\bar x,\lambda}(z)}
                         +\lambda\sqrt m\,(1+wL_g).
\end{equation}
\end{proposition}
\begin{proof}See Appendix~\ref{proof:prop:exactKKT}.\end{proof}
The second term in~\eqref{eq:exactKKTbound} is the same as in~\eqref{eq:xKKT}: it comes from the barrier itself and is of order $\lambda$. The barrier parameter therefore has to be proportional to $\eps$, and we set
\begin{equation}\label{eq:certscale}
 \Gamma:=1+\sqrt m\,(1+wL_g),\qquad \lambda:=\eps/\Gamma.
\end{equation}
With this choice, the test $\norm{\nabla F_{\bar x,\lambda}(z)}\le\lambda$ gives $M(x)\le\Gamma\lambda=\eps$. The next theorem bounds the number of runs of the local method before the framework returns an $\eps$-KKT point.
\begin{theorem}[Local-to-global bound in exact coordinates]\label{thm:exactreduction}
Let Assumption~\ref{ass:base} hold, and fix $\lambda=\eps/\Gamma\le1$. Suppose that at every base point $x^k\in\KK_0\cap\OO$, a local method keeps its points $z$ in $\overline\Ball_R$ and returns a point $z$ in one or both of the following two cases:
\begin{enumerate}[label=(\roman*)]
\item $F_{x^k,\lambda}(z)\le F_{x^k,\lambda}(0)-\Delta_\lambda$;
\item $\norm{\nabla F_{x^k,\lambda}(z)}\le\lambda$,
\end{enumerate}
where $\Delta_\lambda>0$ may depend on $\lambda$ but not on $x^k$. In case~(i), set $x^{k+1}=X_{x^k}(z)$; in case~(ii), stop and return $X_{x^k}(z)$. Then case~(i) occurs at most $\lfloor\Delta_0/\Delta_\lambda\rfloor$ times, and the output is a strictly feasible $\eps$-KKT point.
\end{theorem}
\begin{proof}
Each new base point $X_{x^k}(z)$ is strictly feasible by Lemma~\ref{lem:atlas}, and~\eqref{eq:exacttransfer} gives $P_\lambda(X_{x^k}(z))\le P_\lambda(x^k)-\Delta_\lambda$. By induction, every base point $x^k$ satisfies $P_\lambda(x^k)\le P_\lambda(x^0)$, so it lies in $\KK_0$ by~\eqref{eq:levelpreserve}. If case~(i) occurs $N$ times, summing~\eqref{eq:exacttransfer} over these $N$ occurrences and using~\eqref{eq:Pgap} gives $N\Delta_\lambda\le P_\lambda(x^0)-P_\lambda(x^N)\le\Delta_0$. Hence $N\le\lfloor\Delta_0/\Delta_\lambda\rfloor$, and the local method is run at most $\lfloor\Delta_0/\Delta_\lambda\rfloor+1$ times. The last run of the local method returns a point $z$ in case~(ii), and Proposition~\ref{prop:exactKKT} and~\eqref{eq:certscale} give $M(X_{x^k}(z))\le\eps$. The output $X_{x^k}(z)$ is strictly feasible by Lemma~\ref{lem:atlas}.
\end{proof}

Before ending this section, it is important to note that this version of LUR evaluates $X_{x^k}(z)$ exactly, which for nonlinear $g$ requires solving the nonlinear equation $\Phi_{x^k}(x)=z$. Section~\ref{sec:finite} introduces a version of LUR that replaces this solve by a fixed number of linear solves.

\section{LUR in computable coordinates}\label{sec:finite}\label{sec:reduction}
In Section~\ref{sec:idealscheme}, LUR maps the coordinates $z$ back to the original variables exactly, by $X_{x^k}(z)$. In this section, we compute $X_{x^k}(z)$ approximately, by a fixed number of steps of the chord method. The approximate point may be infeasible, so we add a margin to the chord method and denote the resulting point by $\widehat X_{x^k}(z)$ (Section~\ref{sec:finitemap} and Figure~\ref{fig:inexact}). At every base point, LUR in Section~\ref{sec:idealscheme} optimizes the local function $F_{x^k,\lambda}(z)=P_\lambda(X_{x^k}(z))$. We replace $F_{x^k,\lambda}$ by a computable local function $\widehat F_{x^k,\lambda}$ (Section~\ref{sec:localobjective}), and show that optimizing $\widehat F_{x^k,\lambda}$ locally, as in the exact case of Section~\ref{sec:idealscheme}, still returns an $\eps$-KKT point (Section~\ref{sec:finitestopping}).

\subsection{A computable inverse coordinate map}\label{sec:finitemap}
Fix a base point $\bar x\in\KK_0\cap\OO$. In this subsection, we build a computable approximation $\widehat X_{\bar x}$ of the inverse coordinate map $X_{\bar x}$. By definition, $X_{\bar x}(z)$ is the solution of the nonlinear equation $\Phi_{\bar x}(x)=z$. We compute an approximate solution by a fixed number of steps of the chord method~\citep{Kelley1995}, and we add a margin to keep it feasible.

\begin{figure}[!htbp]
\centering
\begin{tikzpicture}[x=1.25cm,y=1.25cm,font=\small,
  ann/.style={font=\small,text=inkmuted}]
\def\q{0.12}\def\L{2.0}
\fill[pattern=north east lines,pattern color=inkaxis]
  plot[smooth,samples=60,domain=-\L:\L] (\x,{\q*\x*\x}) -- (\L,-0.25) -- (-\L,-0.25) -- cycle;
\draw[line width=0.9pt,inkdark] plot[smooth,samples=60,domain=-\L:\L] (\x,{\q*\x*\x});
\node[ann,anchor=east] at (-\L-0.05,{\q*\L*\L-0.05}) {$g_1(x)=0$};
\draw[band3,line width=0.8pt] plot[smooth,samples=60,domain=-\L:\L] (\x,{\q*\x*\x+1.6});
\node[anchor=west,font=\scriptsize] at (\L+0.03,{\q*\L*\L+1.6}) {$g_1=g_1(\bar x)$};
\draw[band5,line width=0.8pt,dashed] plot[smooth,samples=60,domain=-\L:\L] (\x,{\q*\x*\x+0.6});
\node[anchor=west,font=\scriptsize] at (\L+0.03,{\q*\L*\L+0.6}) {$g_1=s_1(u)$};
\coordinate (B) at (0,1.6);
\coordinate (X) at (1.0,{\q+0.6});
\coordinate (Xh) at (1.08,{\q*1.08*1.08+0.85});
\draw[-{Stealth[length=2mm]},inkmuted,line width=0.6pt,dashed,shorten >=2pt] (B) -- (X);
\draw[-{Stealth[length=2mm]},inkdark,line width=0.8pt,shorten >=2pt] (B) -- (Xh);
\fill[inkdark] (B) circle (1.5pt);
\fill[inkmuted] (X) circle (1.5pt);
\fill[inkdark] (Xh) circle (1.5pt);
\node[anchor=south east,font=\small] at (-0.03,1.62) {$\bar x$};
\node[anchor=north west,font=\small] at (1.02,{\q+0.58}) {$X_{\bar x}(z)$};
\node[anchor=south west,font=\small] at (1.1,{\q*1.08*1.08+0.86}) {$\widehat X_{\bar x}(z)$};
\end{tikzpicture}
\caption{Exact and approximate solutions at a base point $\bar x$ with one near-active constraint $g_1$. The exact solution $X_{\bar x}(z)$ lies on the level set $g_1=s_1(u)$ (dashed). The approximate solution $\widehat X_{\bar x}(z)$, computed by Algorithm~\ref{alg:map}, lies slightly farther from the boundary than $X_{\bar x}(z)$.}
\label{fig:inexact}
\end{figure}
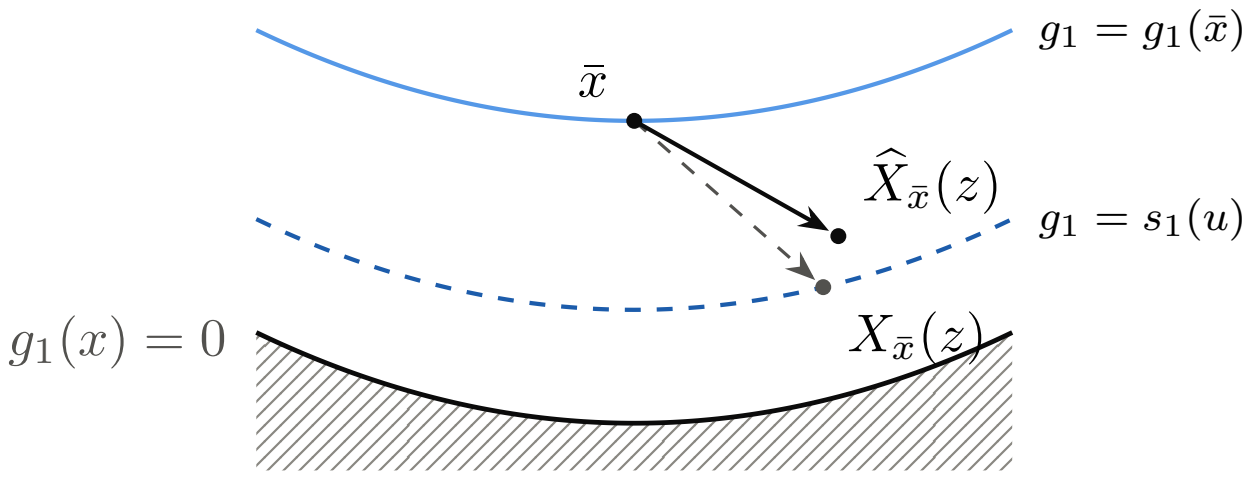

Given $z=(v,u)$, the point $X_{\bar x}(z)$ is the solution $x$ of the equation $\Phi_{\bar x}(x)=z$. By~\eqref{eq:coords}, this equation is equivalent to
\begin{equation}\label{eq:system}
 \begin{cases}
 Z_{\bar x}^\top(x-\bar x)=v,\\[2pt]
 g_I(x)=g_I(\bar x)\odot e^{-u}.
 \end{cases}
\end{equation}
We write its left-hand side as $\Psi_{\bar x}(x):=\bigl(Z_{\bar x}^\top(x-\bar x),\,g_I(x)\bigr)$ and its right-hand side as $T_{\bar x}(z):=(v,s(u))$ with $s(u):=g_I(\bar x)\odot e^{-u}$. For $\norm z\le R$, with $R$ in~\eqref{eq:atlasparams}, the point $X_{\bar x}(z)$ exists by Lemma~\ref{lem:atlas} and solves~\eqref{eq:system}, so $s(u)=g_I(X_{\bar x}(z))$. For a given $z$, starting from $Y_0(z)=\bar x$, the chord method updates
\begin{equation}\label{eq:chordupdate}
 Y_{j+1}(z)=Y_j(z)+H_{\bar x}^{-1}\bigl(T_{\bar x}(z)-\Psi_{\bar x}(Y_j(z))\bigr),
\end{equation}
where
\begin{equation}\label{eq:chart}
 H_{\bar x}:=D\Psi_{\bar x}(\bar x)=\begin{pmatrix}Z_{\bar x}^\top\\J_I(\bar x)\end{pmatrix}
\end{equation}
is invertible (Lemma~\ref{lem:atlasbounds}). We call one update a chord step. The point $Y_j(z)$ computed by the chord method satisfies the second equation $g_I(x)=s(u)$ of~\eqref{eq:system} only approximately, so $g_i(Y_j(z))$ equals $s_i(u)$ plus an error that may be negative. Near the boundary, $s_i(u)=g_i(\bar x)e^{-u_i}$ is small. If the error is negative and its absolute value is larger than $s_i(u)$, then $g_i(Y_j(z))$ is negative, and $Y_j(z)$ is infeasible. Therefore, instead of~\eqref{eq:system}, we apply $\nu-1$ chord steps from $\bar x$ to the system
\begin{equation}\label{eq:bufferedsystem}
 \begin{cases}
 Z_{\bar x}^\top(x-\bar x)=v,\\[2pt]
 g_I(x)=g_I(\bar x)\odot e^{-u}+b_\nu\norm z^\nu\one,
 \end{cases}
\end{equation}
where $\nu\ge2$ is a fixed integer. The system~\eqref{eq:bufferedsystem} differs from~\eqref{eq:system} only by the term $b_\nu\norm z^\nu\one$ added to the right-hand side of the second equation, which we call the margin. The constant $b_\nu$ is given in~\eqref{eq:liftconstants} in Appendix~\ref{app:chord}. We write the right-hand side of~\eqref{eq:bufferedsystem} as $\widehat T_{\bar x}(z):=T_{\bar x}(z)+b_\nu\norm z^\nu(0,\one)$, so that~\eqref{eq:bufferedsystem} is the equation $\Psi_{\bar x}(x)=\widehat T_{\bar x}(z)$. Denote the resulting point by $\widehat X_{\bar x}(z)$. The margin raises the target value of $g_I$ by $b_\nu\norm z^\nu$, which is more than the error that the $\nu-1$ chord steps leave in the second equation of~\eqref{eq:bufferedsystem}. Hence, as Lemma~\ref{lem:finite} below shows, $\widehat X_{\bar x}(z)$ is strictly feasible and never closer to the boundary than the level set $g_I=s(u)$, on which $X_{\bar x}(z)$ lies (Figure~\ref{fig:inexact}). This property is important for the analysis in Section~\ref{sec:localobjective}. Algorithm~\ref{alg:map} lists the $\nu-1$ chord steps for~\eqref{eq:bufferedsystem}.

\begin{algorithm}[htbp]
\caption{Computable inverse coordinate map}\label{alg:map}
\KwIn{base point $\bar x\in\KK_0\cap\OO$ with $H_{\bar x}$ factored; point $z=(v,u)$; integer $\nu\ge2$}
\KwOut{$\widehat X_{\bar x}(z)$}
\If{$I=\varnothing$}{\Return{$\bar x+v$}\;}
$\widehat T_{\bar x}(z)\gets\bigl(v,\,s(u)+b_\nu\norm z^\nu\one\bigr)$\;
$Y_0(z)\gets\bar x$\;
\For{$j\gets0$ \KwTo $\nu-2$}{
 $Y_{j+1}(z)\gets Y_j(z)+H_{\bar x}^{-1}\bigl(\widehat T_{\bar x}(z)-\Psi_{\bar x}(Y_j(z))\bigr)$\;
}
\Return{$\widehat X_{\bar x}(z):=Y_{\nu-1}(z)$}\;
\end{algorithm}

\begin{lemma}[Feasibility and coordinate error]\label{lem:finite}
Let Assumption~\ref{ass:base} hold, $\bar x\in\KK_0\cap\OO$ and $\nu\ge2$ be an integer, and let $\widehat X_{\bar x}(z)$ be the output of Algorithm~\ref{alg:map}. There exist constants $\widehat R_\nu>0$ and $E_\nu>0$, which do not depend on $\bar x$, such that for every $z$ with $\norm z\le\widehat R_\nu$ the following hold. The point $\widehat X_{\bar x}(z)$ is strictly feasible, $\widehat X_{\bar x}(0)=\bar x$, and
\[
 g_I(\widehat X_{\bar x}(z))\ge s(u),\qquad
 \norm{\Psi_{\bar x}(\widehat X_{\bar x}(z))-T_{\bar x}(z)}\le E_\nu\norm z^\nu.
\]
Lemma~\ref{lem:finitefull} in Appendix~\ref{app:chord} gives the constants and further bounds.
\end{lemma}
\begin{proof}See Appendix~\ref{proof:lem:finite}.\end{proof}

The second bound in Lemma~\ref{lem:finite} says that $\widehat X_{\bar x}(z)$ solves~\eqref{eq:system} up to an error of order $\norm z^\nu$, which is small near the base point and vanishes faster as $z\to0$ for larger $\nu$. The stopping test in Section~\ref{sec:finitestopping} accounts for this error.

\subsection{A computable local function}\label{sec:localobjective}
Section~\ref{sec:idealscheme} runs the local method on $F_{\bar x,\lambda}(z)=P_\lambda(X_{\bar x}(z))$, whose smoothness constants do not depend on how close $\bar x$ is to the boundary (Lemma~\ref{lem:exactsmooth}). This is what guarantees that the local method decreases the centered log barrier by at least the same amount near the boundary as far from it. However, without the exact map $X_{\bar x}$, we cannot evaluate $F_{\bar x,\lambda}$, so we need a computable local function $\widehat F_{\bar x,\lambda}$ with the same property. To build $\widehat F_{\bar x,\lambda}$, we first separate the logarithms of the near-active constraints, that is, of $g_i$ for $i$ in the set $I$ defined in~\eqref{eq:nearactive}, from the other terms of $F_{\bar x,\lambda}$. Removing the logarithms $-\lambda\log g_i(x)$, $i\in I$, from $P_\lambda$ gives
\begin{equation}\label{eq:Qdefinition}
 \widetilde P_{\bar x,\lambda}(x):=P_\lambda(x)+\lambda\sum_{i\in I}\log g_i(x)
\end{equation}
so that $P_\lambda=\widetilde P_{\bar x,\lambda}-\lambda\sum_{i\in I}\log g_i$. For $i\in I$, the second equation of~\eqref{eq:system} gives $g_i(X_{\bar x}(z))=s_i(u)=g_i(\bar x)e^{-u_i}$, so $-\log g_i(X_{\bar x}(z))=-\log g_i(\bar x)+u_i$. Hence
\begin{equation}\label{eq:exactobjective}
 F_{\bar x,\lambda}(z)=\widetilde P_{\bar x,\lambda}(X_{\bar x}(z))
                        +\lambda\one^\top u-\lambda\sum_{i\in I}\log g_i(\bar x).
\end{equation}
In~\eqref{eq:exactobjective}, the logarithms of the near-active constraints are written in terms of the coordinates $u$, and the inverse coordinate map $X_{\bar x}$ appears only in $\widetilde P_{\bar x,\lambda}$, which contains logarithms only of the constraints that stay larger than $\tau/2$ near $\bar x$ (Lemma~\ref{lem:atlasbounds}). We replace $X_{\bar x}$ by $\widehat X_{\bar x}$ in~\eqref{eq:exactobjective} and define the computable local function
\begin{equation}\label{eq:majorant}
 \widehat F_{\bar x,\lambda}(z):=\widetilde P_{\bar x,\lambda}(\widehat X_{\bar x}(z))
                        +\lambda\one^\top u-\lambda\sum_{i\in I}\log g_i(\bar x).
\end{equation}
We run the local method on $\widehat F_{\bar x,\lambda}$ in place of $F_{\bar x,\lambda}$. For this, $\widehat F_{\bar x,\lambda}$ needs the two properties of $F_{\bar x,\lambda}$ used in Section~\ref{sec:idealscheme}. First, its smoothness constants must not depend on $\bar x$, so that the local method decreases it by the same amount $\Delta_\lambda$ at every base point. Second, this decrease must give a decrease of $P_\lambda$: if $\widehat F_{\bar x,\lambda}(z)\le\widehat F_{\bar x,\lambda}(0)-\Delta_\lambda$, then $P_\lambda(\widehat X_{\bar x}(z))\le P_\lambda(\bar x)-\Delta_\lambda$, as~\eqref{eq:exacttransfer} gives for $F_{\bar x,\lambda}$. Then the decreases at different base points add up. The next proposition shows both properties. We state (i) and (ii) of this proposition only for $\nu\in\{2,3\}$, because Sections~\ref{sec:firstorder} and~\ref{sec:acceleration} use only these two values.
\begin{proposition}[Properties of the computable local function]\label{prop:majorant}
Let Assumption~\ref{ass:base} hold, $\bar x\in\KK_0\cap\OO$, $0\le\lambda\le1$ and $\nu\ge2$ be an integer. Then the following hold.
\begin{enumerate}[label=(\roman*)]
\item If $\nu\in\{2,3\}$, there exist constants $L_{\widehat F,\nu}$ and $\overline L_{\widehat F,\nu}$, which do not depend on $\bar x$, such that $\widehat F_{\bar x,\lambda}$ and $\nabla\widehat F_{\bar x,\lambda}$ are $L_{\widehat F,\nu}$-Lipschitz and $\overline L_{\widehat F,\nu}$-Lipschitz on $\Ball_{\widehat R_\nu}$.
\item If in addition $\nu=3$ and $f$ and $g$ are twice continuously differentiable on $\mathcal N$ with Lipschitz continuous Hessians, there is a constant $\overline{\overline L}_{\widehat F,3}$, which does not depend on $\bar x$, such that $\nabla^2\widehat F_{\bar x,\lambda}$ is $\overline{\overline L}_{\widehat F,3}$-Lipschitz on $\Ball_{\widehat R_3}$.
\item For every $z$ with $\norm z\le\widehat R_\nu$,
\begin{equation}\label{eq:gap}
 \widehat F_{\bar x,\lambda}(z)\ge P_\lambda(\widehat X_{\bar x}(z)),\qquad
 \widehat F_{\bar x,\lambda}(0)=P_\lambda(\bar x).
\end{equation}
\end{enumerate}
The constants are given in Appendix~\ref{proof:prop:majorant}.
\end{proposition}
\begin{proof}See Appendix~\ref{proof:prop:majorant}.\end{proof}

By Proposition~\ref{prop:majorant}(iii), $\widehat F_{\bar x,\lambda}$ bounds $P_\lambda(\widehat X_{\bar x}(z))$ from above and agrees with it at the base point, which gives the second property.

\subsection{LUR with computable coordinates}\label{sec:finitestopping}\label{sec:reductionglobal}
In this subsection, we use the computable map $\widehat X_{\bar x}$ and the computable local function $\widehat F_{\bar x,\lambda}$. We describe the structure of LUR and its stopping test, and we bound the number of runs of the local method and the total number of arithmetic operations.

\paragraph{Structure of the framework.}
The structure is similar to that in Section~\ref{sec:idealscheme}: $X_{x^k}$, $F_{x^k,\lambda}$ and $\overline\Ball_R$ are replaced by $\widehat X_{x^k}$, $\widehat F_{x^k,\lambda}$ and $\overline\Ball_{\widehat R_\nu}$, and the stopping test $\norm{\nabla F_{x^k,\lambda}(z)}\le\lambda$ is replaced by $\mathcal T_{x^k}(z)\le\lambda$, where $\mathcal T_{x^k}$ is defined in~\eqref{eq:testfunction} below.
The function $\widehat F_{x^k,\lambda}$ is Lipschitz smooth on $\overline\Ball_{\widehat R_\nu}$, with constants that do not depend on $x^k$ (Proposition~\ref{prop:majorant}). A local method can therefore be analyzed in the coordinates $z$, once for all base points, and it achieves the same decrease $\Delta_\lambda>0$ at every base point, however close the base point is to the boundary.
\paragraph{Stopping test.}
In exact coordinates, a small gradient of $F_{\bar x,\lambda}$ guarantees that $X_{\bar x}(z)$ is an $\eps$-KKT point (Proposition~\ref{prop:exactKKT}). In the computable version, there are two errors. First, the function $\widehat F_{\bar x,\lambda}$ that we optimize differs from $F_{\bar x,\lambda}$. Second, even after we obtain a point $z$, the map back to the original variables is not exact: we return $\widehat X_{\bar x}(z)$ instead of $X_{\bar x}(z)$. To accommodate both errors, we tighten the stopping test to $\mathcal T_{\bar x}(z)\le\lambda$, where
\begin{equation}\label{eq:testfunction}
 \mathcal T_{\bar x}(z):=\norm{\nabla \widehat F_{\bar x,\lambda}(z)}+C_\nu\norm z^{\nu-1},
\end{equation}
with the constant $C_\nu$ given in~\eqref{eq:finitecertconstants} in Appendix~\ref{proof:thm:finitecertificate}.
\begin{theorem}[Stopping test in computable coordinates]\label{thm:finitecertificate}
Let $0\le\lambda\le1$, $\norm z\le \widehat R_\nu$, $x=\widehat X_{\bar x}(z)$ and $\mathcal T_{\bar x}(z)\le\lambda$. Then
\begin{equation}\label{eq:finitecertificate}
 M(x)\le\mathcal T_{\bar x}(z)+\lambda\sqrt m\,(1+wL_g)\le\Gamma\lambda.
\end{equation}
\end{theorem}
\begin{proof}See Appendix~\ref{proof:thm:finitecertificate}.\end{proof}
With $\lambda=\eps/\Gamma$ as in~\eqref{eq:certscale}, the test $\mathcal T_{\bar x}(z)\le\lambda$ gives $M(\widehat X_{\bar x}(z))\le\eps$.

\paragraph{Global bound.}
The local function $\widehat F_{x^k,\lambda}$ changes from one base point to the next, so we turn the decrease $\Delta_\lambda$ of $\widehat F_{x^k,\lambda}$ in case~(i) into a decrease of $P_\lambda$. Since $x^{k+1}=\widehat X_{x^k}(z)$ and $\widehat X_{x^k}(0)=x^k$, case~(i) and~\eqref{eq:gap} give
\begin{equation}\label{eq:descenttransfer}
 P_\lambda(x^{k+1})\le \widehat F_{x^k,\lambda}(z)
 \le \widehat F_{x^k,\lambda}(0)-\Delta_\lambda=P_\lambda(x^k)-\Delta_\lambda.
\end{equation}
The next theorem sums the decreases of $P_\lambda$ in~\eqref{eq:descenttransfer} over all base points, counts the runs of the local method, and bounds the total number of arithmetic operations.
\begin{theorem}[Local-to-global bound in computable coordinates]\label{thm:reduction}
Let Assumption~\ref{ass:base} hold, and fix $\lambda=\eps/\Gamma\le1$ and an integer $\nu\ge2$. Suppose that at every base point $x^k\in\KK_0\cap\OO$, a local method keeps its points $z$ in $\overline\Ball_{\widehat R_\nu}$ and returns a point $z$ in one or both of the following two cases:
\begin{enumerate}[label=(\roman*)]
\item $\widehat F_{x^k,\lambda}(z)\le \widehat F_{x^k,\lambda}(0)-\Delta_\lambda$;
\item $\mathcal T_{x^k}(z)\le\lambda$,
\end{enumerate}
where $\Delta_\lambda>0$ may depend on $\lambda$ but not on $x^k$. In case~(i), set $x^{k+1}=\widehat X_{x^k}(z)$; in case~(ii), stop and return $\widehat X_{x^k}(z)$. Then case~(i) occurs at most $\lfloor\Delta_0/\Delta_\lambda\rfloor$ times, and the output is a strictly feasible $\eps$-KKT point. If in addition one run of the local method uses at most $N_\lambda$ arithmetic operations, counted as in Appendix~\ref{app:linalg:model}, then LUR uses at most
\begin{equation}\label{eq:genericcount}
 {\bigl(N_\lambda+O(\nu(c_{\rm data}+nm)+n\bar r^2)\bigr)\left(\left\lfloor\frac{\Delta_0}{\Delta_\lambda}\right\rfloor+1\right)}
\end{equation}
arithmetic operations, where $O(\nu(c_{\rm data}+nm)+n\bar r^2)$ is the cost of building the local coordinates at a base point and computing $\widehat X_{x^k}(z)$. Here $c_{\rm data}$ is the number of arithmetic operations in one evaluation of $f$, $g$ and their first derivatives, and $\bar r:=\min\{m,n\}$.
\end{theorem}
\begin{proof}See Appendix~\ref{proof:thm:reduction}.\end{proof}

Corollary~\ref{cor:limits} in Appendix~\ref{proof:cor:limits} shows that, as $\eps\to0$, the outputs of LUR approach KKT points of~\eqref{eq:problem}.

By Theorem~\ref{thm:reduction}, LUR with any local method that satisfies its assumptions returns a strictly feasible $\eps$-KKT point after at most $\lfloor\Delta_0/\Delta_\lambda\rfloor+1$ runs of the local method. Sections~\ref{sec:firstorder} and~\ref{sec:acceleration} use one gradient step and one epoch of the restarted accelerated gradient descent of \citet{LiLin} as the local method. For each of them, we compute $\Delta_\lambda$ and the cost $N_\lambda$ of one run, which give the computational complexity by~\eqref{eq:genericcount}.

\section{Gradient descent}\label{sec:firstorder}\label{sec:gradientmodel}
In this section, the local method of LUR is one gradient step on $\widehat F_{\bar x,\lambda}$ from the origin $z=0$, and we call the resulting method LUR-GD. After building the local coordinates at a base point, LUR-GD checks the norm of the gradient of $\widehat F_{\bar x,\lambda}$ at $z=0$. If this norm is larger than $\lambda$, it takes one gradient step; otherwise, it returns the base point. Hence LUR-GD stops only at $z=0$, where the term $C_\nu\norm z^{\nu-1}$ of the stopping test~\eqref{eq:testfunction} is zero, so every $\nu\ge2$ works. We take $\nu=2$, because then $\widehat X_{\bar x}$ uses only one chord step (Algorithm~\ref{alg:map}). We show that this step returns a point in case~(i) or case~(ii) of Theorem~\ref{thm:reduction}, and we compute the decrease $\Delta_\lambda$ and the number $N_\lambda$ of arithmetic operations in one run of the local method.

Gradient descent needs only a Lipschitz continuous gradient. By Proposition~\ref{prop:majorant} with $\nu=2$, $\widehat F_{\bar x,\lambda}$ and $\nabla\widehat F_{\bar x,\lambda}$ are $L_{\widehat F,2}$-Lipschitz and $\overline L_{\widehat F,2}$-Lipschitz on $\Ball_{\widehat R_{2}}$. We set the step size of the local method to
\begin{equation}\label{eq:GDparameters}
 \alpha=\min\Bigl\{\frac1{\overline L_{\widehat F,2}},\ \frac{\widehat R_2}{2L_{\widehat F,2}}\Bigr\}.
\end{equation}
The first term $1/\overline L_{\widehat F,2}$ in $\alpha$ is the usual step size for a function with an $\overline L_{\widehat F,2}$-Lipschitz gradient, and the second term $\widehat R_2/(2L_{\widehat F,2})$ keeps the step in the ball $\overline\Ball_{\widehat R_2/2}$. At a base point $\bar x$, the local method returns
\[
 z=\begin{cases}
 0, & \text{if } \norm{\nabla \widehat F_{\bar x,\lambda}(0)}\le\lambda,\\[2pt]
 -\alpha \nabla \widehat F_{\bar x,\lambda}(0), & \text{otherwise}.
 \end{cases}
\]
In the first case, $z=0$ passes the stopping test of case~(ii) of Theorem~\ref{thm:reduction}. Indeed, the term $C_\nu\norm z^{\nu-1}$ of the stopping quantity~\eqref{eq:testfunction} is zero at $z=0$, so $\mathcal T_{\bar x}(0)=\norm{\nabla \widehat F_{\bar x,\lambda}(0)}\le\lambda$. Since $\widehat X_{\bar x}(0)=\bar x$, Theorem~\ref{thm:finitecertificate} shows that the base point $\bar x$ itself is an $\eps$-KKT point of~\eqref{eq:problem}.

In the second case, $\norm z=\alpha\norm{\nabla \widehat F_{\bar x,\lambda}(0)}\le\alpha L_{\widehat F,2}\le\widehat R_2/2$, so the segment from $0$ to $z$ lies in $\Ball_{\widehat R_2}$, where $\nabla\widehat F_{\bar x,\lambda}$ is $\overline L_{\widehat F,2}$-Lipschitz. Since $\alpha\overline L_{\widehat F,2}\le1$, the descent lemma gives
\[
 \widehat F_{\bar x,\lambda}(0)-\widehat F_{\bar x,\lambda}(-\alpha \nabla \widehat F_{\bar x,\lambda}(0))
 \ge\frac\alpha2\norm{\nabla \widehat F_{\bar x,\lambda}(0)}^2
 >\frac{\alpha\lambda^2}{2}=:\Delta_\lambda^{\rm GD},
\]
which is the decrease of case~(i) of Theorem~\ref{thm:reduction}. Every base point falls into one of the two cases of the local method, so the local method always returns a point in case~(i) or case~(ii) of Theorem~\ref{thm:reduction}. The local method computes one gradient of $\widehat F_{\bar x,\lambda}$, which costs $O(c_{\rm data}+nm)$ operations by Lemma~\ref{lem:linalg:cost}(iii), and the comparison of its norm with $\lambda$ and the vector $z$ cost $O(n)$. Hence one run uses $N_\lambda=O(c_{\rm data}+nm)$ arithmetic operations. See Algorithm~\ref{alg:gradient} for the details.

\begin{algorithm}[htbp]
\caption{LUR-GD}\label{alg:gradient}
\KwIn{$x^0\in\OO$; $0<\eps\le\Gamma$; the threshold $\tau$ and the constant $\Gamma$; the step size $\alpha$ in~\eqref{eq:GDparameters}}
\KwOut{a strictly feasible $\eps$-KKT point}
$\lambda\gets\eps/\Gamma$\;
\For{$k=0,1,2,\ldots$}{
 Form $I(x^k)$, construct $Z_{x^k}$, factor $H_{x^k}$, and compute $\nabla \widehat F_{x^k,\lambda}(0)$\;
 \eIf{$\norm{\nabla \widehat F_{x^k,\lambda}(0)}>\lambda$}{
  $x^{k+1}\gets \widehat X_{x^k}(-\alpha \nabla \widehat F_{x^k,\lambda}(0))$, computed by Algorithm~\ref{alg:map} with $\nu=2$\;
 }{
  \Return{$x^k$}\;
 }
}
\end{algorithm}

We now analyze the computational complexity of Algorithm~\ref{alg:gradient}. We have shown above that one gradient step satisfies the assumptions of Theorem~\ref{thm:reduction} with $\Delta_\lambda=\Delta_\lambda^{\rm GD}=\alpha\lambda^2/2$ and $N_\lambda=O(c_{\rm data}+nm)$. With $\lambda=\eps/\Gamma$, Theorem~\ref{thm:reduction} shows that the local method is run at most
\begin{equation}\label{eq:CGDN}
 \left\lfloor\frac{2\Delta_0\Gamma^2}{\alpha\eps^2}\right\rfloor+1
\end{equation}
times. Each run computes one gradient, so Algorithm~\ref{alg:gradient} computes at most~\eqref{eq:CGDN} gradients of the local functions. We therefore obtain the following result.
\begin{theorem}[Complexity of LUR-GD]\label{cor:CGD}
Under Assumption~\ref{ass:base}, Algorithm~\ref{alg:gradient} returns a strictly feasible $\eps$-KKT point, and all its base points lie in $\KK_0\cap\OO$. Moreover, the following hold.
\begin{enumerate}[label=(\roman*)]
\item \textbf{Number of iterations:} Algorithm~\ref{alg:gradient} computes at most
\[
 \left\lfloor\frac{2\Delta_0\Gamma^2}{\alpha\eps^2}\right\rfloor+1=O(\eps^{-2})
\]
gradients of the local functions, one at each base point.
\item \textbf{Cost of one iteration:} each iteration uses one QR factorization of $J_I(\bar x)^\top$, one linear solve with $H_{\bar x}$ and one with $H_{\bar x}^\top$, both with this factorization, and at most two evaluations of $f$, $g$ and their first derivatives. It uses $O(c_{\rm data}+nm+n\bar r^2)$ arithmetic operations.
\item \textbf{Computational complexity:} the total number of arithmetic operations is
\[
 O\!\left((c_{\rm data}+nm+n\bar r^2)\left[1+\frac{\Delta_0\Gamma^2}{\alpha\eps^2}\right]\right)=O(\eps^{-2}).
\]
\end{enumerate}
\end{theorem}
\begin{proof}See Appendix~\ref{proof:thm:CGD}.\end{proof}

\section{Accelerated gradient descent}\label{sec:acceleration}
In this section, the local method of LUR is one epoch of the restarted accelerated gradient descent of \citet{LiLin}, and we call the resulting method LUR-RAGD. At the point $z$ returned by an epoch, the stopping quantity~\eqref{eq:testfunction} has two terms. By choosing the constants of the epoch, we can make the first term $\norm{\nabla\widehat F_{\bar x,\lambda}(z)}$ of order $\lambda$. However, the second term $C_\nu\norm z^{\nu-1}$ depends on the distance $\norm z$ from the origin, which can be of order $\lambda^{1/2}$ for an epoch, so this term is of order $\lambda$ when $\nu\ge3$. We take $\nu=3$, which also gives $\widehat F_{\bar x,\lambda}$ the Lipschitz continuous Hessian that accelerated gradient descent needs (Proposition~\ref{prop:majorant}(ii)). Section~\ref{sec:LLepoch} recalls the structure of an epoch, Section~\ref{sec:LLlocal} runs an epoch on the computable local function and connects it with Theorem~\ref{thm:reduction}, and Section~\ref{sec:LLrate} bounds the computational complexity.

\subsection{Restarted accelerated gradient descent}\label{sec:LLepoch}
The method of \citet{LiLin} runs accelerated gradient descent in epochs. An epoch starts from the current point and ends in one of two ways. If the iterates move far enough, the epoch restarts, and the function has decreased by a fixed amount. If they do not move far enough within a fixed number of steps, the epoch returns an average of its points, which is an approximate stationary point. An important property is that all points of an epoch stay in a ball around its starting point. We first describe their method for a general function $\psi$ on a ball $\Ball_{\bar R}$, and apply it to our local function in Section~\ref{sec:LLlocal}.

The method uses three constants: an upper bound $\rho$ on the Lipschitz constant of the Hessian, an upper bound $\Lambda$ on the Lipschitz constant of the gradient, and a target accuracy $\delta>0$ for the gradient. Given these constants, \citet{LiLin} set
\begin{equation}\label{acc:eq:parameters}
 \eta=\frac1{4\Lambda},\qquad
 B=\sqrt{\delta/\rho},\qquad
 \theta=4(\delta\rho\eta^2)^{1/4}=\frac{2(\delta\rho)^{1/4}}{\sqrt\Lambda},\qquad
 \beta=1-\theta,\qquad K=\theta^{-1}.
\end{equation}
We restate one epoch of their method, starting from $z=0$, in Algorithm~\ref{acc:alg:epoch}.

\begin{algorithm}[htbp]
\caption{One epoch of restarted accelerated gradient descent~\citep{LiLin}}\label{acc:alg:epoch}
\KwIn{a function $\psi$ on $\Ball_{\bar R}$; the parameters~\eqref{acc:eq:parameters}}
\KwOut{the point $z^j$ after a restart, or the point $\widehat y$}
$z^{-1}\gets0$, $z^0\gets0$\;
\For{$j\gets1$ \KwTo $K$}{
 $y^{j-1}\gets z^{j-1}+\beta(z^{j-1}-z^{j-2})$, \quad $z^j\gets y^{j-1}-\eta\nabla\psi(y^{j-1})$\;
 \If{$j\sum_{t=1}^j\norm{z^t-z^{t-1}}^2>B^2$}{
  \Return{$z^j$}\;
 }
}
$k_*\gets$ the smallest $k\in\{\lfloor K/2\rfloor,\ldots,K-1\}$ that minimizes $\norm{z^{k+1}-z^k}$\;
\Return{$\widehat y=\frac1{k_*+1}\sum_{i=0}^{k_*}y^i$}\;
\end{algorithm}

The next proposition shows that all points of an epoch stay in $\Ball_{\bar R}$, and gives the decrease of $\psi$ when the epoch restarts and the bound on $\nabla\psi(\widehat y)$ when it does not.
\begin{proposition}[One epoch; {\citet[Corollary~12 and Lemma~13]{LiLin}}]\label{acc:prop:epoch}
Let $\psi$ be a function on $\Ball_{\bar R}$ such that $\psi$, $\nabla\psi$ and $\nabla^2\psi$ are $L_\psi$-Lipschitz, $\overline L_\psi$-Lipschitz and $\overline{\overline L}_\psi$-Lipschitz on $\Ball_{\bar R}$. Let $\rho\ge\overline{\overline L}_\psi$, $\Lambda\ge\max\{\overline L_\psi,L_\psi/\bar R\}$ and $\delta>0$, and let the parameters~\eqref{acc:eq:parameters} satisfy $B\le\bar R/4$ and $\theta\le1$. Then all points of Algorithm~\ref{acc:alg:epoch} lie in $\Ball_{\bar R}$, and one of the following two cases holds.
\begin{enumerate}[label=(\alph*)]
\item The epoch restarts at some $j\le K$, and
\begin{equation}\label{acc:eq:epochdec}
 \psi(z^j)-\psi(0)\le-\frac{7\delta^{3/2}}{8\sqrt\rho}.
\end{equation}
\item The epoch does not restart, and
\begin{equation}\label{acc:eq:terminal}
 \norm{\nabla\psi(\widehat y)}\le82\delta,\qquad \norm{\widehat y}\le2B.
\end{equation}
\end{enumerate}
\end{proposition}
\begin{proof}See Appendix~\ref{proof:acc:prop:epoch}.\end{proof}

\subsection{An epoch on the computable local function}\label{sec:LLlocal}
At a base point $\bar x$, the local coordinates $z$ range over the ball $\Ball_{\widehat R_\nu}$ of Lemma~\ref{lem:finite}, and we run one epoch of Section~\ref{sec:LLepoch} on $\widehat F_{\bar x,\lambda}$ in this ball. Running one epoch at every base point gives Algorithm~\ref{acc:alg:ragd}.
\begin{algorithm}[htbp]
\caption{LUR-RAGD}\label{acc:alg:ragd}
\KwIn{$x^0\in\OO$; $0<\eps\le\eps_0$; the threshold $\tau$ and the constant $\Gamma$; the radius $\widehat R_3$, the constants~\eqref{acc:eq:LLchoice} and the parameters~\eqref{acc:eq:parameters}}
\KwOut{a strictly feasible $\eps$-KKT point}
$\lambda\gets\eps/\Gamma$\;
\For{$k=0,1,2,\ldots$}{
 Form $I(x^k)$, construct $Z_{x^k}$, and factor $H_{x^k}$\;
 Run Algorithm~\ref{acc:alg:epoch} with $\psi=\widehat F_{x^k,\lambda}$ and $\bar R=\widehat R_3$, where each gradient $\nabla\widehat F_{x^k,\lambda}(y)$ uses $\widehat X_{x^k}(y)$ computed by Algorithm~\ref{alg:map} with $\nu=3$\;
 \eIf{it restarts and returns $z^j$}{
  $x^{k+1}\gets\widehat X_{x^k}(z^j)$, computed by Algorithm~\ref{alg:map} with $\nu=3$\;
 }{
  \Return{$\widehat X_{x^k}(\widehat y)$, computed by Algorithm~\ref{alg:map} with $\nu=3$}\;
 }
}
\end{algorithm}

\begin{assumption}[Lipschitz continuous Hessians]\label{ass:order}
The functions $f,g_1,\ldots,g_m$ are twice continuously differentiable on $\mathcal N$, and there are constants $\overline{\overline{L}}_f,\overline{\overline{L}}_g\ge1$ such that, for all $x,y\in\mathcal N$ and $i\in\{1,\ldots,m\}$,
\[
 \norm{\nabla^2f(x)-\nabla^2f(y)}\le\overline{\overline{L}}_f\norm{x-y},\qquad
 \norm{\nabla^2g_i(x)-\nabla^2g_i(y)}\le\overline{\overline{L}}_g\norm{x-y}.
\]
\end{assumption}
To obtain a Lipschitz continuous Hessian of $\widehat F_{\bar x,\lambda}$, we make the above assumption. Under Assumptions~\ref{ass:base} and~\ref{ass:order}, Proposition~\ref{prop:majorant} shows that $\nabla^2\widehat F_{\bar x,\lambda}$ is $\overline{\overline L}_{\widehat F,3}$-Lipschitz on $\Ball_{\widehat R_3}$ for $\nu=3$. We apply Proposition~\ref{acc:prop:epoch} with $\psi=\widehat F_{\bar x,\lambda}$, $\bar R=\widehat R_3$, the constants $L_{\widehat F,3}$, $\overline L_{\widehat F,3}$ and $\overline{\overline L}_{\widehat F,3}$ of Proposition~\ref{prop:majorant}, and
\begin{equation}\label{acc:eq:LLchoice}
 \rho=\max\{\overline{\overline L}_{\widehat F,3},C_3\},\qquad
 \Lambda=\max\Bigl\{\overline L_{\widehat F,3},\ \frac{L_{\widehat F,3}}{\widehat R_3}\Bigr\},\qquad
 \delta=\frac\lambda{100}.
\end{equation}
Here $C_3$ is the constant $C_\nu$ of the stopping quantity~\eqref{eq:testfunction} for $\nu=3$. These constants do not depend on $\bar x$, and they determine the parameters $\eta$, $B$, $\theta$, $\beta$ and $K$ by~\eqref{acc:eq:parameters}. The following lemma shows that one epoch returns a point in one of the two cases of Theorem~\ref{thm:reduction}.
\begin{lemma}[One epoch on the computable local function]\label{acc:lem:epoch}
Let Assumptions~\ref{ass:base} and~\ref{ass:order} hold, $\bar x\in\KK_0\cap\OO$, and
\[
 0<\eps\le\eps_0:=\min\left\{\Gamma,\ \frac{25\Gamma\rho\widehat R_3^2}{4},\ \frac{25\Gamma\Lambda^2}{4\rho}\right\}.
\]
Then all points of one epoch of Algorithm~\ref{acc:alg:epoch} with $\psi=\widehat F_{\bar x,\lambda}$, $\bar R=\widehat R_3$ and the constants~\eqref{acc:eq:LLchoice} lie in $\Ball_{\widehat R_3}$. The epoch returns a point in case~(i) of Theorem~\ref{thm:reduction} with the decrease $\Delta_\lambda^{\rm AGD}=7\delta^{3/2}/(8\sqrt\rho)$, or a point in case~(ii) of Theorem~\ref{thm:reduction}.
\end{lemma}
\begin{proof}See Appendix~\ref{proof:acc:lem:epoch}.\end{proof}

\subsection{Computational complexity}\label{sec:LLrate}
We now bound the computational complexity of Algorithm~\ref{acc:alg:ragd}. By Lemma~\ref{acc:lem:epoch}, an epoch returns a point in case~(i) or case~(ii) of Theorem~\ref{thm:reduction}, with $\Delta_\lambda=\Delta_\lambda^{\rm AGD}$. An epoch has at most $K$ steps, with $K$ in~\eqref{acc:eq:parameters}, and computes one gradient of $\widehat F_{\bar x,\lambda}$ at each extrapolated point, each costing $O(c_{\rm data}+nm)$ operations by Lemma~\ref{lem:linalg:cost}(iii), and its other steps cost $O(n)$ for each gradient (Appendix~\ref{proof:thm:AGD}). Hence one run uses $N_\lambda=O(K(c_{\rm data}+nm))$ arithmetic operations. We therefore obtain the following result.
\begin{theorem}[Complexity of LUR-RAGD]\label{acc:thm:global}
Let Assumptions~\ref{ass:base} and~\ref{ass:order} hold and $0<\eps\le\eps_0$. Algorithm~\ref{acc:alg:ragd} returns a strictly feasible $\eps$-KKT point, and all its base points lie in $\KK_0\cap\OO$. Moreover, the following hold.
\begin{enumerate}[label=(\roman*)]
\item \textbf{Number of iterations:} Algorithm~\ref{acc:alg:ragd} computes at most
\[
 \frac{4\Delta_0\sqrt\Lambda\,\rho^{1/4}}7(100\Gamma)^{7/4}\eps^{-7/4}+\frac{\sqrt\Lambda}{2\rho^{1/4}}(100\Gamma)^{1/4}\eps^{-1/4}=O(\eps^{-7/4})
\]
gradients of the local functions, at most $K$ of them at each base point, with $K$ in~\eqref{acc:eq:parameters}.
\item \textbf{Cost of one iteration:} each iteration uses two linear solves with $H_{\bar x}$ and two with $H_{\bar x}^\top$, all with one QR factorization of $J_I(\bar x)^\top$ computed once at each base point, and at most two evaluations of $f$, $g$ and their first derivatives. It uses $O(c_{\rm data}+nm)$ arithmetic operations, plus $O(n\bar r^2)$ for the factorization once at each base point.
\item \textbf{Computational complexity:} the total number of arithmetic operations is
\[
 {\begin{aligned}
 &O\!\left((c_{\rm data}+nm)\left[1+\frac{\Delta_0\sqrt\Lambda\,\rho^{1/4}\Gamma^{7/4}}{\eps^{7/4}}+\frac{\sqrt\Lambda\,\Gamma^{1/4}}{\rho^{1/4}\eps^{1/4}}\right]+n\bar r^2\left[1+\frac{\Delta_0\sqrt\rho\,\Gamma^{3/2}}{\eps^{3/2}}\right]\right)\\
 &\qquad=O(\eps^{-7/4}).
 \end{aligned}}
\]
\end{enumerate}
\end{theorem}
\begin{proof}See Appendix~\ref{proof:thm:AGD}.\end{proof}

\section{Numerical experiments}\label{sec:experiments}
We compare LUR-GD and LUR-RAGD (Algorithms~\ref{alg:gradient} and~\ref{acc:alg:ragd}) with three first-order methods for~\eqref{eq:problem}. The test problem is semi-supervised classification on a graph with a proportion constraint for each class. The constraints are nonconvex, there are 14 of them for Cora and 12 for CiteSeer, and several of them are active at the solution.

\subsection{Methods and protocol}\label{sec:protocol}
We compare the following five methods.
\begin{itemize}[nosep]
\item LUR-GD: Algorithm~\ref{alg:gradient} with $\nu=2$, implemented as described in Appendix~\ref{app:experiments}.
\item LUR-RAGD: Algorithm~\ref{acc:alg:ragd} with $\nu=3$, implemented as described in Appendix~\ref{app:experiments}.
\item MBA: the moving balls approximation method of~\citet{AST}. The Lipschitz constants of $\nabla f$ and $\nabla g$ are estimated by backtracking.
\item LCPG: the level constrained proximal gradient method of~\citet{BDL}. It solves the subproblem of MBA with constraint levels that decrease to zero.
\item GDPA: the gradient descent and perturbed ascent method of~\citet{Lu2022}. Its iterates need not be feasible.
\end{itemize}
All five methods start from the same strictly feasible point $x^0$. A run stops at the first strictly feasible point $x$ at which the method has evaluated $f$ and $g$ and $M(x)\le\eps M(x^0)$, where $M$ is the KKT residual~\eqref{eq:closedM}. We compute $M(x)$ by nonnegative least squares~\citep{LawsonHanson}, and this computation is not timed. We report the CPU time of a single-threaded process.

For each method, we choose the parameters by a grid search on one development instance for each graph (Appendix~\ref{app:experiments}). We then run each method with its chosen parameters on test instances that were not used in the grid search, and Table~\ref{tab:expgraph} reports the median CPU times.

\subsection{Semi-supervised classification with class proportion constraints}\label{sec:expgraph}
Let $\mathcal V$ be the nodes of an undirected graph, where we write $i\sim j$ if nodes $i$ and $j$ are adjacent, and let each node belong to one of $q$ classes. The labels of a small set $\mathcal S\subseteq\mathcal V$ of nodes are known, and we want to classify the remaining nodes $\mathcal U=\mathcal V\setminus\mathcal S$. Each node $i$ has a score vector $w_i\in\R^q$, and its predicted class probabilities are $\mathrm{softmax}(w_i)$, with $\mathrm{softmax}(w_i)_k=e^{w_{ik}}/\sum_{l=1}^qe^{w_{il}}$. We solve
\begin{equation}\label{eq:expgraph}
 \begin{aligned}
 \min_{w_i\in\R^q,\ i\in\mathcal V}\quad &-\sum_{i\in\mathcal S}\log\mathrm{softmax}(w_i)_{y_i}+\frac\gamma2\sum_{i\sim j}\norm{w_i-w_j}^2+\frac{10^{-4}}2\sum_{i\in\mathcal V}\norm{w_i}^2\\
 \text{s.t.}\quad &\pi_k+\varrho-m_k(w)\ge0,\quad m_k(w)-\pi_k+\varrho\ge0,\qquad k=1,\ldots,q,
 \end{aligned}
\end{equation}
where $y_i$ is the label of node $i\in\mathcal S$ and $m_k(w)=\frac1{|\mathcal U|}\sum_{i\in\mathcal U}\mathrm{softmax}(w_i)_k$ is the average predicted probability of class $k$ on the unlabeled nodes. The first two terms of the objective are the graph-based semi-supervised method of~\citet{Zhu2003} with the cross-entropy loss. The constraints require the average predicted probability of each class to be within $\varrho$ of the class proportion $\pi_k$, which \citet{Zhu2003} enforce by a post-processing step, class mass normalization. There are $2q$ constraints, and each of them depends on the scores of all unlabeled nodes, so the Jacobian $J(w)$ is dense.

\begin{figure}[!tb]
\centering\includegraphics[width=\linewidth]{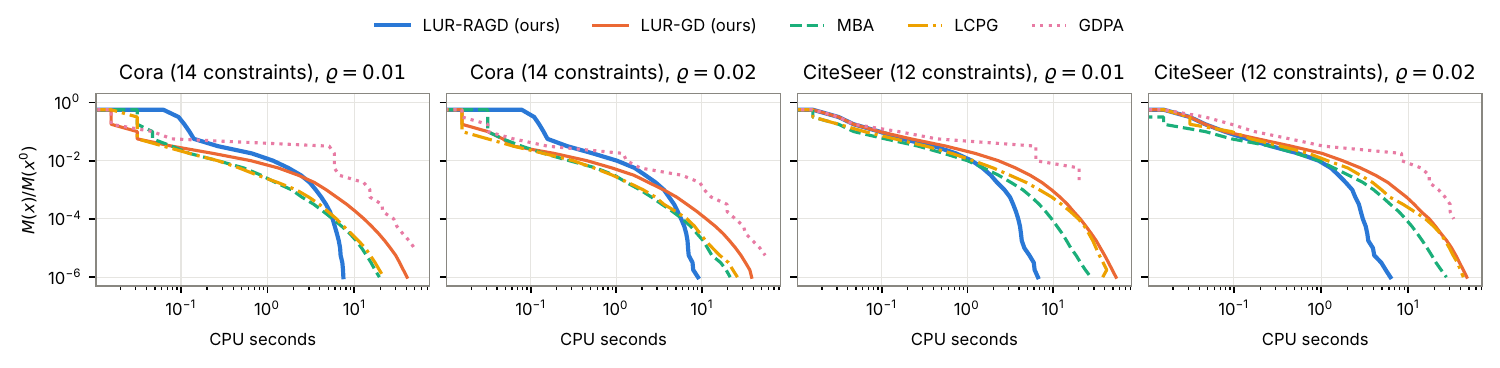}
\caption{Problem~\eqref{eq:expgraph}: for each level of the relative KKT residual $M(x)/M(x^0)$, the median over the five test draws of the CPU seconds until $M(x)/M(x^0)$ falls below this level.}
\label{fig:expgraph}
\end{figure}

We use the largest connected components of the citation graphs Cora and CiteSeer~\citep{Sen2008}. Cora has 2{,}485 nodes, 5{,}069 edges and $q=7$ classes, so~\eqref{eq:expgraph} has 17{,}395 variables and 14 constraints. CiteSeer has 2{,}110 nodes, 3{,}668 edges and $q=6$ classes, so~\eqref{eq:expgraph} has 12{,}660 variables and 12 constraints. In each instance, $\mathcal S$ consists of 20 random nodes of each class, and $\pi_k$ is the proportion of class $k$ among 500 further random nodes. An instance is given by the graph, the random draw of these nodes and the value of $\varrho$. We take $\varrho\in\{0.01,0.02\}$. The starting point has $w_i=(\log\pi_k)_{k=1}^q$, shifted to have zero mean, for every node $i$, so that $m_k(w)=\pi_k$ for all $k$. On each graph, the development instance is the draw with seed 0 and $\varrho=0.02$. The weight $\gamma$ was chosen before any timing, by the classification accuracy of the solution of the problem without the constraints on the 500 further nodes of the development instance, over $\gamma\in\{1,0.1,0.01,0.001\}$, which gives $\gamma=0.01$ for Cora and $\gamma=0.1$ for CiteSeer. With this $\gamma$, on the development instance, the constraints raise this accuracy from $0.704$ to $0.728$ on Cora and from $0.692$ to $0.734$ on CiteSeer. At the solutions of all 20 test instances, 3 to 6 constraints are active, with $g_i<10^{-4}$, and they are exactly the constraints whose multipliers exceed $10^{-3}$ times the largest multiplier. The objective is multiplied by a constant so that the largest eigenvalue of its Hessian at the starting point is one; all five methods use the same objective. Since the scale of $M$ depends on this constant, the stopping test uses the relative residual $M(x)/M(x^0)$.
We tune for $\eps=10^{-6}$ with a time limit of 45 seconds. We test on the draws with seeds 11 to 15 and both values of $\varrho$, with $\eps=10^{-6}$ and a time limit of 60 seconds. This gives 100 test runs. Table~\ref{tab:expgraph} and Figure~\ref{fig:expgraph} show the results.
\begin{table}[!tb]
\centering\small
\setlength{\tabcolsep}{3pt}
\begin{tabular*}{\textwidth}{@{\extracolsep{\fill}}llrrrrrcrrrrr@{}}
\toprule
 & & \multicolumn{5}{c}{$\varrho=0.01$} & & \multicolumn{5}{c}{$\varrho=0.02$}\\
\cmidrule(lr){3-7}\cmidrule(lr){9-13}
 & & LUR- & LUR- & & & & & LUR- & LUR- & & & \\
Graph & $\eps$ & RAGD & GD & MBA & LCPG & GDPA & & RAGD & GD & MBA & LCPG & GDPA\\
\midrule
Cora & $10^{-2}$ & 1.16 & 0.64 & 0.27 & 0.27\phantom{\,(0)} & 5.88\,(4) & & 1.02 & 0.45\phantom{\,(0)} & 0.28 & 0.31 & 1.31\phantom{\,(0)}\\
 & $10^{-4}$ & 5.62 & 12.98 & 5.64 & 6.23\phantom{\,(0)} & 28.55\,(4) & & 5.73 & 11.30\phantom{\,(0)} & 5.92 & 6.72 & 24.75\phantom{\,(0)}\\
 & $10^{-6}$ & 7.48 & 40.67 & 19.50 & 21.86\phantom{\,(0)} & --\,(0) & & 9.03 & 38.34\,(4) & 21.52 & 26.14 & --\,(0)\\
\addlinespace
CiteSeer & $10^{-2}$ & 1.12 & 2.30 & 1.00 & 1.17\phantom{\,(0)} & 6.30\,(4) & & 0.94 & 1.77\phantom{\,(0)} & 0.95 & 1.19 & 8.39\,(4)\\
 & $10^{-4}$ & 3.92 & 20.80 & 9.64 & 19.80\phantom{\,(0)} & --\,(2) & & 3.02 & 17.48\phantom{\,(0)} & 9.33 & 15.80 & 33.31\,(3)\\
 & $10^{-6}$ & 6.66 & 54.38 & 27.64 & 38.05\,(4) & --\,(0) & & 6.25 & 47.08\phantom{\,(0)} & 27.47 & 42.94 & --\,(0)\\
\bottomrule
\end{tabular*}
\caption{Problem~\eqref{eq:expgraph}: CPU seconds until $M(x)\le\eps M(x^0)$, median over the five test draws. When fewer than five runs reached $\eps$, the number of runs that reached it is in parentheses, and the median is over these runs. A dash means that fewer than three runs reached $\eps$. LUR-RAGD and LUR-GD are the proposed methods.}
\label{tab:expgraph}
\end{table}

LUR-RAGD and MBA reached $\eps=10^{-6}$ in all 20 of their test runs, LUR-GD and LCPG in 19 of their 20 runs, and GDPA in none of its 20 runs. At $\eps=10^{-6}$, LUR-RAGD was the fastest method in each of the 20 test instances. It took 5.6 to 10.3 seconds, and the fastest other method took 15.5 to 57.7 seconds on the same instance. In terms of medians, the fastest other method is 2.4 to 4.4 times slower than LUR-RAGD. At low accuracy, LUR-RAGD is not always the fastest. On Cora, it takes about four times as long as MBA to reach $\eps=10^{-2}$ and about twice as long to reach $\eps=10^{-3}$. At $\eps=10^{-6}$, LUR-GD is 71\% to 109\% slower than MBA. On each instance, the final objective values of the methods that reached $\eps=10^{-6}$ have relative differences of at most $4.9\cdot10^{-7}$.

Overall, LUR-GD is slower than MBA, which is the fastest of the other three methods in Table~\ref{tab:expgraph}, while LUR-RAGD is several times faster than all other methods at high accuracy. The difference between LUR-GD and LUR-RAGD agrees with Theorems~\ref{cor:CGD} and~\ref{acc:thm:global}: acceleration improves the rate of the computational complexity from $\eps^{-2}$ to $\eps^{-7/4}$.

\section{Conclusion}\label{sec:conclusion}
We designed a framework, LUR, that runs unconstrained methods on problems with a nonconvex objective and nonconvex inequality constraints, and keeps every iterate strictly feasible. Every unconstrained method that satisfies the assumption of Theorem~\ref{thm:reduction} keeps its rate in LUR. Applied to gradient descent and restarted accelerated gradient descent, LUR gives LUR-GD and LUR-RAGD, with the rates $O(\eps^{-2})$ and $O(\eps^{-7/4})$, the same as without constraints. Two directions are left for future work. The first is equality constraints, which LUR does not handle, since a barrier function needs points that satisfy every constraint strictly. The second is to bring more unconstrained methods into LUR, including methods that use second or higher derivatives, by showing that they satisfy the assumption of Theorem~\ref{thm:reduction}.

\section*{Statements and Declarations}

\noindent\textbf{Funding.}
M. Hong and X. Jiang were supported in part by the National Science
Foundation under Grant No.~ECCS-2426064.

\medskip
\noindent\textbf{Competing Interests.}
The authors have no relevant financial or non-financial interests to disclose.

\medskip
\noindent\textbf{Data Availability.}
The Cora and CiteSeer graphs used in Section~\ref{sec:experiments}, in the version of~\citet{Yang2016}, are publicly available at \url{https://github.com/kimiyoung/planetoid}.

\bibliographystyle{abbrvnat} 
\bibliography{Reference}
\clearpage
\appendix
\section*{Appendix}
Appendices~\ref{app:proofs23} and~\ref{app:finiteproofs} contain the proofs for Sections~\ref{sec:measure}--\ref{sec:finite}, Appendix~\ref{app:linalg:model} counts the arithmetic operations at one base point, Appendix~\ref{app:linalg} proves the complexity results of Sections~\ref{sec:firstorder} and~\ref{sec:acceleration}, and Appendix~\ref{app:experiments} gives the details of the experiments in Section~\ref{sec:experiments}.

\section{Proofs for Sections~\ref{sec:measure}--\ref{sec:ideal}}\label{app:proofs23}
\subsection{Proof of Proposition~\ref{prop:chi}}\label{proof:prop:chi}
\noindent\textbf{Step 1: the dual problem of $\chi(x)$.}
Problem~\eqref{eq:chi} is convex in $d$ and satisfies Slater's condition, since $d=0$ satisfies $g(x)+J(x)d\ge0$ and lies in the interior of the unit ball. For a multiplier $\mu\ge0$ of the constraint $g(x)+J(x)d\ge0$, the Cauchy--Schwarz inequality shows that the minimum of the Lagrangian $\bigl(\nabla f(x)-J(x)^\top\mu\bigr)^\top d-g(x)^\top\mu$ over $\norm d\le1$ is $-\norm{\nabla f(x)-J(x)^\top\mu}-g(x)^\top\mu$. Strong duality~\citep[Section~5.2.3]{BV2004} therefore gives
\begin{equation}\label{eq:chidual}
 \chi(x)=\min_{\mu\ge0}\Bigl(\norm{\nabla f(x)-J(x)^\top\mu}+g(x)^\top\mu\Bigr).
\end{equation}

\noindent\textbf{Step 2: comparison with $M(x)$.}
Fix $\mu\ge0$, and write $r:=\norm{\nabla f(x)-J(x)^\top\mu}$ and $c:=g(x)\odot\mu$. Then $\E(x,\mu)=(r^2+\norm c^2)^{1/2}$ by~\eqref{eq:closedM}, and, since $c\ge0$, the function minimized in~\eqref{eq:chidual} is $r+\norm c_1$, where $\norm\cdot_1$ is the $\ell_1$ norm. The triangle inequality, $\norm c\le\norm c_1\le\sqrt m\,\norm c$ and the Cauchy--Schwarz inequality give $\E(x,\mu)\le r+\norm c\le r+\norm c_1\le r+\sqrt m\,\norm c\le\sqrt{m+1}\,\E(x,\mu)$. Taking the minimum over $\mu\ge0$ and using~\eqref{eq:closedM} and~\eqref{eq:chidual} gives~\eqref{eq:chiequiv}.

\subsection{Proof of Proposition~\ref{prop:xKKT}}\label{proof:prop:xKKT}
Since $x\in\OO$, $\mu>0$. Differentiating~\eqref{eq:centered} gives $\nabla P_\lambda(x)=\nabla f(x)-J(x)^\top\mu+\lambda J(x)^\top(1/g_i^0)_{i=1}^m$. Since $g(x)\odot\mu=\lambda\one$, the residual satisfies
\[
 \begin{pmatrix}\nabla f(x)-J(x)^\top\mu\\g(x)\odot\mu\end{pmatrix}
 =\begin{pmatrix}\nabla P_\lambda(x)\\0\end{pmatrix}
   +\lambda\begin{pmatrix}-J(x)^\top(1/g_i^0)_{i=1}^m\\0\end{pmatrix}
   +\lambda\begin{pmatrix}0\\\one\end{pmatrix}.
\]
Since $\norm{J(x)}\le\sqrt m\,L_g$ on $\mathcal N\supseteq\KK_0$, with $w=\norm{(1/g_i^0)_{i=1}^m}$ as in~\eqref{eq:xKKT}, the second vector has norm at most $\lambda\sqrt m\,wL_g$, and the third has norm $\lambda\sqrt m$. The triangle inequality gives~\eqref{eq:xKKT}.

\subsection{Proof of Lemma~\ref{lem:atlas}}\label{proof:lem:atlas}
We first prove bounds near the base point, which are used here and in later proofs.
\begin{lemma}[Bounds near the base point]\label{lem:atlasbounds}
Let Assumption~\ref{ass:base} hold, $\bar x\in\KK_0\cap\OO$ and $I=I(\bar x)$. Then $\norm{H_{\bar x}^{-1}}\le1/\tau$, and every $x\in\overline\Ball_{r_x}(\bar x)$ satisfies $\norm{D\Psi_{\bar x}(x)^{-1}}\le2/\tau$ and $g_j(x)>\tau/2$ for $j\notin I$, where $\Psi_{\bar x}(x)=\bigl(Z_{\bar x}^\top(x-\bar x),\,g_I(x)\bigr)$ and $H_{\bar x}=D\Psi_{\bar x}(\bar x)$, as defined in Section~\ref{sec:finitemap}.
\end{lemma}
\begin{proof}
Write $J_I=J_I(\bar x)$ and $J_I^\dagger:=J_I^\top(J_IJ_I^\top)^{-1}$, which is well defined because $J_I$ has full row rank. Since the columns of $Z_{\bar x}$ form an orthonormal basis of $\ker J_I$, we have $Z_{\bar x}^\top Z_{\bar x}=\mathrm{Id}$, $J_IZ_{\bar x}=0$, $Z_{\bar x}^\top J_I^\dagger=0$ and $J_IJ_I^\dagger=\mathrm{Id}$. Hence~\eqref{eq:chart} gives
\begin{equation}\label{eq:Hinverse}
 H_{\bar x}^{-1}(v,\zeta)=Z_{\bar x}v+J_I^\dagger\zeta,\qquad v\in\R^{n-|I|},\ \zeta\in\R^{|I|},
\end{equation}
and the two terms on the right-hand side are orthogonal. The singular values of $J_I^\dagger$ are the reciprocals of those of $J_I$, so Proposition~\ref{prop:constants}(iii) and $\tau=\min\{1,\omega/2\}$ give
\begin{equation}\label{eq:Jdaggerbound}
 \norm{J_I^\dagger}=\frac1{\sigrow(J_I)}\le\frac2\omega\le\frac1\tau ,
\end{equation}
and hence $\norm{H_{\bar x}^{-1}}\le\max\{1,1/\tau\}=1/\tau$. Let $x\in\overline\Ball_{r_x}(\bar x)$; this ball lies in $\mathcal N$ because $r_x\le r_{\mathcal N}$. The only nonzero block of $D\Psi_{\bar x}(x)-H_{\bar x}$ is $J_I(x)-J_I(\bar x)$, whose $|I|\le m$ rows have norm at most $\overline L_gr_x$ by Proposition~\ref{prop:constants}(ii). With $r_x\le\tau/(2\sqrt m\,\overline L_g)$ from~\eqref{eq:atlasparams}, this gives
\begin{equation}\label{eq:atlashalf}
 \norm{H_{\bar x}^{-1}(D\Psi_{\bar x}(x)-H_{\bar x})}\le\sqrt m\,\overline{L}_gr_x/\tau\le\tfrac12,
\end{equation}
so the Neumann series gives $\norm{D\Psi_{\bar x}(x)^{-1}}\le2/\tau$. For $j\notin I$, $g_j(\bar x)>\tau$ and $\norm{\nabla g_j}\le L_g$ give $g_j(x)>\tau-L_gr_x\ge\tau/2$. When $I=\varnothing$, $H_{\bar x}=D\Psi_{\bar x}(x)=\mathrm{Id}$.
\end{proof}
\noindent\textbf{Proof of Lemma~\ref{lem:atlas}.}
Let $\norm z\le R$, and let $T_{\bar x}(z)=(v,g_I(\bar x)\odot e^{-u})$, as defined in Section~\ref{sec:finitemap}. Set $\xi:=T_{\bar x}(z)-\Psi_{\bar x}(\bar x)=\bigl(v,\,g_I(\bar x)\odot(e^{-u}-\one)\bigr)$. Since $g_i(\bar x)\le\tau\le1$ for $i\in I$ and $\norm u\le R\le1$, we have $|g_i(\bar x)(e^{-u_i}-1)|\le e|u_i|$, so $\norm\xi\le e\norm z\le\tau r_x/4$. By~\eqref{eq:coords}, $\Phi_{\bar x}(x)=z$ exactly when $\Psi_{\bar x}(x)=\Psi_{\bar x}(\bar x)+\xi$. Consider $\mathcal G(x)=x-H_{\bar x}^{-1}(\Psi_{\bar x}(x)-\Psi_{\bar x}(\bar x)-\xi)$. Its derivative $-H_{\bar x}^{-1}(D\Psi_{\bar x}(x)-H_{\bar x})$ has norm at most $1/2$ on $\overline\Ball_{r_x}(\bar x)$ by~\eqref{eq:atlashalf}, and $\norm{\mathcal G(\bar x)-\bar x}=\norm{H_{\bar x}^{-1}\xi}\le r_x/4$ by Lemma~\ref{lem:atlasbounds}. Hence $\mathcal G$ maps $\overline\Ball_{r_x}(\bar x)$ into itself and is a contraction there. Its unique fixed point $x$ solves $\Psi_{\bar x}(x)=\Psi_{\bar x}(\bar x)+\xi$. This point is strictly feasible: $g_I(x)=s(u)>0$, and $g_j(x)>\tau/2$ for $j\notin I$ by Lemma~\ref{lem:atlasbounds}. When $I=\varnothing$, $\Psi_{\bar x}$ is an orthogonal affine map and the statement is immediate.

\subsection{Proof of Lemma~\ref{lem:exactsmooth}}\label{proof:lem:exactsmooth}
By~\eqref{eq:exactobjective}, $F_{\bar x,\lambda}=\widetilde P_{\bar x,\lambda}\circ X_{\bar x}+\lambda\one^\top u-\lambda\sum_{i\in I}\log g_i(\bar x)$, and the last two terms are affine in $z$. The constants of Lemma~\ref{lem:exactsmooth} therefore follow by the chain rule from bounds on the derivatives of $\widetilde P_{\bar x,\lambda}$ and of $X_{\bar x}$. With $w$ from Proposition~\ref{prop:xKKT}, let
\begin{equation}\label{eq:ellSmall}
 \begin{aligned}
 L_{\widetilde P}&:=L_f+\sqrt m\,wL_g+2mL_g/\tau,\\
 \overline L_{\widetilde P}&:=\overline{L}_f+\sqrt m\,w\overline{L}_g+2m\overline{L}_g/\tau+4mL_g^2/\tau^2,\\
 \overline{\overline L}_{\widetilde P}&:=\overline{\overline{L}}_f+\sqrt m\,w\overline{\overline{L}}_g+2m\overline{\overline{L}}_g/\tau+12mL_g\overline{L}_g/\tau^2+16mL_g^3/\tau^3,
 \end{aligned}
\end{equation}
and
\begin{equation}\label{eq:exactmapconstants}
 d_1:=2e/\tau,\qquad d_2:=2(e+\sqrt m\,\overline{L}_gd_1^2)/\tau,\qquad
 d_3:=2(e+\sqrt m\,(3\overline{L}_gd_1d_2+\overline{\overline{L}}_gd_1^3))/\tau.
\end{equation}
We show below that, for $0\le\lambda\le1$, on $\overline\Ball_{r_x}(\bar x)$ the constant $L_{\widetilde P}$ bounds $\norm{\nabla\widetilde P_{\bar x,\lambda}}$ and $\overline L_{\widetilde P}$ is a Lipschitz constant of $\nabla\widetilde P_{\bar x,\lambda}$, and that $d_1$ bounds $\norm{DX_{\bar x}}$ and $d_2$ is a Lipschitz constant of $DX_{\bar x}$. Under Assumption~\ref{ass:order}, $\overline L_{\widetilde P}$ and $d_2$ also bound $\norm{\nabla^2\widetilde P_{\bar x,\lambda}}$ and $\norm{D^2X_{\bar x}}$, and $\overline{\overline L}_{\widetilde P}$ and $d_3$ are Lipschitz constants of $\nabla^2\widetilde P_{\bar x,\lambda}$ and $D^2X_{\bar x}$. Step~3 then gives the constants of Lemma~\ref{lem:exactsmooth}:
\begin{equation}\label{eq:exactsmoothconstants}
 L_F:=L_{\widetilde P}d_1+\sqrt m,\qquad
 \overline L_F:=\overline L_{\widetilde P}d_1^2+L_{\widetilde P}d_2,\qquad
 \overline{\overline L}_F:=\overline{\overline L}_{\widetilde P}d_1^3+3\overline L_{\widetilde P}d_1d_2+L_{\widetilde P}d_3.
\end{equation}
Throughout, $\norm z\le R$, and $x=X_{\bar x}(z)$ lies in $\overline\Ball_{r_x}(\bar x)\subseteq\mathcal N$ by Lemma~\ref{lem:atlas}. There, $\norm{\nabla g_i}\le L_g$ and $\nabla g_i$ is $\overline L_g$-Lipschitz by Proposition~\ref{prop:constants}(ii), and, under Assumption~\ref{ass:order}, $\norm{\nabla^2g_i}\le\overline L_g$ and $\nabla^2g_i$ is $\overline{\overline L}_g$-Lipschitz; the same holds for $f$. For bounded Lipschitz functions $A$ and $B$ on a convex set, we use the rules
\begin{equation}\label{eq:liprules}
 \Lip(AB)\le\sup\norm A\,\Lip(B)+\Lip(A)\sup\norm B,\qquad
 \Lip(A\circ X)\le\Lip(A)\Lip(X).
\end{equation}
and that a continuously differentiable function on a convex set is Lipschitz, with constant the supremum of the norm of its derivative.

\noindent\textbf{Step 1: derivatives of $\widetilde P_{\bar x,\lambda}$.}
By~\eqref{eq:centered} and~\eqref{eq:Qdefinition}, $\widetilde P_{\bar x,\lambda}=f+\lambda q_1+\lambda q_2$ with $q_1:=\sum_{i=1}^m(g_i/g_i^0-1+\log g_i^0)$ and $q_2:=-\sum_{i\notin I}\log g_i$. We bound $q_1$ and $q_2$.
\begin{itemize}
\item \textbf{The function $q_1$.} Its gradient and Hessian are $\sum_i\nabla g_i/g_i^0$ and $\sum_i\nabla^2g_i/g_i^0$, and $\sum_i1/g_i^0\le\sqrt m\,w$ by the Cauchy--Schwarz inequality. Hence $\norm{\nabla q_1}\le\sqrt m\,wL_g$ and $\Lip(\nabla q_1)\le\sqrt m\,w\overline L_g$, and, under Assumption~\ref{ass:order}, $\norm{\nabla^2q_1}\le\sqrt m\,w\overline L_g$ and $\Lip(\nabla^2q_1)\le\sqrt m\,w\overline{\overline L}_g$.
\item \textbf{The function $q_2$.} Its gradient and Hessian are $-\sum_{i\notin I}\nabla g_i/g_i$ and $\sum_{i\notin I}\bigl(-\nabla^2g_i/g_i+\nabla g_i\nabla g_i^\top/g_i^2\bigr)$, sums of at most $m$ terms. For $i\notin I$, Lemma~\ref{lem:atlasbounds} gives $g_i>\tau/2$, so $1/g_i\le2/\tau$ and $1/g_i^2\le4/\tau^2$, and these two functions are $4L_g/\tau^2$-Lipschitz and $16L_g/\tau^3$-Lipschitz. The product rule in~\eqref{eq:liprules} gives
\[
 \begin{gathered}
 \norm{\nabla q_2}\le\frac{2mL_g}\tau,\qquad
 \Lip(\nabla q_2)\le\frac{2m\overline L_g}\tau+\frac{4mL_g^2}{\tau^2},\\
 \Lip(\nabla^2q_2)\le\frac{2m\overline{\overline L}_g}\tau+\frac{12mL_g\overline L_g}{\tau^2}+\frac{16mL_g^3}{\tau^3},
 \end{gathered}
\]
and, under Assumption~\ref{ass:order}, $\norm{\nabla^2q_2}$ satisfies the bound on $\Lip(\nabla q_2)$.
\end{itemize}
Adding the bounds $L_f$, $\overline L_f$, $\overline{\overline L}_f$ for $f$ and using $\lambda\le1$ gives~\eqref{eq:ellSmall}.

\noindent\textbf{Step 2: derivatives of $X_{\bar x}$.}
Differentiating $\Psi_{\bar x}(X_{\bar x}(z))=T_{\bar x}(z)$, where $\Psi_{\bar x}$ and $T_{\bar x}$ are the left- and right-hand sides of~\eqref{eq:system}, gives
\begin{equation}\label{eq:exactmapderivatives}
 DX_{\bar x}=M\,DT_{\bar x},\qquad M(z):=D\Psi_{\bar x}(X_{\bar x}(z))^{-1},
\end{equation}
and $\norm M\le2/\tau$ by Lemma~\ref{lem:atlasbounds}. The derivative $DT_{\bar x}$ is block diagonal with blocks $\mathrm{Id}$ and $-\Diag(g_I(\bar x)\odot e^{-u})$, and the higher derivatives of $T_{\bar x}$ are diagonal in $u$ with entries $\pm g_i(\bar x)e^{-u_i}$. Since $g_i(\bar x)\le\tau\le1$ for $i\in I$ and $|u_i|\le R\le1$, these entries are at most $e$, so $\norm{D^kT_{\bar x}}\le e$ for $k=1,2,3$. We bound the derivatives of $X_{\bar x}$.
\begin{itemize}
\item \textbf{The first derivative.} By~\eqref{eq:exactmapderivatives}, $\norm{DX_{\bar x}}\le2e/\tau=d_1$.
\item \textbf{The Lipschitz constant of $DX_{\bar x}$.} The rows $\nabla g_i^\top$ of $J_I$ are $\overline L_g$-Lipschitz, so $D\Psi_{\bar x}$ is $\sqrt m\,\overline L_g$-Lipschitz. Since $M(z)-M(z')=M(z)\bigl(D\Psi_{\bar x}(X_{\bar x}(z'))-D\Psi_{\bar x}(X_{\bar x}(z))\bigr)M(z')$ and $\Lip(X_{\bar x})\le d_1$, we have $\Lip(M)\le4\sqrt m\,\overline L_gd_1/\tau^2$, and the product rule in~\eqref{eq:liprules} gives $\Lip(DX_{\bar x})\le2e/\tau+4\sqrt m\,\overline L_gd_1e/\tau^2=d_2$.
\item \textbf{The second derivative under Assumption~\ref{ass:order}.} Then $\Psi_{\bar x}$ is twice continuously differentiable, with
\begin{equation}\label{eq:D2Psi}
 D^2\Psi_{\bar x}(x)[h,k]=\Bigl(0,\ \bigl(h^\top\nabla^2g_i(x)k\bigr)_{i\in I}\Bigr),
\end{equation}
so $\norm{D^2\Psi_{\bar x}}\le\sqrt m\,\overline L_g$, and $z\mapsto D^2\Psi_{\bar x}(X_{\bar x}(z))$ is $\sqrt m\,\overline{\overline L}_gd_1$-Lipschitz. Differentiating~\eqref{eq:exactmapderivatives} gives $D^2X_{\bar x}=MW$ with $W:=D^2T_{\bar x}-D^2\Psi_{\bar x}(X_{\bar x})[DX_{\bar x},DX_{\bar x}]$. Hence $\norm W\le e+\sqrt m\,\overline L_gd_1^2=\tau d_2/2$, so $\norm{D^2X_{\bar x}}\le d_2$. The product rule gives $\Lip(W)\le e+\sqrt m(\overline{\overline L}_gd_1^3+2\overline L_gd_1d_2)$ and
\[
 \Lip(D^2X_{\bar x})\le\frac2\tau\Lip(W)+\Lip(M)\,\frac{\tau d_2}2=\frac2\tau\bigl(e+\sqrt m(\overline{\overline L}_gd_1^3+3\overline L_gd_1d_2)\bigr)=d_3 .
\]
\end{itemize}

\noindent\textbf{Step 3: derivatives of $F_{\bar x,\lambda}$.}
Write $X=X_{\bar x}(z)$ and $\widetilde P=\widetilde P_{\bar x,\lambda}$. By the chain rule, $\nabla F_{\bar x,\lambda}(z)=DX_{\bar x}^\top\nabla\widetilde P(X)+\lambda(0,\one)$, so $\norm{\nabla F_{\bar x,\lambda}}\le L_{\widetilde P}d_1+\sqrt m=L_F$, and the rules~\eqref{eq:liprules} with $\Lip(\nabla\widetilde P\circ X_{\bar x})\le\overline L_{\widetilde P}d_1$ give $\Lip(\nabla F_{\bar x,\lambda})\le\overline L_{\widetilde P}d_1^2+L_{\widetilde P}d_2=\overline L_F$. Under Assumption~\ref{ass:order}, the chain rule gives $\nabla^2F_{\bar x,\lambda}(z)=DX_{\bar x}^\top\nabla^2\widetilde P(X)DX_{\bar x}+\nabla\widetilde P(X)^\top D^2X_{\bar x}$, where the last term is the bilinear form $(h,h')\mapsto\nabla\widetilde P(X)^\top D^2X_{\bar x}[h,h']$. The same rules, with $\Lip(\nabla^2\widetilde P\circ X_{\bar x})\le\overline{\overline L}_{\widetilde P}d_1$, give
\[
 \Lip(\nabla^2F_{\bar x,\lambda})\le\bigl(2d_1d_2\overline L_{\widetilde P}+d_1^3\overline{\overline L}_{\widetilde P}\bigr)+\bigl(\overline L_{\widetilde P}d_1d_2+L_{\widetilde P}d_3\bigr)=\overline{\overline L}_F .
\]

\subsection{Proof of Proposition~\ref{prop:exactKKT}}\label{proof:prop:exactKKT}
Let $(p,\mu_I)\in\R^{n-|I|}\times\R^{|I|}$ solve
\begin{equation}\label{eq:propmultiplier}
 [Z_{\bar x}\ \ J_I(x)^\top]\begin{pmatrix}p\\\mu_I\end{pmatrix}
 =\nabla P_\lambda(x)+\lambda J_I(x)^\top\bigl(1/g_i(x)\bigr)_{i\in I},
\end{equation}
and set $\mu_{I^c}:=\lambda\one/g_{I^c}(x)$. Since $X_{\bar x}(z)$ solves~\eqref{eq:system}, $\Psi_{\bar x}(x)=T_{\bar x}(z)$, and in particular $g_I(x)=s(u)$.

\noindent\textbf{Step 1: the gradient of $F_{\bar x,\lambda}$.}
By~\eqref{eq:centered} and~\eqref{eq:Qdefinition}, the right-hand side of~\eqref{eq:propmultiplier} is $\nabla\widetilde P_{\bar x,\lambda}(x)$, and $D\Psi_{\bar x}(x)^\top=[Z_{\bar x}\ \ J_I(x)^\top]$. Hence
\begin{equation}\label{eq:exactdecomposition}
 D\Psi_{\bar x}(x)^\top\begin{pmatrix}p\\\mu_I\end{pmatrix}=\nabla\widetilde P_{\bar x,\lambda}(x).
\end{equation}
Differentiating $\Psi_{\bar x}(X_{\bar x}(z))=T_{\bar x}(z)$ gives $DX_{\bar x}(z)=D\Psi_{\bar x}(x)^{-1}DT_{\bar x}(z)$, and $DT_{\bar x}(z)$ is block diagonal with blocks $\mathrm{Id}$ and $-\Diag(s(u))$. The chain rule applied to~\eqref{eq:exactobjective}, together with~\eqref{eq:exactdecomposition}, gives
\begin{equation}\label{eq:exactgradient}
 \nabla F_{\bar x,\lambda}(z)=DT_{\bar x}(z)^\top\begin{pmatrix}p\\\mu_I\end{pmatrix}+\lambda\begin{pmatrix}0\\\one\end{pmatrix}
     =\begin{pmatrix}p\\\lambda\one-s(u)\odot\mu_I\end{pmatrix}.
\end{equation}

\noindent\textbf{Step 2: $\mu\ge0$.}
Since $\norm{\nabla F_{\bar x,\lambda}(z)}\le\lambda$, every entry of $\lambda\one-s(u)\odot\mu_I$ is at most $\lambda$, so $s_i(u)\mu_i\ge0$, and $\mu_i\ge0$ because $s_i(u)>0$. For $i\notin I$, $\mu_i=\lambda/g_i(x)>0$.

\noindent\textbf{Step 3: the KKT residual.}
By~\eqref{eq:exactdecomposition}, $J_I(x)^\top\mu_I=\nabla\widetilde P_{\bar x,\lambda}(x)-Z_{\bar x}p$, and $\nabla\widetilde P_{\bar x,\lambda}=\nabla f+\lambda\sum_{i=1}^m\nabla g_i/g_i^0-\lambda\sum_{i\notin I}\nabla g_i/g_i$. Since $J_{I^c}(x)^\top\mu_{I^c}=\lambda\sum_{i\notin I}\nabla g_i(x)/g_i(x)$, the terms with $1/g_i(x)$ cancel, and $\nabla f(x)-J(x)^\top\mu=Z_{\bar x}p-\lambda J(x)^\top(1/g_i^0)_{i=1}^m$. Let $\iota_I$ embed a vector indexed by $I$ into $\R^m$, with zeros elsewhere. Since $g_i(x)\mu_i=\lambda$ for $i\notin I$ and $g_I(x)\odot\mu_I=s(u)\odot\mu_I$, we have $g(x)\odot\mu=\lambda\one-\iota_I\bigl(\lambda\one-s(u)\odot\mu_I\bigr)$. Hence
\[
 \begin{pmatrix}\nabla f(x)-J(x)^\top\mu\\g(x)\odot\mu\end{pmatrix}
 =\begin{pmatrix}Z_{\bar x}p\\-\iota_I\bigl(\lambda\one-s(u)\odot\mu_I\bigr)\end{pmatrix}
   +\lambda\begin{pmatrix}-J(x)^\top(1/g_i^0)_{i=1}^m\\\one\end{pmatrix}.
\]
Since $Z_{\bar x}$ has orthonormal columns, the first vector has norm $\norm{\nabla F_{\bar x,\lambda}(z)}$ by~\eqref{eq:exactgradient}, and the second has norm at most $\lambda\sqrt m\,(1+wL_g)$, as in the proof of Proposition~\ref{prop:xKKT}. Since $M(x)\le\E(x,\mu)$, this gives~\eqref{eq:exactKKTbound}.

\section{Proofs for Section~\ref{sec:finite}}\label{app:finiteproofs}
\subsection{Proof of Lemma~\ref{lem:finite}}\label{app:chord}\label{proof:lem:finite}
We call
\begin{equation}\label{eq:defect}
 E_{\bar x}(z):=\Psi_{\bar x}(\widehat X_{\bar x}(z))-T_{\bar x}(z)
\end{equation}
the coordinate error.
The next lemma contains Lemma~\ref{lem:finite} and gives the bounds used in the later proofs.
\begin{lemma}[Bounds for the computable inverse coordinate map]\label{lem:finitefull}
Let Assumption~\ref{ass:base} hold, $\bar x\in\KK_0\cap\OO$ and $\nu\ge2$ be an integer, and let $\widehat X_{\bar x}(z)$ be the output of Algorithm~\ref{alg:map}. There exist constants $\widehat R_\nu>0$ and $E_\nu>0$, which do not depend on $\bar x$, such that for every $z$ with $\norm z\le\widehat R_\nu$ the following hold. The point $\widehat X_{\bar x}(z)$ is strictly feasible, lies in $\Ball_{r_x/2}(\bar x)$, and satisfies
\begin{equation}\label{eq:liftbounds}
 \norm{\widehat X_{\bar x}(z)-\bar x}\le2(e+1)\norm z,\qquad \norm{D\widehat X_{\bar x}(z)}\le2(e+1).
\end{equation}
Its coordinate error satisfies
\begin{equation}\label{eq:defectbounds}
 g_I(\widehat X_{\bar x}(z))\ge s(u),\qquad
 \norm{E_{\bar x}(z)}\le E_\nu\norm z^\nu,\qquad
 \norm{DE_{\bar x}(z)}\le\nu E_\nu\norm z^{\nu-1}.
\end{equation}
Moreover, $\widehat X_{\bar x}(0)=\bar x$. The constants $\widehat R_\nu$ and $E_\nu$ are given in~\eqref{eq:liftconstants} and~\eqref{eq:errorconstant} below.
\end{lemma}
\begin{proof}
Algorithm~\ref{alg:map} computes $Y_0(z)=\bar x$ and
\begin{equation}\label{eq:chordstep}
 Y_{j+1}(z)=Y_j(z)-H_{\bar x}^{-1}\bigl(\Psi_{\bar x}(Y_j(z))-\widehat T_{\bar x}(z)\bigr),\qquad j=0,\ldots,\nu-2,
\end{equation}
and $\widehat X_{\bar x}(z)=Y_{\nu-1}(z)$. Let
\begin{equation}\label{eq:liftconstants}
 \begin{gathered}
 \kappa_2:=\frac{2\sqrt m\,\overline{L}_g(e+1)}\tau,\qquad
 b_k:=\sqrt m\,\overline{L}_g(e+1)^2\kappa_2^{k-2}\quad(k\ge2),\\
 \widehat R_\nu:=\min\left\{1,\ \frac{r_x}{4(e+1)},\ \frac1{2\kappa_2},\
             \Bigl(\frac{\nu\sqrt m\,b_\nu}{\tau}\Bigr)^{-1/(\nu-1)}\right\}.
 \end{gathered}
\end{equation}
Fix $z$ with $r:=\norm z\le\widehat R_\nu$. For a function of $z$, such as $Y_j$, $D$ denotes its derivative with respect to $z$, and $D\Psi_{\bar x}(y)$ denotes the Jacobian of $\Psi_{\bar x}$ at the point $y$. We show by induction on $j=1,\ldots,\nu-1$ that
\begin{equation}\label{eq:Yball}
 Y_j(z)\in\Ball_{2(e+1)r}(\bar x)\subseteq\Ball_{r_x/2}(\bar x)
\end{equation}
and
\begin{equation}\label{eq:residualinduction}
 \begin{gathered}
 \bigl\|\Psi_{\bar x}(Y_j(z))-\widehat T_{\bar x}(z)\bigr\|\le\tfrac12b_{j+1}r^{j+1},\qquad
 \bigl\|D\bigl(\Psi_{\bar x}(Y_j(z))-\widehat T_{\bar x}(z)\bigr)\bigr\|\le\tfrac12(j+1)b_{j+1}r^{j},\\
 \norm{DY_j(z)}\le2(e+1).
 \end{gathered}
\end{equation}
The inclusion in~\eqref{eq:Yball} holds because $2(e+1)r\le r_x/2$ by the second term of $\widehat R_\nu$ in~\eqref{eq:liftconstants}.

\noindent\textbf{Step 1: derivatives of $H_{\bar x}^{-1}\widehat T_{\bar x}$.}
We split a direction $\delta$ in the same way as $z=(v,u)$, that is, $\delta=(\delta_v,\delta_u)$, and similarly $\delta^i=(\delta^i_v,\delta^i_u)$. By~\eqref{eq:Hinverse} and $T_{\bar x}(z)=(v,g_I(\bar x)\odot e^{-u})$,
\[
 \begin{aligned}
 H_{\bar x}^{-1}DT_{\bar x}(z)[\delta]&=Z_{\bar x}\delta_v-J_I(\bar x)^\dagger\Diag(g_I(\bar x))\bigl(e^{-u}\odot\delta_u\bigr),\\
 H_{\bar x}^{-1}D^kT_{\bar x}(z)[\delta^1,\ldots,\delta^k]&=(-1)^kJ_I(\bar x)^\dagger\Diag(g_I(\bar x))\bigl(e^{-u}\odot\delta^1_u\odot\cdots\odot\delta^k_u\bigr),\qquad k=2,3.
 \end{aligned}
\]
The two terms in the first equation are orthogonal, $\norm{J_I(\bar x)^\dagger\Diag(g_I(\bar x))}\le1$ by~\eqref{eq:Jdaggerbound} and $g_i(\bar x)\le\tau$ for $i\in I$, and the entries of $e^{-u}$ are at most $e$ because $\norm u\le r\le1$. Hence
\begin{equation}\label{eq:targetbounds}
 \norm{H_{\bar x}^{-1}D^kT_{\bar x}(z)}\le e,\qquad k=1,2,3.
\end{equation}
Moreover, $\widehat T_{\bar x}(z)=T_{\bar x}(z)+b_\nu\norm z^\nu(0,\one)$, $\norm{H_{\bar x}^{-1}(0,\one)}=\norm{J_I(\bar x)^\dagger\one}\le\sqrt m/\tau$ by~\eqref{eq:Hinverse} and~\eqref{eq:Jdaggerbound}, and $\bigl|D(\norm z^\nu)[\delta]\bigr|=\nu\norm z^{\nu-2}|z^\top\delta|\le\nu r^{\nu-1}\norm\delta$. With the last term of $\widehat R_\nu$ in~\eqref{eq:liftconstants}, this gives
\begin{equation}\label{eq:hattargetbound}
 \norm{H_{\bar x}^{-1}D\widehat T_{\bar x}(z)}\le e+\frac{\sqrt m}\tau\,\nu b_\nu r^{\nu-1}\le e+1 .
\end{equation}

\noindent\textbf{Step 2: the case $j=1$.}
Since $\widehat T_{\bar x}(0)=\Psi_{\bar x}(\bar x)$ and $Y_0(z)=\bar x$, \eqref{eq:chordstep} with $j=0$ gives
\begin{equation}\label{eq:Y1}
 Y_{1}(z)-\bar x=H_{\bar x}^{-1}\bigl(\widehat T_{\bar x}(z)-\widehat T_{\bar x}(0)\bigr).
\end{equation}
so $DY_{1}(z)=H_{\bar x}^{-1}D\widehat T_{\bar x}(z)$, and~\eqref{eq:hattargetbound} gives $\norm{DY_{1}(z)}\le e+1$ and $\norm{Y_{1}(z)-\bar x}\le(e+1)r$. By~\eqref{eq:Y1},
\begin{equation}\label{eq:Y1residual}
 \Psi_{\bar x}(Y_{1}(z))-\widehat T_{\bar x}(z)=\Psi_{\bar x}(Y_{1}(z))-\Psi_{\bar x}(\bar x)-H_{\bar x}\bigl(Y_{1}(z)-\bar x\bigr).
\end{equation}
which is the remainder of the first-order Taylor expansion of $\Psi_{\bar x}$ at $\bar x$, since $H_{\bar x}=D\Psi_{\bar x}(\bar x)$. The ball $\overline\Ball_{r_x}(\bar x)$ lies in $\mathcal N$, and only the second block $g_I$ of $\Psi_{\bar x}$ is nonlinear, with $|I|\le m$ rows $\nabla g_i^\top$ that are $\overline L_g$-Lipschitz by Proposition~\ref{prop:constants}(ii). Hence
\begin{equation}\label{eq:D2Psibound}
 {\norm{D\Psi_{\bar x}(x)-D\Psi_{\bar x}(y)}\le\sqrt m\,\overline L_g\norm{x-y},\qquad x,y\in\overline\Ball_{r_x}(\bar x)}.
\end{equation}
When $g$ is twice continuously differentiable, \eqref{eq:D2Psibound} gives $\norm{D^2\Psi_{\bar x}(x)}\le\sqrt m\,\overline L_g$ on the same ball.
By Taylor's theorem in integral form, \eqref{eq:Y1residual} and~\eqref{eq:D2Psibound} give $\norm{\Psi_{\bar x}(Y_{1}(z))-\widehat T_{\bar x}(z)}\le\tfrac12\sqrt m\,\overline L_g(e+1)^2r^2=\tfrac12b_2r^2$, and the derivative of~\eqref{eq:Y1residual}, which is $\bigl(D\Psi_{\bar x}(Y_{1}(z))-H_{\bar x}\bigr)DY_{1}(z)$, has norm at most $\sqrt m\,\overline L_g(e+1)r\cdot(e+1)=b_2r$. This proves~\eqref{eq:Yball} and~\eqref{eq:residualinduction} for $j=1$.

\noindent\textbf{Step 3: the induction step.}
Assume that~\eqref{eq:Yball} and~\eqref{eq:residualinduction} hold up to $j$ at every point of $\Ball_{\widehat R_\nu}$. We prove them for $j+1$.
\begin{itemize}
\item \textbf{The point $Y_{j+1}(z)$.} Summing~\eqref{eq:chordstep} gives $Y_{j+1}(z)-\bar x=Y_{1}(z)-\bar x-\sum_{k=1}^jH_{\bar x}^{-1}\bigl(\Psi_{\bar x}(Y_k(z))-\widehat T_{\bar x}(z)\bigr)$. The induction hypothesis gives $\norm{\Psi_{\bar x}(Y_k(z))-\widehat T_{\bar x}(z)}\le\tfrac12b_2r^2(\kappa_2r)^{k-1}$, with $\kappa_2r\le\tfrac12$ by the third term of $\widehat R_\nu$, and $\norm{H_{\bar x}^{-1}}\le1/\tau$ by Lemma~\ref{lem:atlasbounds}. Hence $\norm{Y_{j+1}(z)-\bar x}\le(e+1)r+b_2r^2/\tau\le2(e+1)r$, since $b_2r/\tau=(e+1)\kappa_2r/2$. So $Y_j(z)$, $Y_{j+1}(z)$ and the segment between them lie in $\Ball_{2(e+1)r}(\bar x)$.
\item \textbf{The factor $D\Psi_{\bar x}(y)-H_{\bar x}$.} For $y\in\Ball_{2(e+1)r}(\bar x)$, \eqref{eq:D2Psibound} gives $\norm{D\Psi_{\bar x}(y)-H_{\bar x}}\le\sqrt m\,\overline L_g\cdot2(e+1)r$, and $\norm{H_{\bar x}^{-1}}\le1/\tau$ gives
\begin{equation}\label{eq:contraction}
 \norm{H_{\bar x}^{-1}\bigl(D\Psi_{\bar x}(y)-H_{\bar x}\bigr)}\le\kappa_2r\le\tfrac12,\qquad
 \norm{\bigl(D\Psi_{\bar x}(y)-H_{\bar x}\bigr)H_{\bar x}^{-1}}\le\kappa_2r\le\tfrac12.
\end{equation}
\item \textbf{The term $\Psi_{\bar x}(Y_{j+1}(z))-\widehat T_{\bar x}(z)$.} Let $y_t(z):=(1-t)Y_j(z)+tY_{j+1}(z)$ for $t\in[0,1]$. Since $Y_{j+1}(z)-Y_j(z)=-H_{\bar x}^{-1}\bigl(\Psi_{\bar x}(Y_j(z))-\widehat T_{\bar x}(z)\bigr)$ by~\eqref{eq:chordstep}, the fundamental theorem of calculus applied to $t\mapsto\Psi_{\bar x}(y_t(z))$ gives
\begin{equation}\label{eq:residualrecursion}
 \begin{gathered}
 \Psi_{\bar x}(Y_{j+1}(z))-\widehat T_{\bar x}(z)=\mathcal M_j(z)\bigl(\Psi_{\bar x}(Y_j(z))-\widehat T_{\bar x}(z)\bigr),\\
 \mathcal M_j(z):=\int_0^1\bigl(H_{\bar x}-D\Psi_{\bar x}(y_t(z))\bigr)H_{\bar x}^{-1}\,dt .
 \end{gathered}
\end{equation}
The second bound in~\eqref{eq:contraction} gives $\norm{\mathcal M_j(z)}\le\kappa_2r$, so the induction hypothesis and $\kappa_2b_{j+1}=b_{j+2}$ give $\norm{\Psi_{\bar x}(Y_{j+1}(z))-\widehat T_{\bar x}(z)}\le\kappa_2r\cdot\tfrac12b_{j+1}r^{j+1}=\tfrac12b_{j+2}r^{j+2}$.
\item \textbf{The derivative $DY_{j+1}(z)$.} Differentiating~\eqref{eq:chordstep} gives $DY_{j+1}(z)=-H_{\bar x}^{-1}\bigl(D\Psi_{\bar x}(Y_j(z))-H_{\bar x}\bigr)DY_j(z)+H_{\bar x}^{-1}D\widehat T_{\bar x}(z)$, so the first bound in~\eqref{eq:contraction}, the induction hypothesis and~\eqref{eq:hattargetbound} give $\norm{DY_{j+1}(z)}\le\tfrac12\cdot2(e+1)+(e+1)=2(e+1)$.
\item \textbf{The derivative of $\Psi_{\bar x}(Y_{j+1}(z))-\widehat T_{\bar x}(z)$.} The bounds above hold at every point of $\Ball_{\widehat R_\nu}$, so $Dy_t=(1-t)DY_j+tDY_{j+1}$ has norm at most $2(e+1)$ there, and the points $y_t(z')$ lie in $\Ball_{r_x/2}(\bar x)$ for $\norm{z'}\le\widehat R_\nu$. Hence~\eqref{eq:D2Psibound}, the convexity of $\Ball_{\widehat R_\nu}$ and $\norm{H_{\bar x}^{-1}}\le1/\tau$ give $\norm{\mathcal M_j(z)-\mathcal M_j(z')}\le\sqrt m\,\overline L_g\cdot2(e+1)\norm{z-z'}/\tau=\kappa_2\norm{z-z'}$. We subtract~\eqref{eq:residualrecursion} at $z$ from~\eqref{eq:residualrecursion} at $z+\theta\delta$, where $\norm\delta=1$, divide by $\theta>0$, let $\theta\to0$ and take the supremum over $\delta$. With the induction hypothesis, this gives
\[
 \begin{aligned}
 \bigl\|D\bigl(\Psi_{\bar x}(Y_{j+1}(z))-\widehat T_{\bar x}(z)\bigr)\bigr\|
 &\le\Lip(\mathcal M_j)\,\bigl\|\Psi_{\bar x}(Y_j(z))-\widehat T_{\bar x}(z)\bigr\|\\
 &\quad+\norm{\mathcal M_j(z)}\,\bigl\|D\bigl(\Psi_{\bar x}(Y_j(z))-\widehat T_{\bar x}(z)\bigr)\bigr\|\\
 &\le\kappa_2\cdot\tfrac12b_{j+1}r^{j+1}+\kappa_2r\cdot\tfrac12(j+1)b_{j+1}r^{j}
 =\tfrac12(j+2)b_{j+2}r^{j+1}.
 \end{aligned}
\]
\end{itemize}
This completes the induction.

\noindent\textbf{Step 4: conclusions.}
For $j=\nu-1$, we have $\widehat X_{\bar x}(z)=Y_{\nu-1}(z)$ and $b_{j+1}=b_\nu$. Adding and subtracting $\widehat T_{\bar x}(z)=T_{\bar x}(z)+b_\nu\norm z^\nu(0,\one)$ in~\eqref{eq:defect} gives
\begin{equation}\label{eq:errorsplit}
 E_{\bar x}(z)=\Psi_{\bar x}(Y_{\nu-1}(z))-T_{\bar x}(z)=\bigl(\Psi_{\bar x}(Y_{\nu-1}(z))-\widehat T_{\bar x}(z)\bigr)+b_\nu\norm z^\nu(0,\one).
\end{equation}
We now prove the claims of Lemma~\ref{lem:finitefull}.
\begin{itemize}
\item \textbf{The bounds~\eqref{eq:liftbounds} and $\widehat X_{\bar x}(z)\in\Ball_{r_x/2}(\bar x)$.} These are~\eqref{eq:Yball} and the last bound in~\eqref{eq:residualinduction} with $j=\nu-1$.
\item \textbf{The bound $g_I(\widehat X_{\bar x}(z))\ge s(u)$ and strict feasibility.} The second block of $E_{\bar x}(z)$ is $g_I(\widehat X_{\bar x}(z))-s(u)$. By~\eqref{eq:errorsplit} and~\eqref{eq:residualinduction}, its entries are at least $b_\nu r^\nu-\tfrac12b_\nu r^\nu\ge0$. Since $s(u)>0$, and $g_j(\widehat X_{\bar x}(z))>\tau/2$ for $j\notin I$ by Lemma~\ref{lem:atlasbounds}, the point $\widehat X_{\bar x}(z)$ is strictly feasible.
\item \textbf{The bounds on $E_{\bar x}(z)$ and $DE_{\bar x}(z)$.} Let
\begin{equation}\label{eq:errorconstant}
 E_\nu:=\bigl(\sqrt m+\tfrac12\bigr)b_\nu .
\end{equation}
Since $\norm{(0,\one)}\le\sqrt m$ and $\bigl|D(\norm z^\nu)[\delta]\bigr|\le\nu r^{\nu-1}\norm\delta$, \eqref{eq:errorsplit}, its derivative and~\eqref{eq:residualinduction} give $\norm{E_{\bar x}(z)}\le(\tfrac12+\sqrt m)b_\nu r^\nu=E_\nu\norm z^\nu$ and $\norm{DE_{\bar x}(z)}\le(\tfrac12+\sqrt m)\nu b_\nu r^{\nu-1}=\nu E_\nu\norm z^{\nu-1}$.
\item \textbf{The identity $\widehat X_{\bar x}(0)=\bar x$.} Since $\widehat T_{\bar x}(0)=\Psi_{\bar x}(\bar x)$ and $Y_0(0)=\bar x$, \eqref{eq:chordstep} gives $Y_j(0)=\bar x$ for every $j$.
\end{itemize}
\end{proof}
\noindent\textbf{Proof of Lemma~\ref{lem:finite}.}
Lemma~\ref{lem:finite} is part of Lemma~\ref{lem:finitefull}, since~\eqref{eq:defect} gives $\Psi_{\bar x}(\widehat X_{\bar x}(z))-T_{\bar x}(z)=E_{\bar x}(z)$.

\subsection{Proof of Proposition~\ref{prop:majorant}}\label{proof:prop:majorant}
By~\eqref{eq:majorant}, $\widehat F_{\bar x,\lambda}=\widetilde P_{\bar x,\lambda}\circ\widehat X_{\bar x}+\lambda\one^\top u-\lambda\sum_{i\in I}\log g_i(\bar x)$, which is~\eqref{eq:exactobjective} with $X_{\bar x}$ replaced by $\widehat X_{\bar x}$. Throughout, $\norm z\le\widehat R_\nu$, so $\widehat X_{\bar x}(z)\in\Ball_{r_x/2}(\bar x)$ by Lemma~\ref{lem:finitefull}, where Step~1 of the proof of Lemma~\ref{lem:exactsmooth} gives the bounds~\eqref{eq:ellSmall} on $\widetilde P_{\bar x,\lambda}$. Let
\begin{equation}\label{eq:finitepi}
 \begin{gathered}
 \pi_1^{(2)}:=e+\frac{2\sqrt m\,b_2\widehat R_2}\tau,\qquad
 \pi_2^{(2)}:=e+\frac{2\sqrt m\,b_2}\tau,\\
 \pi_1^{(3)}:=e+\frac{3\sqrt m\,b_3\widehat R_3^2}\tau,\qquad
 \pi_2^{(3)}:=e+\frac{6\sqrt m\,b_3\widehat R_3}\tau,\qquad
 \pi_3^{(3)}:=e+\frac{12\sqrt m\,b_3}\tau,
 \end{gathered}
\end{equation}
and
\begin{equation}\label{acc:eq:cubicderivatives}
 \begin{aligned}
 &\nu=2:\quad \widehat d_1:=\pi_1^{(2)},\qquad \widehat d_2:=\pi_2^{(2)},\\
 &\nu=3:\quad \widehat d_1:=\tfrac32\pi_1^{(3)},\qquad
 \widehat d_2:=\tfrac32\pi_2^{(3)}+\frac{\sqrt m\,\overline{L}_g(\pi_1^{(3)})^2}\tau,\\
 &\phantom{\nu=3:\quad}\widehat d_3:=\tfrac32\pi_3^{(3)}
       +\frac{\sqrt m}{\tau}\bigl(3\overline{L}_g\pi_1^{(3)}\pi_2^{(3)}+\overline{\overline{L}}_g(\pi_1^{(3)})^3\bigr).
 \end{aligned}
\end{equation}
In Step~1 below, we show that $\widehat d_1$ bounds $\norm{D\widehat X_{\bar x}}$ and $\widehat d_2$ is a Lipschitz constant of $D\widehat X_{\bar x}$, and that, for $\nu=3$ under Assumption~\ref{ass:order}, $\widehat d_2$ bounds $\norm{D^2\widehat X_{\bar x}}$ and $\widehat d_3$ is a Lipschitz constant of $D^2\widehat X_{\bar x}$. Step~3 of the proof of Lemma~\ref{lem:exactsmooth}, with $X_{\bar x}$, $d_1$, $d_2$, $d_3$ replaced by $\widehat X_{\bar x}$, $\widehat d_1$, $\widehat d_2$, $\widehat d_3$, then gives~(i) and~(ii) with the constants
\begin{equation}\label{eq:finiteMj}
 L_{\widehat F,\nu}:=L_{\widetilde P}\widehat d_1+\sqrt m,\qquad
 \overline L_{\widehat F,\nu}:=\overline L_{\widetilde P}\widehat d_1^2+L_{\widetilde P}\widehat d_2,\qquad
 \overline{\overline L}_{\widehat F,3}:=\overline{\overline L}_{\widetilde P}\widehat d_1^3+3\overline L_{\widetilde P}\widehat d_1\widehat d_2+L_{\widetilde P}\widehat d_3.
\end{equation}

\noindent\textbf{Step 1: derivatives of $\widehat X_{\bar x}$.}
Differentiating~\eqref{eq:Y1} gives, for $k=1,2$, $D^kY_{1}(z)=H_{\bar x}^{-1}D^kT_{\bar x}(z)+b_\nu D^k\bigl(\norm z^\nu\bigr)\,H_{\bar x}^{-1}(0,\one)$. By~\eqref{eq:targetbounds}, $\norm{H_{\bar x}^{-1}D^kT_{\bar x}}\le e$ for $k=1,2,3$, and $\norm{H_{\bar x}^{-1}(0,\one)}\le\sqrt m/\tau$. The first two derivatives of $\norm z^2$ have norms $2\norm z$ and $2$. Those of $\norm z^3$ have norms at most $3\norm z^2$ and $6\norm z$, since its Hessian is $3\norm z\,\mathrm{Id}+3zz^\top/\norm z$ for $z\ne0$ and $0$ at $z=0$, and this Hessian is $12$-Lipschitz, since for $z\ne0$ its derivative in a unit direction $h$, which is $\bigl(3(z^\top h)\,\mathrm{Id}+3(hz^\top+zh^\top)\bigr)/\norm z-3(z^\top h)zz^\top/\norm z^3$, has norm at most $12$. With~\eqref{eq:finitepi}, this gives
\begin{equation}\label{eq:Y1bounds}
 \norm{DY_{1}(z)}\le\pi_1^{(\nu)},\qquad\norm{D^2Y_{1}(z)}\le\pi_2^{(\nu)},\qquad
 \Lip(D^2Y_{1})\le\pi_3^{(3)}\quad(\nu=3).
\end{equation}
For $\nu=2$, $\widehat X_{\bar x}=Y_{1}$, so $\norm{D\widehat X_{\bar x}}\le\widehat d_1$ and $\norm{D^2\widehat X_{\bar x}}\le\widehat d_2$, and $D\widehat X_{\bar x}$ is $\widehat d_2$-Lipschitz.

For $\nu=3$, $\widehat X_{\bar x}=Y_{2}$. Differentiating~\eqref{eq:chordstep} with $j=1$ and using $D\widehat T_{\bar x}=H_{\bar x}DY_{1}$, which follows from~\eqref{eq:Y1}, give $DY_{2}=Q\,DY_{1}+DY_{1}$ with $Q(z):=-H_{\bar x}^{-1}\bigl(D\Psi_{\bar x}(Y_{1}(z))-H_{\bar x}\bigr)$. Since $Y_{1}(z)\in\Ball_{r_x/2}(\bar x)$ by~\eqref{eq:Yball}, the first bound in~\eqref{eq:contraction} gives $\norm Q\le\tfrac12$. By~\eqref{eq:D2Psibound}, $\norm{H_{\bar x}^{-1}}\le1/\tau$, \eqref{eq:Y1bounds} and the convexity of $\Ball_{\widehat R_3}$, the map $Q$ is $\frac{\sqrt m\,\overline L_g}\tau\pi_1^{(3)}$-Lipschitz. Hence $\norm{DY_{2}}\le\tfrac32\pi_1^{(3)}=\widehat d_1$, and the rules~\eqref{eq:liprules} give
\[
 \Lip(DY_{2})\le\norm Q\Lip(DY_{1})+\Lip(Q)\norm{DY_{1}}+\Lip(DY_{1})\le\tfrac12\pi_2^{(3)}+\frac{\sqrt m\,\overline L_g}\tau(\pi_1^{(3)})^2+\pi_2^{(3)}=\widehat d_2 .
\]
Under Assumption~\ref{ass:order}, $\Psi_{\bar x}$ is twice continuously differentiable, and differentiating $DY_{2}$ once more, with $DQ(z)[\delta']=-H_{\bar x}^{-1}D^2\Psi_{\bar x}(Y_{1}(z))\bigl[DY_{1}(z)\delta',\ \cdot\,\bigr]$, gives
\begin{equation}\label{eq:Y2second}
 D^2Y_{2}(z)[\delta,\delta']=Q(z)D^2Y_{1}(z)[\delta,\delta']+D^2Y_{1}(z)[\delta,\delta']-H_{\bar x}^{-1}D^2\Psi_{\bar x}(Y_{1}(z))\bigl[DY_{1}(z)\delta',\,DY_{1}(z)\delta\bigr].
\end{equation}
Since $DY_{2}$ is $\widehat d_2$-Lipschitz, $\norm{D^2Y_{2}}\le\widehat d_2$. By~\eqref{eq:D2Psibound}, $\norm{D^2\Psi_{\bar x}(Y_{1})}\le\sqrt m\,\overline L_g$, and by~\eqref{eq:D2Psi}, Assumption~\ref{ass:order} and $\Lip(Y_{1})\le\pi_1^{(3)}$, the map $z\mapsto D^2\Psi_{\bar x}(Y_{1}(z))$ is $\sqrt m\,\overline{\overline L}_g\pi_1^{(3)}$-Lipschitz. The rules~\eqref{eq:liprules} applied to the three terms of~\eqref{eq:Y2second} then give
\[
 \Lip(D^2Y_{2})\le\Bigl(\tfrac12\pi_3^{(3)}+\frac{\sqrt m\,\overline L_g}\tau\pi_1^{(3)}\pi_2^{(3)}\Bigr)+\pi_3^{(3)}+\frac{\sqrt m}\tau\bigl(\overline{\overline L}_g(\pi_1^{(3)})^3+2\overline L_g\pi_1^{(3)}\pi_2^{(3)}\bigr)=\widehat d_3 .
\]

\noindent\textbf{Step 2: proof of~(iii).} For $i\in I$, $g_i(\widehat X_{\bar x}(z))=s_i(u)+E_i(z)$, where $E_i(z)$ is the entry of the coordinate error~\eqref{eq:defect} for the constraint $i$. Factoring out $s_i(u)$ gives
\[
 -\log g_i(\widehat X_{\bar x}(z))
 =-\log g_i(\bar x)+u_i-\log\Bigl(1+\frac{E_i(z)}{s_i(u)}\Bigr).
\]
Inserting this into $P_\lambda(\widehat X_{\bar x}(z))=\widetilde P_{\bar x,\lambda}(\widehat X_{\bar x}(z))-\lambda\sum_{i\in I}\log g_i(\widehat X_{\bar x}(z))$ and comparing with~\eqref{eq:majorant}, we get
\begin{equation}\label{eq:gapidentity}
 \widehat F_{\bar x,\lambda}(z)-P_\lambda(\widehat X_{\bar x}(z))
 =\lambda\sum_{i\in I}\log\Bigl(1+\frac{E_i(z)}{s_i(u)}\Bigr)\ge0,\qquad
 \widehat F_{\bar x,\lambda}(0)=P_\lambda(\bar x).
\end{equation}
The inequality holds since $E_i(z)\ge0$ by Lemma~\ref{lem:finite}, and the equality holds since $\widehat X_{\bar x}(0)=\bar x$, so that $E_{\bar x}(0)=0$. This proves~(iii).

\subsection{Proof of Theorem~\ref{thm:finitecertificate}}\label{proof:thm:finitecertificate}
Let $(p,\mu_I)$ solve~\eqref{eq:propmultiplier} at $x=\widehat X_{\bar x}(z)$, and set $\mu_{I^c}:=\lambda\one/g_{I^c}(x)$. By~\eqref{eq:defect}, $\Psi_{\bar x}(x)=T_{\bar x}(z)+E_{\bar x}(z)$, so $g_I(x)=s(u)+E_I(z)$, where $E_I(z)$ is the second block of $E_{\bar x}(z)$. By Lemma~\ref{lem:finitefull}, $x\in\Ball_{r_x/2}(\bar x)$, so $\norm{D\Psi_{\bar x}(x)^{-1}}\le2/\tau$ by Lemma~\ref{lem:atlasbounds}, and $E_{\bar x}$ satisfies~\eqref{eq:defectbounds}. We follow the three steps of the proof of Proposition~\ref{prop:exactKKT}.

\noindent\textbf{Step 1: the gradient of $\widehat F_{\bar x,\lambda}$.}
As in Step~1 of the proof of Proposition~\ref{prop:exactKKT}, \eqref{eq:exactdecomposition} holds, so $(p,\mu_I)=\bigl(D\Psi_{\bar x}(x)^{-1}\bigr)^\top\nabla\widetilde P_{\bar x,\lambda}(x)$, and Step~1 of the proof of Lemma~\ref{lem:exactsmooth} gives
\begin{equation}\label{eq:finitemultiplierbound}
 \norm{(p,\mu_I)}\le\frac{2L_{\widetilde P}}\tau=:W .
\end{equation}
Differentiating $\Psi_{\bar x}(\widehat X_{\bar x}(z))=T_{\bar x}(z)+E_{\bar x}(z)$ gives $D\widehat X_{\bar x}(z)=D\Psi_{\bar x}(x)^{-1}\bigl(DT_{\bar x}(z)+DE_{\bar x}(z)\bigr)$, so the computation of~\eqref{eq:exactgradient}, applied to~\eqref{eq:majorant}, gives
\begin{equation}\label{eq:finitegradientidentity}
 \nabla\widehat F_{\bar x,\lambda}(z)
     =\begin{pmatrix}p\\\lambda\one-s(u)\odot\mu_I\end{pmatrix}+DE_{\bar x}(z)^\top\begin{pmatrix}p\\\mu_I\end{pmatrix},
\end{equation}
where the last term has norm at most $\nu WE_\nu\norm z^{\nu-1}$ by~\eqref{eq:defectbounds} and~\eqref{eq:finitemultiplierbound}.

\noindent\textbf{Step 2: $\mu\ge0$.}
Let
\begin{equation}\label{eq:finitecertconstants}
 C_\nu:=WE_\nu(\nu+\widehat R_\nu)\ge\nu WE_\nu .
\end{equation}
By~\eqref{eq:finitegradientidentity}, $\norm{(p,\lambda\one-s(u)\odot\mu_I)}\le\norm{\nabla\widehat F_{\bar x,\lambda}(z)}+\nu WE_\nu\norm z^{\nu-1}\le\mathcal T_{\bar x}(z)\le\lambda$, and $\mu\ge0$ follows as in Step~2 of the proof of Proposition~\ref{prop:exactKKT}.

\noindent\textbf{Step 3: the KKT residual.}
Step~3 of the proof of Proposition~\ref{prop:exactKKT} uses $g_I(x)=s(u)$ only for $g(x)\odot\mu$, so the same computation gives
\[
 \begin{pmatrix}\nabla f(x)-J(x)^\top\mu\\g(x)\odot\mu\end{pmatrix}
 =\begin{pmatrix}Z_{\bar x}p\\-\iota_I\bigl(\lambda\one-s(u)\odot\mu_I\bigr)\end{pmatrix}
   +\lambda\begin{pmatrix}-J(x)^\top(1/g_i^0)_{i=1}^m\\\one\end{pmatrix}
   +\begin{pmatrix}0\\\iota_I\bigl(E_I(z)\odot\mu_I\bigr)\end{pmatrix}.
\]
The three vectors on the right-hand side have norms at most $\norm{\nabla\widehat F_{\bar x,\lambda}(z)}+\nu WE_\nu\norm z^{\nu-1}$ by Step~2, $\lambda\sqrt m\,(1+wL_g)$, and $\norm{E_{\bar x}(z)}\norm{\mu_I}\le WE_\nu\norm z^\nu\le WE_\nu\widehat R_\nu\norm z^{\nu-1}$. By~\eqref{eq:finitecertconstants}, this gives $M(x)\le\E(x,\mu)\le\mathcal T_{\bar x}(z)+\lambda\sqrt m\,(1+wL_g)\le\Gamma\lambda$, which is~\eqref{eq:finitecertificate}.

\subsection{Counting operations}\label{app:linalg:model}
The computational complexity of a method is the total number of operations it performs, including all operations inside subproblems. We count the following as one operation each:
\begin{itemize}
\item an addition, subtraction, multiplication, division or comparison of two real numbers;
\item a square root, an exponential or a logarithm of a real number.
\end{itemize}
One evaluation of $f$, $g$ and their first derivatives at a point is counted separately, with cost $c_{\rm data}$. Throughout, $\bar r:=\min\{m,n\}$.

Algorithms~\ref{alg:gradient} and~\ref{acc:alg:ragd} compute the QR factorization of $J_I(\bar x)^\top$ once at each base point $\bar x$ and use it in every linear solve with $H_{\bar x}$ and $H_{\bar x}^\top$. Write $I=I(\bar x)$ and $r=|I|$, and suppose $r\ge1$. Then $r\le\bar r$ and $J_I(\bar x)$ has full row rank by Proposition~\ref{prop:constants}, and the Householder QR factorization is
\begin{equation}\label{eq:linalg:qr}
 J_I(\bar x)^\top=\mathcal Q_{\bar x}
 \begin{pmatrix}\mathcal R_{\bar x}\\0\end{pmatrix},\qquad
 \mathcal Q_{\bar x}=[U_{\bar x}\ \ Z_{\bar x}],\qquad
 \mathcal Q_{\bar x}^\top\mathcal Q_{\bar x}=\mathrm{Id},
\end{equation}
where $\mathcal Q_{\bar x}\in\R^{n\times n}$ is orthogonal and stored as $r$ Householder reflectors~\citep{Householder1958}, and $\mathcal R_{\bar x}\in\R^{r\times r}$ is nonsingular and upper triangular. Since $J_I(\bar x)=[\mathcal R_{\bar x}^\top\ \ 0]\,\mathcal Q_{\bar x}^\top$, the $n-r$ orthonormal columns of $Z_{\bar x}$ lie in $\ker J_I(\bar x)$, which has dimension $n-r$, so this $Z_{\bar x}$ is a valid choice in Section~\ref{sec:atlas}.

\begin{lemma}[Standard costs]\label{lem:linalg:basic}
The following hold.
\begin{enumerate}[label=(\roman*)]
\item Computing the factorization~\eqref{eq:linalg:qr} costs $O(nr^2)$ operations.
\item Multiplying a vector by $\mathcal Q_{\bar x}$ or by $\mathcal Q_{\bar x}^\top$ costs $O(nr)$ operations.
\item Solving a linear system with $\mathcal R_{\bar x}$ or with $\mathcal R_{\bar x}^\top$ costs $O(r^2)$ operations.
\item For every $x$, multiplying a vector by $J(x)$ or by $J(x)^\top$ costs $O(nm)$ operations, and by $J_I(x)$ or by $J_I(x)^\top$ costs $O(nr)$ operations.
\end{enumerate}
\end{lemma}
\begin{proof}
The costs in~(i) and~(ii) are those of Householder QR and of applying Householder reflectors, and the cost in~(iii) is that of forward and back substitution; see~\citet[Chapters~3 and~5]{GVL}. The bound in~(iv) holds because each entry of the product is an inner product of length at most $\max\{m,n\}$, and there are at most $\max\{m,n\}$ entries, with $m$ replaced by $r$ for $J_I(x)$.
\end{proof}

\begin{lemma}[Cost of one local gradient]\label{lem:linalg:cost}
Let $\nu\ge2$ be an integer. Then the following hold.
\begin{enumerate}[label=(\roman*)]
\item With the factorization~\eqref{eq:linalg:qr}, one linear solve with $H_{\bar x}$ or with $H_{\bar x}^\top$ costs $O(n\bar r)$.
\item With this factorization, the point $\widehat X_{\bar x}(z)$ at a point $z$ is computed with $\nu-1$ linear solves with $H_{\bar x}$, at most $\nu-2$ evaluations of $f$, $g$ and their first derivatives, and $O(\nu(c_{\rm data}+nm))$ arithmetic operations in total.
\item Let $\nu\in\{2,3\}$. With this factorization, the point $\widehat X_{\bar x}(z)$ and the gradient $\nabla\widehat F_{\bar x,\lambda}(z)$ at a point $z$ are computed with $\nu-1$ linear solves with $H_{\bar x}$, $\nu-1$ linear solves with $H_{\bar x}^\top$, at most $\nu-1$ evaluations of $f$, $g$ and their first derivatives, and $O(c_{\rm data}+nm)$ arithmetic operations in total.
\end{enumerate}
\end{lemma}
\begin{proof}
\noindent\textbf{Proof of~(i).} Since $\mathcal Q_{\bar x}=[U_{\bar x}\ \ Z_{\bar x}]$ is orthogonal and $J_I(\bar x)\mathcal Q_{\bar x}=[\mathcal R_{\bar x}^\top\ \ 0]$ by~\eqref{eq:linalg:qr},
\[
 H_{\bar x}\mathcal Q_{\bar x}=\begin{pmatrix}0&\mathrm{Id}_{n-r}\\\mathcal R_{\bar x}^\top&0\end{pmatrix}.
\]
Inverting this matrix gives, for $v\in\R^{n-r}$, $\zeta\in\R^r$ and $w\in\R^n$ with $(w_N,w_T):=\mathcal Q_{\bar x}^\top w$ and $w_N\in\R^r$,
\begin{equation}\label{eq:linalg:solves}
 H_{\bar x}^{-1}\begin{pmatrix}v\\\zeta\end{pmatrix}
 =\mathcal Q_{\bar x}\begin{pmatrix}\bigl(\mathcal R_{\bar x}^\top\bigr)^{-1}\zeta\\v\end{pmatrix},\qquad
 \bigl(H_{\bar x}^{-1}\bigr)^\top w=\begin{pmatrix}w_T\\\mathcal R_{\bar x}^{-1}w_N\end{pmatrix}.
\end{equation}
Each solve in~\eqref{eq:linalg:solves} uses one triangular solve, which costs $O(r^2)$, and one product with $\mathcal Q_{\bar x}$ or $\mathcal Q_{\bar x}^\top$, which costs $O(nr)$, by Lemma~\ref{lem:linalg:basic}. Since $r\le\min\{n,\bar r\}$, each solve costs $O(n\bar r)$. When $r=n$, the vectors $v$ and $w_T$ have no entries. When $I=\varnothing$, $Z_{\bar x}=H_{\bar x}=\mathrm{Id}$ and no factorization is needed.

\noindent\textbf{Proof of~(ii) and~(iii).} Since $Z_{\bar x}$ consists of the last $n-r$ columns of $\mathcal Q_{\bar x}$, the products $Z_{\bar x}p=\mathcal Q_{\bar x}(0,p)$ and $Z_{\bar x}^\top w=w_T$ cost $O(nr)$. Algorithm~\ref{alg:map} computes $\widehat T_{\bar x}(z)$ with $O(n)$ operations and takes $\nu-1$ chord steps, each with one forward solve and $O(n)$ additions. The first step uses $\Psi_{\bar x}(\bar x)=(0,g_I(\bar x))$, which is known, and each later step needs $\Psi_{\bar x}(Y_j(z))=\bigl(Z_{\bar x}^\top(Y_j(z)-\bar x),\,g_I(Y_j(z))\bigr)$, that is, one evaluation of $f$, $g$ and their first derivatives and $O(nr)$ operations. Since $r\le\bar r\le m$, this gives~(ii).

For~(iii), differentiating~\eqref{eq:Y1} and~\eqref{eq:chordstep} gives $DY_{1}=H_{\bar x}^{-1}D\widehat T_{\bar x}$ and $DY_{2}=\bigl(2\,\mathrm{Id}-H_{\bar x}^{-1}D\Psi_{\bar x}(Y_{1})\bigr)H_{\bar x}^{-1}D\widehat T_{\bar x}$, so the chain rule applied to~\eqref{eq:majorant} gives
\begin{equation}\label{eq:reversegradient}
 \begin{aligned}
 \nu=2:&\quad \nabla\widehat F_{\bar x,\lambda}(z)=D\widehat T_{\bar x}(z)^\top\bigl(H_{\bar x}^{-1}\bigr)^\top\nabla\widetilde P_{\bar x,\lambda}(Y_{1}(z))+\lambda(0,\one),\\
 \nu=3:&\quad \nabla\widehat F_{\bar x,\lambda}(z)=D\widehat T_{\bar x}(z)^\top\bigl(H_{\bar x}^{-1}\bigr)^\top\Bigl(2\nabla\widetilde P_{\bar x,\lambda}(Y_{2}(z))\\
 &\hspace{4.5cm}-D\Psi_{\bar x}(Y_{1}(z))^\top\bigl(H_{\bar x}^{-1}\bigr)^\top\nabla\widetilde P_{\bar x,\lambda}(Y_{2}(z))\Bigr)+\lambda(0,\one).
 \end{aligned}
\end{equation}
We compute the right-hand side of~\eqref{eq:reversegradient} from right to left.
\begin{itemize}
\item The gradient $\nabla\widetilde P_{\bar x,\lambda}=\nabla f+\lambda J^\top(1/g_i^0)_{i=1}^m-\lambda J_{I^c}^\top\bigl(1/g_i\bigr)_{i\notin I}$ at $Y_{\nu-1}(z)$ needs one evaluation of $f$, $g$ and their first derivatives and $O(nm)$ operations by Lemma~\ref{lem:linalg:basic}(iv).
\item Each product with $\bigl(H_{\bar x}^{-1}\bigr)^\top$ is one adjoint solve. There is one for $\nu=2$ and two for $\nu=3$.
\item For $\nu=3$, the product $D\Psi_{\bar x}(Y_{1}(z))^\top(p,t)=Z_{\bar x}p+J_I(Y_{1}(z))^\top t$ costs $O(nr)$, with $J_I(Y_{1}(z))$ from the evaluation at $Y_{1}(z)$ in Algorithm~\ref{alg:map}.
\item The product $D\widehat T_{\bar x}(z)^\top(p,t)=\bigl(p,-s(u)\odot t\bigr)+\nu b_\nu\norm z^{\nu-2}(\one^\top t)z$ and the remaining vector operations cost $O(n)$.
\end{itemize}
In total, $\widehat X_{\bar x}(z)$ and $\nabla\widehat F_{\bar x,\lambda}(z)$ use $\nu-1$ forward solves, $\nu-1$ adjoint solves, at most $\nu-1$ evaluations of $f$, $g$ and their first derivatives, and $O(c_{\rm data}+nm)$ operations, since $r\le\bar r\le m$. When $I=\varnothing$, $\widehat X_{\bar x}(z)=\bar x+v$ and $\nabla\widehat F_{\bar x,\lambda}(z)=\nabla\widetilde P_{\bar x,\lambda}(\bar x+v)$, which need one evaluation and $O(nm)$ operations.
\end{proof}

\subsection{Proof of Theorem~\ref{thm:reduction}}\label{proof:thm:reduction}
The proof of Theorem~\ref{thm:exactreduction} in Section~\ref{sec:idealscheme} applies with Lemma~\ref{lem:atlas}, \eqref{eq:exacttransfer} and Proposition~\ref{prop:exactKKT} replaced by Lemma~\ref{lem:finite}, \eqref{eq:descenttransfer} and Theorem~\ref{thm:finitecertificate}. It shows that every base point lies in $\KK_0\cap\OO$, that case~(i) occurs at most $\lfloor\Delta_0/\Delta_\lambda\rfloor$ times, and that the output is a strictly feasible $\eps$-KKT point.

For the number of arithmetic operations, consider one base point $x^k$. Building the local coordinates needs one evaluation of $f$, $g$ and their first derivatives at $x^k$, $O(m)$ comparisons to form $I(x^k)$, and the factorization~\eqref{eq:linalg:qr}, which costs $O(n\bar r^2)$ by Lemma~\ref{lem:linalg:basic}(i). The run of the local method costs at most $N_\lambda$ operations, and computing $\widehat X_{x^k}(z)$ costs $O(\nu(c_{\rm data}+nm))$ by Lemma~\ref{lem:linalg:cost}(ii). Since $m\le nm$ and there are at most $\lfloor\Delta_0/\Delta_\lambda\rfloor+1$ base points, this gives~\eqref{eq:genericcount}.

\subsection{Limit points of the outputs}\label{proof:cor:limits}
Theorem~\ref{thm:reduction} holds for a fixed tolerance. When the tolerance tends to zero, the outputs of LUR approach KKT points.
\begin{corollary}[Limit points of the outputs]\label{cor:limits}
Let Assumption~\ref{ass:base} hold, fix an integer $\nu\ge2$, let $\eps_k\to0$, and let $x_k$ be the output of LUR in Theorem~\ref{thm:reduction} with $\eps=\eps_k$. Then $\{x_k\}_{k=1}^{\infty}$ has a limit point, and every limit point lies in $\KK_0$ and is a KKT point of~\eqref{eq:problem}.
\end{corollary}
\begin{proof}
Let $\lambda_k=\eps_k/\Gamma$. By Theorem~\ref{thm:reduction}, $x_k=\widehat X_{\bar x_k}(z_k)$ for a base point $\bar x_k\in\KK_0$ and a point $z_k$ with $\norm{z_k}\le\widehat R_\nu$ and $\mathcal T_{\bar x_k}(z_k)\le\lambda_k$.

\noindent\textbf{Step 1: limit points exist and lie in $\KK_0$.}
By~\eqref{eq:testfunction}, $C_\nu\norm{z_k}^{\nu-1}\le\lambda_k$, so~\eqref{eq:liftbounds} gives $\norm{x_k-\bar x_k}\le2(e+1)(\lambda_k/C_\nu)^{1/(\nu-1)}\to0$. Since $\bar x_k\in\KK_0$ and $\KK_0$ is compact, $\{x_k\}_{k=1}^{\infty}$ has a limit point, and every limit point lies in $\KK_0$.

\noindent\textbf{Step 2: every limit point is a KKT point.}
Let $x_k\to x^\ast$ along a subsequence, and let $\mu_k\ge0$ be the multiplier of Theorem~\ref{thm:finitecertificate} at $x_k$, so that $\E(x_k,\mu_k)\le\eps_k$. By~\eqref{eq:closedM},
\begin{equation}\label{eq:limitresiduals}
 \nabla f(x_k)-J(x_k)^\top\mu_k\to0,\qquad g(x_k)\odot\mu_k\to0.
\end{equation}
For $i\notin A(x^\ast)$, $g_i(x_k)\to g_i(x^\ast)>0$, so $\mu_{k,i}\to0$. Suppose that $\norm{\mu_k}\to\infty$ along a subsequence. Then a limit $\widehat\mu$ of $\mu_k/\norm{\mu_k}$ satisfies $\widehat\mu\ge0$, $\norm{\widehat\mu}=1$ and $\widehat\mu_i=0$ for $i\notin A(x^\ast)$, and dividing the first limit in~\eqref{eq:limitresiduals} by $\norm{\mu_k}$ gives $J_{A(x^\ast)}(x^\ast)^\top\widehat\mu_{A(x^\ast)}=0$. This contradicts LICQ at $x^\ast\in\KK_0$. Hence $\{\mu_k\}_{k=1}^{\infty}$ is bounded, and a limit $\bar\mu\ge0$ of a subsequence satisfies $\nabla f(x^\ast)-J(x^\ast)^\top\bar\mu=0$ and $g(x^\ast)\odot\bar\mu=0$ by~\eqref{eq:limitresiduals}. Since $g(x^\ast)\ge0$, the point $x^\ast$ is a KKT point.
\end{proof}

\section{Proofs for Sections~\ref{sec:firstorder} and~\ref{sec:acceleration}}\label{app:linalg}
This appendix proves Theorem~\ref{cor:CGD}, Proposition~\ref{acc:prop:epoch}, Lemma~\ref{acc:lem:epoch} and Theorem~\ref{acc:thm:global}, with the operations counted as in Appendix~\ref{app:linalg:model}.

\subsection{Proof of Theorem~\ref{cor:CGD}}\label{proof:thm:CGD}
Section~\ref{sec:firstorder} shows that the local method of Algorithm~\ref{alg:gradient} satisfies the assumptions of Theorem~\ref{thm:reduction} with $\Delta_\lambda=\Delta_\lambda^{\rm GD}$ and $N_\lambda=O(c_{\rm data}+nm)$. Hence Theorem~\ref{thm:reduction} shows that Algorithm~\ref{alg:gradient} returns a strictly feasible $\eps$-KKT point and that all its base points lie in $\KK_0\cap\OO$.

\noindent\textbf{Proof of~(i).} With $\lambda=\eps/\Gamma$, Theorem~\ref{thm:reduction} shows that the local method is run at most~\eqref{eq:CGDN} times, which is at most $1+2\Delta_0\Gamma^2/(\alpha\eps^2)=O(\eps^{-2})$. Each run computes one gradient, so the algorithm computes one gradient at each base point.

\noindent\textbf{Proof of~(ii).} At a base point $\bar x$, one iteration evaluates $f$, $g$ and their first derivatives at $\bar x$, which costs $c_{\rm data}$, forms $I(\bar x)$ with $O(m)$ comparisons, and factors $H_{\bar x}$ by~\eqref{eq:linalg:qr}, which costs $O(n\bar r^2)$ by Lemma~\ref{lem:linalg:basic}(i). It then computes $\nabla\widehat F_{\bar x,\lambda}(0)$ by~\eqref{eq:reversegradient} with $\nu=2$ and $Y_{1}(0)=\bar x$, which needs $O(nm)$ operations for $\nabla\widetilde P_{\bar x,\lambda}(\bar x)$ by Lemma~\ref{lem:linalg:basic}(iv), one adjoint solve, which costs $O(n\bar r)$ by Lemma~\ref{lem:linalg:cost}(i), and $O(n)$ further operations. The test $\norm{\nabla\widehat F_{\bar x,\lambda}(0)}>\lambda$ costs $O(n)$. If the test holds, the next base point $\widehat X_{\bar x}(z)=Y_{1}(z)$ needs $O(n)$ operations for $\widehat T_{\bar x}(z)$ and one forward solve, by~\eqref{eq:Y1}. Since $\bar r\le m$, one iteration costs $O(c_{\rm data}+nm+n\bar r^2)$.

\noindent\textbf{Proof of~(iii).} By~\eqref{eq:genericcount} with $\nu=2$, $N_\lambda=O(c_{\rm data}+nm)$ and $\Delta_\lambda=\Delta_\lambda^{\rm GD}$, the total number of arithmetic operations is at most $O(c_{\rm data}+nm+n\bar r^2)$ times~\eqref{eq:CGDN}, which is $O\bigl((c_{\rm data}+nm+n\bar r^2)\bigl[1+\frac{\Delta_0\Gamma^2}{\alpha\eps^2}\bigr]\bigr)=O(\eps^{-2})$.

\subsection{Proof of Proposition~\ref{acc:prop:epoch}}\label{proof:acc:prop:epoch}
Proposition~\ref{acc:prop:epoch} is essentially due to \citet{LiLin}; we only need to check that the epoch stays in $\Ball_{\bar R}$. Before the restart, $\norm{z^k}\le B$ and $\norm{y^k}\le2B$ by~\citet[(8b), (9) and (10)]{LiLin}, so these points lie in $\Ball_{\bar R/2}$. The point that triggers the restart is one gradient step from $y^{j-1}$, so
\[
 \norm{z^j}\le\norm{y^{j-1}}+\eta\norm{\nabla\psi(y^{j-1})}\le2B+\frac{L_\psi}{4\Lambda}\le\frac{\bar R}2+\frac{\bar R}4=\frac{3\bar R}4.
\]
Without a restart, $\widehat y$ is an average of the $y^k$, so $\norm{\widehat y}\le2B$. Since the ball is convex, the segments between these points also lie in $\Ball_{\bar R}$. The proofs of Corollary~12 and Lemma~13 of \citet{LiLin} use the Lipschitz continuity of the gradient and the Hessian only at these points and on these segments. Since $\Lambda\ge \overline L_\psi$ and $\rho\ge \overline{\overline L}_\psi$, their results hold on $\Ball_{\bar R}$ with their $L$ replaced by $\Lambda$ and their $\epsilon$ by $\delta$. This gives~\eqref{acc:eq:epochdec} and~\eqref{acc:eq:terminal}.
\subsection{Proof of Lemma~\ref{acc:lem:epoch}}\label{proof:acc:lem:epoch}
By Proposition~\ref{prop:majorant}(ii), we can apply Proposition~\ref{acc:prop:epoch} with $\psi=\widehat F_{\bar x,\lambda}$ and $\bar R=\widehat R_3$. Its conditions hold: \eqref{acc:eq:LLchoice} gives $\rho\ge\overline{\overline L}_{\widehat F,3}$ and $\Lambda\ge\max\{\overline L_{\widehat F,3},L_{\widehat F,3}/\widehat R_3\}$, and, since $B=\sqrt{\delta/\rho}$, $\theta=2(\delta\rho)^{1/4}/\sqrt\Lambda$ and $\delta=\eps/(100\Gamma)$, the three terms of $\eps_0$ give $\lambda\le1$, $B\le\widehat R_3/4$ and $\theta\le1$. Hence all points of the epoch lie in $\Ball_{\widehat R_3}$. In case~(a) of Proposition~\ref{acc:prop:epoch}, the epoch returns $z^j$ with $\widehat F_{\bar x,\lambda}(z^j)\le\widehat F_{\bar x,\lambda}(0)-\Delta_\lambda^{\rm AGD}$, which is case~(i) of Theorem~\ref{thm:reduction}. In case~(b), it returns $\widehat y$ with $\norm{\nabla\widehat F_{\bar x,\lambda}(\widehat y)}\le82\delta$ and $\norm{\widehat y}\le2B$, and $\rho\ge C_3$ gives $C_3\norm{\widehat y}^2\le4C_3\delta/\rho\le4\delta$. Hence~\eqref{eq:testfunction} with $\nu=3$ gives $\mathcal T_{\bar x}(\widehat y)\le86\delta<100\delta=\lambda$, which is case~(ii) of Theorem~\ref{thm:reduction}.

\subsection{Proof of Theorem~\ref{acc:thm:global}}\label{proof:thm:AGD}
Lemma~\ref{acc:lem:epoch} shows that one epoch of Algorithm~\ref{acc:alg:epoch} satisfies the assumptions of Theorem~\ref{thm:reduction} with $\Delta_\lambda=\Delta_\lambda^{\rm AGD}$. Hence Theorem~\ref{thm:reduction} shows that Algorithm~\ref{acc:alg:ragd} returns a strictly feasible $\eps$-KKT point and that all its base points lie in $\KK_0\cap\OO$.

\noindent\textbf{Proof of~(i).} Theorem~\ref{thm:reduction} shows that the local method is run at most $\lfloor\Delta_0/\Delta_\lambda^{\rm AGD}\rfloor+1$ times, and each epoch uses at most $K$ gradients, one at each extrapolated point. Hence the number of gradients of the local functions is at most
\begin{equation}\label{acc:eq:epochnumber}
 K\left(\left\lfloor\frac{\Delta_0}{\Delta_\lambda^{\rm AGD}}\right\rfloor+1\right)
 =\frac{\sqrt\Lambda}{2(\delta\rho)^{1/4}}\left(\left\lfloor\frac{8\Delta_0\sqrt\rho}{7\delta^{3/2}}\right\rfloor+1\right)
\end{equation}
and, with $\delta=\eps/(100\Gamma)$, this number is at most the bound in~(i).

\noindent\textbf{Proof of~(ii).} At a base point $\bar x$, Algorithm~\ref{acc:alg:ragd} evaluates $f$, $g$ and their first derivatives at $\bar x$, forms $I(\bar x)$ and factors $H_{\bar x}$, which costs $O(c_{\rm data}+m+n\bar r^2)$ as in the proof of Theorem~\ref{cor:CGD}. Each iteration of Algorithm~\ref{acc:alg:epoch} computes one gradient of $\widehat F_{\bar x,\lambda}$, which, by Lemma~\ref{lem:linalg:cost}(iii) with $\nu=3$, uses two linear solves with $H_{\bar x}$, two with $H_{\bar x}^\top$, at most two evaluations of $f$, $g$ and their first derivatives, and $O(c_{\rm data}+nm)$ operations. The points $y^{j-1}$ and $z^j$ and the restart test cost $O(n)$, since the sum in the restart test is updated by one term. Without a restart, $k_*$ and $\widehat y$ cost $O(nK)$, that is, $O(n)$ for each iteration. Finally, $\widehat X_{\bar x}(z^j)$ or $\widehat X_{\bar x}(\widehat y)$ costs $O(c_{\rm data}+nm)$ by Lemma~\ref{lem:linalg:cost}(ii).

\noindent\textbf{Proof of~(iii).} By~(ii), $N_\lambda=O(K(c_{\rm data}+nm))$, so~\eqref{eq:genericcount} with $\nu=3$ bounds the total number of arithmetic operations by $O\bigl(K(c_{\rm data}+nm)+n\bar r^2\bigr)\bigl(\lfloor\Delta_0/\Delta_\lambda^{\rm AGD}\rfloor+1\bigr)$, where we used $K=\theta^{-1}\ge1$. The term with $c_{\rm data}+nm$ is $O(c_{\rm data}+nm)$ times~\eqref{acc:eq:epochnumber}, which is at most the bound in~(i). Since $\Delta_\lambda^{\rm AGD}=7\delta^{3/2}/(8\sqrt\rho)$ and $\delta=\eps/(100\Gamma)$, the term with $n\bar r^2$ is $O\bigl(n\bar r^2[1+\Delta_0\sqrt\rho\,\Gamma^{3/2}\eps^{-3/2}]\bigr)$. Adding the two terms gives~(iii).

\section{Details of the numerical experiments}\label{app:experiments}

\subsection{Data}
We use the Cora and CiteSeer graphs in the version of~\citet{Yang2016}, make the edges undirected, remove the nodes without a label and keep the largest connected component. The class proportions $\pi_k$ are bounded below by $10^{-3}$ and then normalized to sum to one.

\subsection{Implementation of LUR-GD and LUR-RAGD}
The implementation differs from Algorithms~\ref{alg:gradient} and~\ref{acc:alg:ragd} in the following places.

\noindent\textbf{Scaled coordinates.} The coordinates of the near-active constraints are $u_i=-\sigma\log\bigl(g_i(x)/g_i(\bar x)\bigr)$ for a constant $\sigma>0$, instead of $\sigma=1$. In terms of the coordinates $z=(v,u)$ of Section~\ref{sec:atlas}, this replaces $u$ by $\sigma u$, so the analysis applies with constants that depend on $\sigma$. The vector $v$ is represented by a vector in $\ker J_I(\bar x)$, which is equivalent to $Z_{\bar x}^\top(x-\bar x)$.

\noindent\textbf{Threshold and barrier parameter.} The threshold $\tau$ is a constant, instead of $\min\{1,\omega/2\}$ with the constant $\omega$ of Proposition~\ref{prop:constants}. If the gradients of the near-active constraints are linearly dependent, which cannot happen for $\tau\le\omega/2$, we keep a largest set of constraints with the smallest values whose gradients are linearly independent. The barrier parameter is $\lambda=c\,\eps_{\rm abs}$, where $\eps_{\rm abs}=\eps M(x^0)$ is the target value of $M(x)$ and $c$ is a constant, instead of $\lambda=\eps/\Gamma$.

\noindent\textbf{Stopping test.} The methods stop when $M(x)\le\eps_{\rm abs}$ at a computed point, instead of when $\mathcal T_{\bar x}(z)\le\lambda$.

\noindent\textbf{Margin and feasibility checks.} The margin coefficient $b_\nu$ in~\eqref{eq:bufferedsystem} is a constant $b\ge0$, instead of the value in~\eqref{eq:liftconstants}. A point is rejected if the point $Y_1(z)$ of Algorithm~\ref{alg:map} or the point $\widehat X_{\bar x}(z)$ is not strictly feasible, or if a constraint with $g_i(\bar x)>\tau$ falls below $\tau/2$. The values of the near-active constraints are kept above $10^{-11}g_i(x^0)$ to avoid underflow.

\noindent\textbf{Step size of LUR-GD.} LUR-GD uses a backtracking step size instead of the constant step size~\eqref{eq:GDparameters}. Each step starts from $1.111$ times the previous step size and multiplies it by $0.25$ until the Armijo condition with constant $10^{-4}$ holds and the new point is accepted.

\noindent\textbf{Epochs of LUR-RAGD.} The parameters $\eta$, $\theta$, $B$ and $K$ of Algorithm~\ref{acc:alg:epoch} are tuned directly, with $\beta=1-\theta$, instead of being set by~\eqref{acc:eq:parameters}, and the radius $\widehat R_3$ is replaced by a tuned radius $\widehat R$. An epoch also ends when one of its points leaves $\Ball_{\widehat R}$ or is rejected, and this is checked before the restart test; the candidate for the new base point is then the last iterate, which lies in $\Ball_{\widehat R}$. If an epoch does not restart within $K$ iterations, the method moves to the last iterate as the new base point instead of stopping. If the new base point is rejected or does not decrease $\widehat F_{\bar x,\lambda}$, the method moves to the point of the epoch with the smallest value of $\widehat F_{\bar x,\lambda}$, and if no point of the epoch decreases $\widehat F_{\bar x,\lambda}$, it takes one gradient step from $z=0$ with a step size that keeps the point in the coordinate chart.

\subsection{Baselines and the KKT residual}
\noindent\textbf{MBA and LCPG.} At $x$, MBA computes the step $d$ that minimizes $\nabla f(x)^\top d+\frac{L}2\norm d^2$ subject to $g_i(x)+\nabla g_i(x)^\top d-\frac{L_i}2\norm d^2\ge\ell_i$ for all $i$, with $\ell_i=10^{-11}g_i(x^0)$. We solve this subproblem through its dual, a problem in $m$ nonnegative variables, by a projected Newton method. Before each step, the estimates $L$ and $L_i$ are multiplied by a factor $s<1$, but not below $10^{-3}$ times their initial values $L^0$ and $L_g^0$. If the step violates the descent condition for $f$ that $L$ implies, $L$ is multiplied by a factor $s'>1$; if it violates the bound for some $g_i$ that $L_i$ implies, or the new point has $g_i\le0$, only this $L_i$ is multiplied by $s'$; this is repeated until all these conditions hold. LCPG uses the same step with the levels $\ell_i=a\,g_i(x^0)\,\varsigma^k$ (geometric) or $\ell_i=a\,g_i(x^0)/\bigl((k+1)(k+2)\bigr)$ (harmonic) at iteration $k$. As for MBA, LUR-GD and LUR-RAGD, the levels are at least $10^{-11}g_i(x^0)$.

\noindent\textbf{GDPA.} GDPA updates $x\leftarrow x-\eta\bigl(\nabla f(x)-J(x)^\top\mu\bigr)$ and $\mu\leftarrow\max\{(1-\beta\tau_k)\mu-\beta g(x),0\}$ with $\tau_k=\tau_0$. All chosen settings have $\tau_0=0$.

\noindent\textbf{KKT residual.} We compute the multiplier by nonnegative least squares on the $m\times m$ system with matrix $J(x)J(x)^\top+\Diag(g(x))^2$ and then compute the residual directly. Since every $\mu\ge0$ gives an upper bound on $M(x)$, this can only make the reported residual larger.

\subsection{Grid search and chosen parameters}
For each method, we try 26 parameter settings on the development instance of each graph: a grid of 16 settings, then 8 settings around the best one, then 2 settings around the new best one. We rank the settings by the CPU time to reach the target accuracy. A run that does not reach it counts as twice the time limit, and such runs are ranked by the smallest residual they reach. Table~\ref{tab:expparams} lists the chosen parameters.
\begin{table}[!htbp]
\centering\small\renewcommand{\arraystretch}{1.15}
\begin{tabular}{@{}ll@{}}
\toprule
Method & Parameters\\
\midrule
LUR-RAGD & Cora: $\eta=1.2$, $\theta=0.003$, $B=\widehat R=1$, $K=5000$;\\
 & CiteSeer: $\eta=1$, $\theta=0.01$, $B=\widehat R=3$, $K=1000$;\\
 & both: $\tau=10^{-3}$, $\sigma=0.03$, $b=10^{-6}$, $c=0.2$\\
LUR-GD & initial step size $1$, $\tau=10^{-3}$, $\sigma=0.03$, $b=0.003$, $c=0.05$ (CiteSeer: $0.2$)\\
MBA & $L^0=1$, $L_g^0=0.03$ (CiteSeer: $0.01$), $s=0.5$, $s'=4$\\
LCPG & $L^0=1$, $L_g^0=10^{-3}$, $s=0.5$; Cora: $s'=8$, geometric levels with $a=0.1$, $\varsigma=0.5$;\\
 & CiteSeer: $s'=4$, harmonic levels with $a=0.3$\\
GDPA & $\eta=1$, $\beta=3$ (CiteSeer: $\beta=1/3$)\\
\bottomrule
\end{tabular}
\caption{Parameters chosen by tuning. For GDPA, $\tau_0=0$ in all cases.}
\label{tab:expparams}
\end{table}

\subsection{Computing environment}
All test runs were made on a Windows 11 desktop computer (Intel Core i7-13700K, 24 logical cores; Python 3.11.4, NumPy 1.24.3, SciPy 1.10.1), two runs at a time, each in a single thread.

\end{document}